\documentclass[11pt]{amsart}
\usepackage[margin=1.15in]{geometry}
\usepackage{amsmath,amssymb,amsthm,mathtools}
\usepackage[hidelinks]{hyperref}
\usepackage{enumitem}
\usepackage{xurl}
\usepackage{booktabs,tabularx,array}

\numberwithin{equation}{section}
\newtheorem{theorem}{Theorem}[section]
\newtheorem{proposition}[theorem]{Proposition}
\newtheorem{lemma}[theorem]{Lemma}
\newtheorem{corollary}[theorem]{Corollary}
\newtheorem{conjecture}[theorem]{Conjecture}
\newtheorem{question}[theorem]{Question}
\newtheorem*{theoremA}{Theorem A}
\newtheorem*{theoremB}{Theorem B}
\newtheorem*{theoremC}{Theorem C}
\theoremstyle{definition}
\newtheorem{definition}[theorem]{Definition}
\newtheorem{remark}[theorem]{Remark}
\newtheorem{example}[theorem]{Example}

\newcommand{\Z}{\mathbb{Z}}
\newcommand{\RP}{\mathbb{RP}}
\newcommand{\Q}{\mathbb{Q}}
\newcommand{\nc}[1]{\langle\!\langle #1 \rangle\!\rangle}
\newcommand{\ab}{\mathrm{ab}}
\DeclareMathOperator{\im}{im}
\DeclareMathOperator{\gd}{gd}
\DeclareMathOperator{\cd}{cd}
\newcommand{\Hone}{(\mathrm H_{\le1})}

\newenvironment{thmref}[1]{\begin{trivlist}\item[\hskip\labelsep\textbf{#1.}]\itshape}{\end{trivlist}}

\title[Three-manifolds and Whitehead's question]{Three-manifold groups, perfect kernels\\ and Whitehead's asphericity question}
\author{S.~V.~Ivanov}
\address{Department of Mathematics, University of Illinois, Urbana, IL 61801, U.S.A.}
\email{ivanov@illinois.edu}

\usepackage{tikz}
\usetikzlibrary{arrows.meta,decorations.markings,calc,positioning,backgrounds}
\usepackage{caption}
\DeclareTextSymbolDefault{\textsection}{OMS}
\hypersetup{pdftitle={Three-manifold groups, perfect kernels and Whitehead's asphericity question},pdfauthor={S. V. Ivanov}}
\tikzset{
  box/.style={draw,rounded corners=2pt,align=center,font=\footnotesize,inner sep=3pt,text width=#1,execute at begin node={\hyphenpenalty=10000\exhyphenpenalty=10000}},
  box/.default=3.3cm,
  arr/.style={-{Stealth[length=2mm]},thick},
  darr/.style={-{Stealth[length=2mm]},thick,dashed},
  qbox/.style={draw,thick,rounded corners=6pt,align=center,font=\footnotesize,inner sep=4pt,text width=#1,fill=gray!10},
  qbox/.default=4.2cm,
  lote/.style={thick,postaction={decorate},decoration={markings,mark=at position 0.58 with {\arrow{Stealth[length=2.2mm]}}}},
}
\newcommand{\cnt}{\operatorname{cnt}}
\newcommand{\Ast}{\mathop{\mathchoice{\vcenter{\hbox{\LARGE$\ast$}}}{\vcenter{\hbox{\Large$\ast$}}}{\vcenter{\hbox{$\ast$}}}{\vcenter{\hbox{$\scriptstyle\ast$}}}}\displaylimits}
\begin{document}

\subjclass[2020]{Primary 57M07, 20F05; Secondary 20E06, 20E08, 20F70, 20J05, 57K20, 57K30, 57M10}
\keywords{Whitehead asphericity question, aspherical $2$-complex, $3$-manifold, $3$-manifold group, Poincar\'e duality group, free product, equations over groups, Kervaire--Laudenbach--Howie conjecture, annihilable group, perfect kernel}

\begin{abstract}
We prove that a connected subcomplex $K$ of an aspherical $2$-complex is aspherical whenever $\pi_1K$ is the fundamental group of a compact $3$-manifold. For a closed connected $3$-manifold $V$, the group $\pi_1V$ is the fundamental group of such a subcomplex exactly when it is free. This settles the case of the Brieskorn homology sphere group $G(2,3,7)$, the one case left open in Brandenburg, Dyer and Strebel's 1983 treatment of the family $G(m,n,p)$. We also prove that $K$ is aspherical whenever it is homotopy equivalent to a $2$-complex that lies in a $3$-manifold; nothing is assumed about the ambient aspherical complex.

We call a group annihilable if some independent, possibly infinite, system of equations over it has trivial solution group; a nontrivial annihilable group has no nontrivial finite quotient. For a $2$-complex $K$ and a perfect normal subgroup $N$ of $\pi_1K$, we prove that $K$ is a subcomplex of an aspherical $2$-complex $L$ with $\ker(\pi_1K\to\pi_1L)=N$ if and only if the regular cover $K_N$ is acyclic and $N$ is annihilable. A change-of-coefficients theorem for systems of equations gives further applications to free products and to trees of groups with virtually $PD_3$ vertex groups. These results do not depend on the Kervaire--Laudenbach--Howie conjecture.
\end{abstract}

\maketitle

\setcounter{tocdepth}{1}
\tableofcontents
\enlargethispage{3pt}

\section{Introduction}\label{sec:intro}

A connected CW complex is called \emph{aspherical} if its universal cover is contractible; for a complex $X$ of dimension at most two this means that its second homotopy group $\pi_2X$ vanishes. In 1941 J.~H.~C.~Whitehead asked whether every subcomplex of an aspherical $2$-complex is aspherical~\cite{Wh41}. In terms of presentations, the question asks whether every subpresentation of an aspherical presentation is aspherical. The question remains open; see~\cite{Bo93,Ro07} for surveys.

\subsection*{Reductions}
Howie~\cite[Theorem~3.4]{How83} showed that if the answer is negative, there is a counterexample of one of two types:
\begin{enumerate}[label=(\alph*)]
\item $L$ is finite and contractible, $K=L\smallsetminus e$ for a single $2$-cell $e$, and $K$ is not aspherical;
\item $L$ is contractible and is the union of an infinite chain $K=L_0\subseteq L_1\subseteq\cdots$ of finite non-aspherical subcomplexes, each inclusion being nullhomotopic.
\end{enumerate}

\subsection*{Three-manifolds}
Following the work of Brandenburg and Dyer~\cite{BD81} and of Brandenburg, Dyer and Strebel~\cite{BDS83}, one may study Whitehead's question one group at a time. A group $G$ satisfies the \emph{Whitehead condition} WC if every $2$-complex with fundamental group $G$ that is a subcomplex of an aspherical $2$-complex is itself aspherical~\cite{BDS83}. When $G$ has torsion, or cohomological dimension at least $3$, no $2$-complex with fundamental group $G$ is aspherical, and then WC for $G$ says that no $2$-complex with fundamental group $G$ is a subcomplex of an aspherical $2$-complex at all.

Our main results concern three-manifolds, on the side of groups and on the side of complexes. On the side of groups we prove the following.

\begin{theoremA}[Corollaries~\ref{cor:vPD3}, \ref{cor:3mfd}, \ref{cor:G237}, \ref{cor:compact3mfd} and~\ref{cor:scott}]
The fundamental group of every compact $3$-manifold satisfies WC, and so does every finitely generated subgroup of the fundamental group of any $3$-manifold. More precisely, let $V$ be a compact connected $3$-manifold. Suppose that $V$ contains a two-sided projective plane (for instance, a projective plane component of $\partial V$, pushed into the interior along a collar), or that, after its $2$-sphere boundary components are capped off by balls, $V$ has a closed prime summand that has nontrivial fundamental group and is not an $S^2$-bundle over $S^1$. Then no $2$-complex with fundamental group $\pi_1V$ is a subcomplex of an aspherical $2$-complex. Otherwise $\pi_1V$ is locally indicable, and then, by Howie's theorem on locally nonperfect groups~\cite{How79}, every $2$-complex with fundamental group $\pi_1V$ that is a subcomplex of an aspherical $2$-complex is aspherical. In particular, no $2$-complex with fundamental group $\pi_1V$ is a subcomplex of an aspherical $2$-complex when $V$ is a closed aspherical $3$-manifold, or a closed $3$-manifold whose fundamental group is not free. This applies to the group
\[
G(2,3,7)=\langle a,b,c\mid a^2=b^3=c^7=abc\rangle
\]
of the Brieskorn homology sphere $\Sigma(2,3,7)$.
\end{theoremA}

For closed $3$-manifolds, Theorem~A gives a complete answer. If $V$ is a closed connected $3$-manifold, then $\pi_1V$ is the fundamental group of a subcomplex of an aspherical $2$-complex if and only if $\pi_1V$ is free. Indeed, if $\pi_1V$ is not free, Theorem~A applies; if $\pi_1V$ is free, a wedge of circles with fundamental group $\pi_1V$ is itself aspherical.

The group $G(2,3,7)$ is the one group excluded from~\cite[Proposition~4.4.1]{BDS83}. That proposition states WC for the other groups of the family $G(m,n,p)=\langle a,b,c\mid a^m=b^n=c^p=abc\rangle$. For the groups of the family whose parameters are all different from $-1$, $0$ and $1$, the proof invokes~\cite[Corollary~3.7]{BDS83}, whose Euler-characteristic argument applies when the complex is finite. Corollary~\ref{cor:G237} covers the whole family and arbitrary complexes: $G(m,n,p)$ is the fundamental group of a subcomplex of an aspherical $2$-complex if and only if it is free.

The main theorem of~\cite{BDS83}, recalled below, produces a superperfect normal subgroup $P$ of the fundamental group $G$ of a non-aspherical subcomplex $K$ of an aspherical $2$-complex $L$, and its proof places $P$ in the kernel of $\pi_1K\to\pi_1L$. When $G$ is \emph{superperfect}, that is, when its first and second integral homology groups vanish, as for aspherical homology spheres, this alone gives no contradiction. For a closed aspherical $3$-manifold, an argument with the covering that corresponds to $P$, using homology with coefficients in $\Z/2$, shows that $P=G$. Then $K$ is an acyclic subcomplex of the contractible universal cover of $L$, and the theorem of Gerstenhaber and Rothaus gives a contradiction, since $G$ is residually finite.

So for closed aspherical $3$-manifolds, including the Brieskorn homology sphere $\Sigma(2,3,7)$ and hyperbolic homology spheres, Theorem~A follows quickly from~\cite{BDS83} and~\cite{GR62}; see Remark~\ref{rem:degree}. We have not found this deduction stated in the literature. For free products of closed aspherical $3$-manifold groups and finite groups, Theorem~\ref{thm:freeprod}(1) replaces the covering-index argument (Remark~\ref{rem:degree}). When an additional free factor of geometric dimension at most two occurs, our proof of Theorem~A uses the change of coefficients of Section~\ref{sec:coeff}; without such a factor, it can be avoided (Remark~\ref{rem:degree}). Section~\ref{sec:3mfd} gives a direct geometric proof of Theorem~B below, independent of the theorem of Brandenburg, Dyer and Strebel.

On the side of complexes, we say that a $2$-complex $K$ \emph{lies in} a $3$-manifold $V$, or \emph{is in} $V$, if the space $K$ has a triangulation in which every closed cell of $K$ is a union of simplices, and $K$ with this triangulation is isomorphic to a subcomplex of a triangulation of $V$. For a finite $2$-complex this means that $K$, as a polyhedron, PL-embeds in $V$.

\begin{theoremB}[Theorem~\ref{thm:thick} and Corollary~\ref{cor:thickhtpy}]
Let $L$ be an aspherical $2$-complex and $K\subseteq L$ a connected subcomplex. If $K$ is homotopy equivalent to a $2$-complex that is in a $3$-manifold, then $K$ is aspherical.
\end{theoremB}

There is no finiteness assumption on $L$ or $K$, and the $3$-manifold need not be compact or orientable. The proof passes to the cover $K_M$ of $K$ that corresponds to the kernel $M$ of $\pi_1K\to\pi_1L$. This cover is a subcomplex of the contractible universal cover of $L$. If $\pi_2K\neq0$, then a regular neighborhood of a suitable finite piece of this cover has nonzero $\pi_2$. By the projective plane theorem, this neighborhood then contains an essential embedded $2$-sphere, which need not represent a given element of $\pi_2$. The sphere bounds a compact submanifold $W$. A spine of $W$ is, up to homotopy, an acyclic subcomplex of a contractible $2$-complex. Its fundamental group is residually finite, as the fundamental group of a closed $3$-manifold, by Hempel's theorem and geometrization~\cite{AFW15,Hem87}. By the theorem of Gerstenhaber and Rothaus~\cite{GR62}, in the form given in~\cite[p.~321]{Bo93}, it therefore injects into the trivial fundamental group of the contractible complex, so it is trivial (in the language of this paper, the fundamental group is \emph{annihilable} in the sense defined below, and a nontrivial annihilable group has no nontrivial finite quotient). Then the sphere is nullhomotopic, a contradiction. The details are in Section~\ref{sec:3mfd}. Theorem~B also follows from Theorem~A, through Corollary~\ref{cor:compact3mfd}. The direct proof avoids the theorem of Brandenburg, Dyer and Strebel, on which our proof of Theorem~A largely rests.

Chemtov and Wise~\cite[Corollary~2.8]{CW26} proved that if a locally finite aspherical $2$-complex $L$ PL-embeds in a $3$-manifold, then every subcomplex of $L$ is aspherical. In Theorem~B only the subcomplex $K$ is assumed to lie in a $3$-manifold, and the ambient aspherical $2$-complex $L$ is arbitrary. This requires a different argument. When $L$ itself lies in a $3$-manifold, one can work in the universal cover of a regular neighborhood of $L$. It is a simply connected $3$-manifold, and the compact piece bounded by the essential sphere is then simply connected by van Kampen's theorem; see the remarks at the end of Section~\ref{sec:3mfd}. When only $K$ lies in a $3$-manifold, the hypotheses provide no such ambient $3$-manifold, and the contractibility of the piece $W$ is obtained from the theorem of Gerstenhaber and Rothaus, that is, from annihilability and residual finiteness, as described above.

\subsection*{Perfect subgroups and acyclic covers}
Adams~\cite{Ad55} showed that if $K\subseteq L$ with $L$ aspherical and $K$ not aspherical, then the kernel $M$ of $\pi_1K\to\pi_1L$ contains a nontrivial perfect subgroup $N$, characteristic in $M$, with $H_2(K_N)=0$; see~\cite{Ha94} for this formulation. We call this subgroup Adams's subgroup of $M$ (Definition~\ref{def:adams}). Here and below, $K_N$ denotes the connected regular cover of $K$ with fundamental group $N\trianglelefteq\pi_1K$. Bartholdi and Mikhailov~\cite{BM26} recently proved the following. A $2$-complex $K$ has a connected acyclic regular cover if and only if, for every $n\ge1$, there is a strictly increasing chain $K=L_0\subsetneq L_1\subsetneq\cdots\subsetneq L_n$ in which every inclusion induces the zero map on $\pi_2$. They exhibit such chains starting at a presentation complex of $\mathrm{SL}(2,5)$. Before~\cite{BM26}, Mikhailov~\cite{Mi26} had constructed such a chain of length two. An infinite chain of this kind starting at a non-aspherical complex $L_0$ would give a counterexample to Whitehead's question. Indeed, every map $S^2\to\bigcup_iL_i$ lands in some $L_i$, and it is nullhomotopic in $L_{i+1}$. So the union is aspherical, and it contains the non-aspherical subcomplex $L_0$.

\subsection*{Annihilable groups and perfect kernels}
We connect the acyclic-cover picture to equations over groups, using Howie's dictionary between pairs of $2$-complexes and systems of equations~\cite{How81}. Here a \emph{system of equations} over a group $N$ is a family of elements $s_i$ of the free product $N*F(Y)$, where $F(Y)$ is free on a set $Y$ of unknowns. Its \emph{solution group} is $(N*F(Y))/\nc{s_i}$, and the system is \emph{solvable over $N$} if $N$ embeds in it. The system is \emph{independent} if the vectors of exponent sums of the unknowns in the $s_i$ are linearly independent over $\Q$ (Section~\ref{sec:prelim}). We say that $N$ \emph{satisfies KLH} if every independent system over $N$ is solvable over $N$ (Definition~\ref{def:KLH}); the Kervaire--Laudenbach--Howie conjecture asserts that every group satisfies KLH (Conjecture~\ref{conj:howie}). Call $N$ \emph{annihilable} if some independent system of equations over $N$, possibly infinite, has trivial solution group (Definition~\ref{def:annihilable}). The common tool behind Theorems~A and~B is annihilability. Combined with residual finiteness, it plays the role of the theorem of Gerstenhaber and Rothaus: a connected subcomplex $A$ of a $2$-complex $X$ with $H_2(X,A)=0$ and with locally residually finite fundamental group is $\pi_1$-injective~\cite{GR62},~\cite[p.~321]{Bo93}. When $X$ is simply connected, the independent system of the pair $A\subseteq X$ (Section~\ref{sec:prelim}) has trivial solution group, so it annihilates $\pi_1A$. A locally residually finite group satisfies KLH (Section~\ref{sec:prelim}), so Proposition~\ref{prop:obstruction}(1) gives $\pi_1A=1$. In our applications of this argument $\pi_1A$ is residually finite, and the fact that a nontrivial annihilable group has no nontrivial finite quotient suffices. For Theorem~B annihilability enters through Propositions~\ref{prop:acyclic} and~\ref{prop:obstruction}. For Theorem~A it enters through the change of coefficients described below and Proposition~\ref{prop:obstruction}. The same notion gives the following characterization of perfect kernels.

\begin{thmref}{Theorem~\ref{thm:main}}
Let $K$ be a $2$-complex, $G=\pi_1K$ and $N\trianglelefteq G$. The following are equivalent.
\begin{enumerate}[label=\textup{(\roman*)}]
\item $K$ is a subcomplex of an aspherical $2$-complex $L$ such that $\ker(\pi_1K\to\pi_1L)=N$ and $N$ is perfect.
\item The regular cover $K_N$ is acyclic and $N$ is annihilable.
\end{enumerate}
In \textup{(ii)$\Rightarrow$(i)} one may take $\pi_1L\cong G/N$, and $L$ finite if $K$ is finite and $N$ is annihilated by a finite system.
\end{thmref}

The applications in this paper use only the implication (i)$\Rightarrow$(ii), which follows directly from Lemma~\ref{lem:preimage} and Proposition~\ref{prop:acyclic}. The converse shows that the annihilability obstruction is sharp: for a perfect kernel, nothing beyond the acyclicity of $K_N$ and the annihilability of $N$ is needed. Its substantive step is a descent construction, a one-step version of that of Bartholdi and Mikhailov, which turns a contractible $2$-complex containing $K_N$ into an aspherical $2$-complex containing $K$. A nontrivial annihilable group has no nontrivial quotient satisfying KLH (Proposition~\ref{prop:obstruction}). Combined with Theorem~\ref{thm:main}, this gives the following: if $K$ is a subcomplex of an aspherical $2$-complex $L$ and the kernel of $\pi_1K\to\pi_1L$ is perfect and satisfies KLH, then the kernel is trivial and $K$ is aspherical (Corollary~\ref{cor:finite}). Section~\ref{sec:annihilable} draws further consequences, among them Beckmann's theorem on locally finite kernels (Corollary~\ref{cor:finite}), the fact that under the Kervaire--Laudenbach--Howie conjecture every perfect kernel is trivial (Corollary~\ref{cor:finite} and Appendix~\ref{app:KLH}), and the fact that a nontrivial perfect kernel has a finitely generated subgroup that is neither hyperlinear nor sofic (Corollary~\ref{cor:nonhyperlinear}). In the present paper annihilability is used only as an obstruction, through Proposition~\ref{prop:obstruction}.

\subsection*{Obstructions for groups}
The main theorem of Brandenburg, Dyer and Strebel~\cite[Main Theorem~3.6]{BDS83} applies to a non-aspherical subcomplex $K$ of an aspherical $2$-complex $L$. It produces a nontrivial superperfect normal subgroup $P$ of $\pi_1K$ such that $\pi_1K/P$ has cohomological dimension at most $2$. In the form used here (Theorem~\ref{thm:BDS}), $P$ lies in the kernel of $\pi_1K\to\pi_1L$. Suppose that $P=\pi_1K$. Then $\pi_1K$ maps trivially to $\pi_1L$, so $K$ lifts to a subcomplex of the contractible complex $\widetilde L$. Moreover, $K$ is then acyclic, and $\pi_1K$ is annihilable (Lemma~\ref{lem:P=G}). Annihilability is then excluded by any nontrivial finite quotient, or more generally by any nontrivial quotient satisfying KLH (Proposition~\ref{prop:obstruction}). So the task is to force $P=\pi_1K$, or to force a suitable subgroup of $P$ to be annihilable. For a group $G$, we write $\rho(G)$ for the \emph{torsion-free radical} of $G$~\cite{BrH97}. This is the smallest normal subgroup of $G$ with torsion-free quotient. Thus $\rho(G)=G$ means that $G$ has no nontrivial torsion-free quotient. This happens, for instance, when $G$ is generated by elements of finite order. A group is \emph{virtually $PD_3$} if it has a normal subgroup of finite index that is an orientable Poincar\'e duality group of dimension $3$ (Section~\ref{sec:PD3}).

\begin{theoremC}[Theorem~\ref{thm:freeprod}]
Let $G=G_1*\cdots*G_k*F$ with $k\ge1$ and $F$ free of any rank, where each $G_i\neq1$ is virtually $PD_3$ or satisfies $\rho(G_i)=G_i$. Suppose that some $G_i$ is not superperfect, or has a nontrivial quotient satisfying KLH, for instance a nontrivial finite quotient. Then no $2$-complex with fundamental group $G$ is a subcomplex of an aspherical $2$-complex.
\end{theoremC}

Finite groups satisfy KLH by the theorem of Gerstenhaber and Rothaus~\cite{GR62}, so Theorem~C is unconditional when some $G_i$ is residually finite. Fundamental groups of compact $3$-manifolds are residually finite, by Hempel's theorem and geometrization~\cite{AFW15,Hem87}. Theorem~A follows from the following results:
\begin{itemize}
\item Theorem~C, through Corollaries~\ref{cor:vPD3} and~\ref{cor:3mfd};
\item its extension to trees of groups and to a free factor of geometric dimension at most two in place of $F$ (Theorem~\ref{thm:treegroups});
\item Howie's theorem on elements of finite order (Theorem~\ref{thm:howietorsion} and Corollary~\ref{cor:fgperfect}), for manifolds that contain a two-sided projective plane;
\item the local indicability of the remaining $3$-manifold groups, due to Howie and Short~\cite{HoS85}, see~\cite{BRW05}, and in the orientable case to Howie~\cite[Corollary~6.2]{How82};
\item Scott's compact core theorem~\cite{Sco73}, for finitely generated subgroups.
\end{itemize}

\subsection*{Change of coefficients}
Our second tool is a change of coefficients (Section~\ref{sec:coeff}). Suppose that $\pi_1K$ is obtained from a group $B$ by adjoining unknowns and equations. Then the system of a pair $K\subseteq L$ can be read as a system over $B$, and rational homology controls whether this system is independent. We apply this to the universal cover of the ambient complex, together with the Kurosh subgroup theorem. The result is the following unconditional statement, which enters the proofs of Theorems~A and~C.

\begin{thmref}{Corollary~\ref{cor:PF} and Proposition~\ref{prop:PH}}
Let $K$ be a connected subcomplex of an aspherical $2$-complex $L$ with $\pi_1K\cong B*H$, where $H$ has geometric dimension at most $2$, for instance $H$ free of any rank. Suppose that $B$ maps trivially to $\pi_1L$ and $H_1(B;\Q)=0$. Then $B$ is annihilable. Hence, if $\rho(B)=B\neq1$ and $B$ has a nontrivial quotient satisfying KLH, no such $K$ exists.
\end{thmref}

Both hypotheses hold if $\rho(B)=B$. This is explained in the paragraph after the proof of Theorem~\ref{thm:kurosh}. The second conclusion uses KLH only for a nontrivial quotient of $B$, and this is classical when that quotient is finite. Proposition~\ref{prop:PH} applies, for instance, to $\mathrm{SL}(2,5)*\Z^2$. This group is not covered by the earlier criteria of Adams, of Howie, or of Brandenburg, Dyer and Strebel recalled below (Example~\ref{ex:SL25}). In particular Howie's criterion for locally nonperfect groups~\cite{How79} does not apply, since $\mathrm{SL}(2,5)$ is a finitely generated perfect subgroup.

\subsection*{The Kervaire--Laudenbach--Howie property}
The Kervaire--Laudenbach--Howie conjecture (Conjecture~\ref{conj:howie}) is known for many classes of groups (Section~\ref{sec:prelim}). On October~6, 2026, two preprints were released. One proves the case of one equation in one unknown with exponent sum $\pm1$, which contains the Kervaire conjecture~\cite{OAI-K}. The other proves the full conjecture~\cite{OAI-H}. These proofs are not yet refereed. Theorems~A, B and~C and the results of Sections~\ref{sec:prelim}--\ref{sec:groups} are proved independently of them. We use KLH only for groups for which it is classical, such as finite, residually finite and hyperlinear groups, or as an explicit hypothesis on a group, as in Theorem~C. Appendix~\ref{app:KLH} records the consequences of the general theorem announced in~\cite{OAI-H}.

\subsection*{Further results}
Section~\ref{sec:groups} also gives WC for further groups. Among them are the groups $G(m,n,p)$ and $\langle a,b\mid a^m=b^n=(ab)^p\rangle$ (Corollary~\ref{cor:G237}), the groups $H\rtimes C$ with $C$ finite and not perfect, and the one-relator groups with torsion (Corollary~\ref{cor:howieapps}). Two questions of Brandenburg, Dyer and Strebel are answered for certain classes of groups. Their Question~1(d)~\cite{BDS83} is answered for the free-by-finite groups of Corollary~\ref{cor:ff}, which include all free products of finitely many finite and cyclic groups; Theorem~\ref{thm:ff} gives necessary conditions for a finitely generated free-by-finite group to violate WC. Their Question~1(e)~\cite{BDS83} is answered for torsion groups that satisfy KLH (Corollary~\ref{cor:torsiongroups}), and, if the conjecture holds, for all torsion groups (Appendix~\ref{app:KLH}).

\subsection*{Related work}
Luft showed that a negative answer always yields a counterexample of type (b)~\cite[Theorems~1 and~2]{Lu96}. Consider a counterexample of type (a), and suppose that $L$ \emph{$3$-deforms} to a point. This means that $L$ is related to a point by a finite sequence of elementary expansions and collapses of dimension at most $3$. The Andrews--Curtis conjecture~\cite{AC65} asserts that every finite contractible $2$-complex $3$-deforms to a point. If $L$ $3$-deforms to a point, then $K$ $3$-deforms to the complex of a labeled oriented tree, or LOT~\cite[Theorem~4.2]{How83},~\cite[\S\S2--3]{How85}; see~\cite[Theorem~4.6]{Bo93}. Now let $K\subseteq L$ with $L$ aspherical, and let $P$ be the maximal perfect subgroup of the kernel of $\pi_1K\to\pi_1L$. Then the regular cover $K_P$ is acyclic (Brandenburg and Dyer~\cite{BD81}, and Brandenburg, Dyer and Strebel~\cite{BDS83}; see~\cite[Theorem~6.4]{Bo93}), just as the cover $K_N$ for Adams's subgroup $N$ is acyclic. If $K$ is not aspherical, Harlander~\cite[Corollary~2]{Ha94} found nontrivial subgroups $Q$ of the kernel that are minimal among the subgroups with $H_2(K_Q)=0$; in particular $K$ is $Q$-Cockcroft (Section~\ref{sec:prelim}). The question has been reformulated through independence of relators~\cite[\S6]{GuR81}, free crossed modules~\cite{Con96} and finite spaces~\cite{CM14}, and posed for combinatorial asphericity~\cite[\S2]{CCH81}.

Among the earlier conditions for WC, Adams's theorem~\cite{Ad55} gives WC for groups without nontrivial perfect subgroups, and Howie's theorem~\cite{How79},~\cite[Theorem~7.1]{Bo93} gives it for locally nonperfect groups, those without nontrivial finitely generated perfect subgroups. Beckmann's theorem~\cite{Be80t},~\cite[Theorem~5.2]{Bo93} excludes nontrivial locally finite kernels, and Brady, Leary and Nucinkis~\cite[Proposition~5]{BLN01} showed that an acyclic $2$-complex with nontrivial finite fundamental group is not a subcomplex of a contractible $2$-complex. Brandenburg, Dyer and Strebel proved WC for groups generated by elements of finite order that are not superperfect~\cite[Example~4.1]{BDS83}; their reduction of the free-by-finite case is recalled in Section~\ref{sec:ff}. They also proved WC for free products $B*H$, with $B$ arbitrary, in which $H$ has no nontrivial perfect subgroup and $\cd H>2$~\cite[Example~4.2]{BDS83}. Dyer~\cite[Theorem~3.2]{Dy87} states WC for two-ended groups without a finiteness assumption. His proof invokes~\cite[Corollary~5.2]{BDS83} to deduce that a counterexample group has deficiency one, and then~\cite[Corollary~1.4]{Dy87}; both steps use Euler-characteristic arguments for a finite complex. So the proof establishes WC for two-ended groups with respect to finite complexes. For arbitrary complexes, many two-ended groups are covered by Corollaries~\ref{cor:fgperfect} and~\ref{cor:ff} and by~\cite[Theorem~5.1]{BDS83}; the groups $C\rtimes\Z$ with $C$ a nontrivial finite superperfect group, such as $\mathrm{SL}(2,5)\times\Z$, are not covered by the results of this paper (Section~\ref{sec:ff}).

\subsection*{Organization}
\begin{figure}[htbp]
\centering
\begin{tikzpicture}[x=0.93cm,y=1cm]
  \node[box=3.3cm] (P) at (0,0) {\textbf{Props.~\ref{prop:acyclic}, \ref{prop:obstruction}}\\ annihilable groups; no nontrivial quotient with KLH};
  \node[box=3.3cm] (BDS) at (8.4,0) {Brandenburg--\\Dyer--Strebel (Thm.~\ref{thm:BDS}):\\ superperfect\\ normal subgroup \mbox{$P\le M$}};
  \node[box=3.3cm] (C) at (12.6,0) {change of coefficients (Thm.~\ref{thm:kurosh}, Cor.~\ref{cor:PF}, Prop.~\ref{prop:PH})};
  \node[box=3.3cm] (A) at (0,-2.6) {Thm.~\ref{thm:main}\\ perfect kernels\\ (descent, Prop.~\ref{prop:descent})};
  \node[box=3.3cm] (TB) at (4.2,-2.6) {\textbf{Theorem B}\\ (Thm.~\ref{thm:thick}, Cor.~\ref{cor:thickhtpy})\\ complexes in\\ $3$-manifolds};
  \node[box=3.3cm] (B) at (8.4,-2.6) {\textbf{Theorem C} (Thm.~\ref{thm:freeprod})\\ virtually $PD_3$ factors and factors with \mbox{$\rho(G_i)=G_i$}};
  \node[box=3.3cm] (T) at (12.6,-2.6) {Thm.~\ref{thm:treegroups}\\ trees of groups and factors of geometric dimension at most two};
  \node[box=3.3cm] (H) at (3.0,-5.4) {Howie: elements of finite order (Thm.~\ref{thm:howietorsion}, Cor.~\ref{cor:fgperfect}); locally indicable groups~\cite{How79,HoS85}};
  \node[box=3.3cm] (M3) at (8.4,-5.4) {\textbf{Theorem A} (Cors.~\ref{cor:vPD3}, \ref{cor:3mfd}, \ref{cor:G237}, \ref{cor:compact3mfd}, \ref{cor:scott})\\ compact $3$-manifold groups; f.g.\ subgroups of $3$-manifold groups, $G(2,3,7)$};
  \node[box=3.3cm] (FF) at (12.6,-5.4) {free-by-finite groups: necessary conditions, Thm.~\ref{thm:ff}; WC cases, Cor.~\ref{cor:ff}};
  \draw[arr] (P) -- (A);
  \draw[arr] (P) -- (TB);
  \draw[arr] (BDS) -- (B);
  \draw[arr] (BDS) -- (T);
  \draw[arr,preaction={draw=white,line width=3pt,shorten <=4pt,shorten >=4pt}] (C) -- (B);
  \draw[arr] (C) -- (T);
  \draw[arr] (C.east) -- ++(0.45,0) |- (FF.east);
  \draw[arr] (B) -- (M3);
  \draw[arr] (T) -- (M3);
  \draw[arr] (H) -- (M3);
  \draw[darr] (M3.north west) -- (TB.south east);
  \draw[arr] (P.north) -- (0,1.45) -| (C.north);
  \draw[thick] (A.south) -- (0,-6.95);
  \draw[arr] (0,-6.95) -| (FF.south);
  \node[font=\footnotesize,fill=white,inner sep=1pt] at (0,-4.6) {Cor.~\ref{cor:finite}};
\end{tikzpicture}
\caption{Logical structure of the main results. Propositions~\ref{prop:acyclic} and~\ref{prop:obstruction} also supply the annihilability obstruction used in the applications of Section~\ref{sec:groups}. Theorem~\ref{thm:main} enters the applications only through Corollary~\ref{cor:finite}, which is used in Theorem~\ref{thm:ff}; Theorem~A does not use it. The dashed arrow indicates that Theorem~B also follows from Theorem~A, through Corollary~\ref{cor:compact3mfd}; the proof in Section~\ref{sec:3mfd} does not use the theorem of Brandenburg, Dyer and Strebel.}\label{fig:structure}
\end{figure}
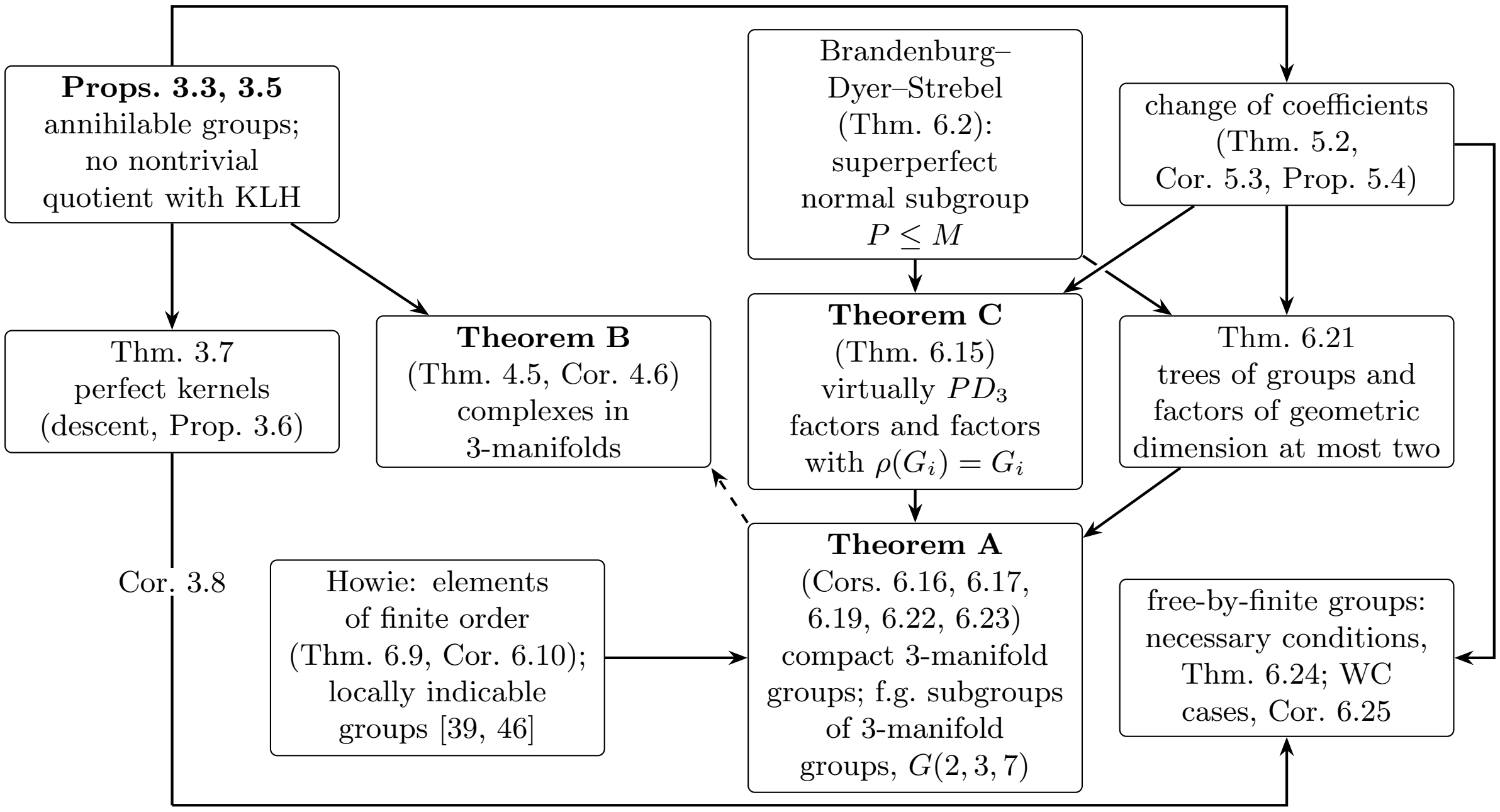

Section~\ref{sec:prelim} collects conventions, equations over groups, Howie's dictionary and Adams's subgroup. Section~\ref{sec:annihilable} introduces annihilable groups, proves the descent proposition and Theorem~\ref{thm:main}, and draws the immediate consequences. Section~\ref{sec:3mfd} proves Theorem~B; it uses only Sections~\ref{sec:prelim} and~\ref{sec:annihilable}, and it shows the new tool at work before the group-theoretic machinery is developed. Section~\ref{sec:coeff} develops the change of coefficients. Section~\ref{sec:groups} applies these results, together with the theorem of Brandenburg, Dyer and Strebel, to obtain the Whitehead condition for the groups above; it contains Theorems~A and~C. Section~\ref{sec:remain} lists open questions. Appendix~\ref{app:KLH} records what follows if the Kervaire--Laudenbach--Howie conjecture holds. Figure~\ref{fig:structure} shows how the main results depend on one another, and Table~\ref{tab:groups} in Section~\ref{sec:groups} lists the classes of groups for which the Whitehead condition is proved.

\section{Preliminaries}\label{sec:prelim}

\subsection{Complexes and covers}
A \emph{$2$-complex} is a connected CW complex of dimension at most $2$, possibly with infinitely many cells. Homology has integer coefficients unless other coefficients are indicated. Complexes of higher dimension and $3$-manifolds occur in Lemma~\ref{lem:preimage}, in the proof of Proposition~\ref{prop:descent}, in Section~\ref{sec:3mfd}, and in Section~\ref{sec:groups}. For a $2$-complex $X$, $\pi_2X\cong H_2(\widetilde X)$ by Hurewicz, so $X$ is aspherical if and only if $H_2(\widetilde X)=0$. As in the introduction, for $N\trianglelefteq\pi_1X$ we write $X_N$ for the connected regular cover with $\pi_1(X_N)=N$; for an arbitrary subgroup $Q\le\pi_1X$, $X_Q$ denotes the corresponding connected, possibly non-regular, cover. Following~\cite{Ha94}, $X$ is \emph{$Q$-Cockcroft} if the Hurewicz map $\pi_2X\cong\pi_2X_Q\to H_2(X_Q;\Z)$ is zero, and \emph{Cockcroft} if it is $\pi_1X$-Cockcroft, that is, if the Hurewicz map $\pi_2X\to H_2(X;\Z)$ is zero.

We use repeatedly that for a subcomplex $A$ of a $2$-complex $X$ and any coefficient ring $R$, the map $H_2(A;R)\to H_2(X;R)$ is injective. Indeed, there are no $3$-cells, so $H_2=\ker\partial_2$ on cellular chains, and $C_2(A;R)\subseteq C_2(X;R)$.

The presentation complex of a presentation has one $0$-cell, one $1$-cell for each generator and one $2$-cell for each relator. We write $b_1(X)=\dim_\Q H_1(X;\Q)$, and similarly $b_1(G)$ for a group $G$. The \emph{cohomological dimension} $\cd G$ and the \emph{geometric dimension} $\gd G$ of a group $G$ have their usual meaning~\cite{Br82}; thus $\gd G\le2$ means that $G$ is the fundamental group of an aspherical $2$-complex.

\begin{lemma}\label{lem:preimage}
Let $K\subseteq X$ be connected CW complexes and $M=\ker(\pi_1K\to\pi_1X)$. Every component of the preimage of $K$ in $\widetilde X$ is a copy of $K_M$, and $\pi_1X$ permutes these components transitively; the stabilizer of a component is a conjugate of the image of $\pi_1K$, so the components are indexed by $\pi_1X/\im(\pi_1K)$.
\end{lemma}

\begin{proof}
The preimage is a covering space of $K$. A loop in $K$ lifts to a closed loop in $\widetilde X$ exactly when it is trivial in $\pi_1X$, so the component through a base lift is the cover with group $M$. Deck transformations act transitively on the fiber.
\end{proof}

\begin{lemma}\label{lem:surjective}
Let $K\subseteq L$ be $2$-complexes and $\Lambda=\im(\pi_1K\to\pi_1L)$. If $L'\to L$ is the covering with $\pi_1L'=\Lambda$, then $K$ lifts homeomorphically to a subcomplex of $L'$, the induced map $\pi_1K\to\pi_1L'$ is onto, and its kernel equals $\ker(\pi_1K\to\pi_1L)$. If $L$ is aspherical, so is $L'$.
\end{lemma}

\begin{proof}
The component of the preimage of $K$ through a base lift is the cover of $K$ corresponding to the preimage of $\Lambda$ in $\pi_1K$, which is all of $\pi_1K$; so it maps homeomorphically onto $K$. The remaining statements are immediate since $\pi_1L'\to\pi_1L$ is injective and $\widetilde{L'}=\widetilde L$.
\end{proof}

\begin{lemma}\label{lem:freeab}
The following hold.
\begin{enumerate}
\item Let $D$ be a connected subcomplex of an acyclic $2$-complex $X$. Then $H_2(D)=0$ and $H_1(D)\cong H_2(X,D)$ is free abelian. In particular $D$ is acyclic if and only if \mbox{$H_1(D;\Q)=0$}.
\item Let $K\subseteq L$ be $2$-complexes with $L$ aspherical, and $M=\ker(\pi_1K\to\pi_1L)$. Then $M^{\ab}$ is free abelian. In particular $M^{\ab}\otimes\Q=0$ if and only if $M$ is perfect.
\end{enumerate}
\end{lemma}

\begin{proof}
(1) $H_2(D)$ injects into $H_2(X)=0$. The exact sequence $0=H_2(X)\to H_2(X,D)\to H_1(D)\to H_1(X)=0$ identifies $H_1(D)$ with $H_2(X,D)$. As there are no $3$-cells, $H_2(X,D)$ is the group of relative $2$-cycles, a subgroup of the free abelian group $C_2(X,D)$. (2) By Lemma~\ref{lem:preimage}, $K_M$ is a subcomplex of the contractible complex $\widetilde L$, so $M^{\ab}=H_1(K_M)$ is free abelian by (1).
\end{proof}

\subsection{Equations over groups}
Let $G$ be a group and $F=F(Y)$ the free group on a set $Y$ of unknowns. A \emph{system} over $G$ in the unknowns $Y$ is an indexed family $S=(s_i)_{i\in I}$ of elements of $G*F(Y)$, read as equations $s_i=1$. We write $s\in S$ for its members and $\Z^{(S)}$ for the free abelian group $\Z^{(I)}$ with basis $I$. Repetitions are allowed and matter: the presentation complex of $\langle x\mid x,x\rangle$ has $H_2\cong\Z$, whereas that of $\langle x\mid x\rangle$ is contractible. The same convention applies to the relators of presentations. The \emph{solution group} of the system $S$ is
\[
\Gamma(G;S)=(G*F(Y))/\nc{S}.
\]
The \emph{exponent map} of $S$ is the homomorphism
\[
\varepsilon_S\colon \Z^{(S)}\to\Z^{(Y)},\qquad s\mapsto \bigl(\text{exponent sum of } y \text{ in } s\bigr)_{y\in Y},
\]
computed through $G*F(Y)\to F(Y)\to\Z^{(Y)}$. Its matrix, with one row for each member of $S$, is the \emph{exponent matrix} of $S$. The system is \emph{independent} (or \emph{nonsingular}) if $\varepsilon_S\otimes\Q$ is injective, that is, if every finite subfamily of rows of the exponent matrix, counted with repetitions, is linearly independent over $\Q$. We say that $S$ is \emph{solvable over $G$} if the canonical map $G\to\Gamma(G;S)$ is injective; equivalently, $S$ has a solution in some overgroup of $G$. Following~\cite{KT17,NT22}, the \emph{content} of $S$ is its image $\cnt(S)=(\cnt(s))_{s\in S}$ under $G*F(Y)\to F(Y)$, and the \emph{content complex} of $S$ is the presentation complex of $\langle Y\mid\cnt(S)\rangle$.

\begin{conjecture}[Kervaire--Laudenbach--Howie {\cite{How81}}]\label{conj:howie}
Every independent system over every group $G$ is solvable over $G$.
\end{conjecture}

\begin{definition}\label{def:KLH}
A group $G$ \emph{satisfies KLH} if every independent system over $G$ is solvable over $G$.
\end{definition}

The case of one equation in one unknown is the Kervaire--Laudenbach conjecture. A group $G$ is known to satisfy KLH in the following cases.
\begin{itemize}
\item $G$ is locally residually finite: by the theorem of Gerstenhaber and Rothaus~\cite{GR62} for finite groups, with Lemma~\ref{lem:KLHclosure}(2) and~(3) below; see Rothaus~\cite{Ro77},~\cite[\S1]{How81} and~\cite[p.~321]{Bo93}.
\item $G$ is a subgroup of a compact connected Lie group~\cite{GR62}.
\item $G$ is locally indicable: Howie~\cite{How81}.
\item $G$ is hyperlinear. A group is \emph{hyperlinear}, equivalently \emph{Connes-embeddable}, if it embeds in a metric ultraproduct of the unitary groups $U(n)$ with the normalized Hilbert--Schmidt metric; amenable and, more generally, sofic groups are hyperlinear~\cite{Pe08}. For hyperlinear $G$ the property holds for one equation in one unknown by Pestov~\cite[Corollary~10.4]{Pe08}, and for systems by~\cite[Theorem~1.2 and Lemma~2.1]{NT22}, where it is credited to Gerstenhaber and Rothaus and to Pestov; see also~\cite{KT17}.
\end{itemize}
Two partial results should also be mentioned. For one equation in one unknown with exponent sum $\pm1$, solvability holds over every torsion-free group (Klyachko~\cite{Kl93}). Systems that are independent modulo a prime $p$ are solvable over locally $p$-indicable groups (Gersten~\cite[Corollary~7.7]{Ge83}; see also Krsti\'c~\cite{Kr85}). Gersten states this for finite systems; infinite systems follow by the argument of Lemma~\ref{lem:locality}, which applies verbatim to independence modulo $p$.

\begin{lemma}[Locality]\label{lem:locality}
If every finite independent system over $G$ is solvable over $G$, then every independent system over $G$ is solvable over $G$.
\end{lemma}

\begin{proof}
If $g\in G$ dies in $\Gamma(G;S)$, then $g$ is a product of finitely many conjugates of elements of $S^{\pm1}$ in $G*F(Y)$. Let $S_0\subseteq S$ be the finitely many relators used and $Y_0\subseteq Y$ the finitely many unknowns occurring in them and in the conjugators. Then $g\in\nc{S_0}$ in $G*F(Y_0)$, and $S_0$ is a finite independent system. Hence $g=1$.
\end{proof}

The same argument appears as~\cite[Remark~5.1]{OAI-H}. Part~(2) of the next lemma is a weak form of Howie's theorem that $G$ satisfies KLH as soon as every finitely generated non-indicable subgroup of $G$ does~\cite[Theorem~4.1]{How81}.

\begin{lemma}\label{lem:KLHclosure}
Let $\mathcal K$ be the class of groups satisfying KLH.
\begin{enumerate}
\item $\mathcal K$ is closed under subgroups.
\item $\mathcal K$ is local: $G\in\mathcal K$ if and only if every finitely generated subgroup of $G$ is in $\mathcal K$.
\item $\mathcal K$ is closed under residual constructions: if for every $g\neq1$ in $G$ there is a homomorphism $\varphi\colon G\to Q$ with $Q\in\mathcal K$ and $\varphi(g)\neq1$, then $G\in\mathcal K$. In particular $\mathcal K$ is closed under direct products, restricted or unrestricted, and under subdirect products.
\end{enumerate}
\end{lemma}

\begin{proof}
(1) Let $H\le G$ with $G\in\mathcal K$, and let $S$ be an independent system over $H$. It is also an independent system over $G$, and the inclusion $H*F(Y)\to G*F(Y)$ induces a homomorphism $\Gamma(H;S)\to\Gamma(G;S)$ extending $H\le G$. An element of $H$ that dies in $\Gamma(H;S)$ therefore dies in $\Gamma(G;S)$, so it is trivial.

(2) Let $S$ be a finite independent system over $G$. Its coefficients lie in a finitely generated subgroup $H\le G$, and $\Gamma(G;S)$ is the pushout $G*_H\Gamma(H;S)$. If $H\in\mathcal K$, then $H\to\Gamma(H;S)$ is injective, so this pushout is an amalgamated free product, into which $G$ embeds. Lemma~\ref{lem:locality} handles infinite systems. The converse is (1).

(3) Let $S$ be independent over $G$ and $g\neq1$ in $G$, and choose $\varphi\colon G\to Q$ as in the hypothesis. The system $\varphi(S)$ over $\varphi(G)\le Q$ has the same exponent map as $S$, hence is independent, and $\varphi(G)\in\mathcal K$ by (1). So $\varphi(g)$ survives in $\Gamma(\varphi(G);\varphi(S))$, which is a quotient of $\Gamma(G;S)$ compatibly with $\varphi$; hence $g$ survives in $\Gamma(G;S)$. A direct or subdirect product of groups in $\mathcal K$ is residually in $\mathcal K$ via the projections.
\end{proof}

Since finite, locally indicable and hyperlinear groups satisfy KLH, as recalled above, and amenable and sofic groups are hyperlinear, Lemma~\ref{lem:KLHclosure} shows that $\mathcal K$ contains all residually finite, residually locally indicable and residually hyperlinear groups, in particular all residually amenable and all residually sofic groups, together with their subgroups and directed unions. Below we refer to this list simply as \emph{the groups of Lemma~\ref{lem:KLHclosure}}.

\subsection{Howie's dictionary}\label{sec:dictionary}

\begin{lemma}\label{lem:dictionary}
Let $K\subseteq L$ be $2$-complexes. Choose a maximal tree $T_K$ of $K$ and a maximal tree $T\supseteq T_K$ of $L$. Then:
\begin{enumerate}
\item $T\cap K=T_K$, and $L/T\supseteq K/T_K$ is a pair of one-vertex complexes homotopy equivalent to $(L,K)$.
\item The $1$-cells $Y$ of $L/T$ not in $K/T_K$ and the attaching words $S$ of the $2$-cells not in $K/T_K$, indexed by these $2$-cells, define a system $S$ over $\pi_1K$ in the unknowns $Y$, and $\pi_1L\cong\Gamma(\pi_1K;S)$, compatibly with the inclusion. We call $S$ a \emph{system of the pair} $K\subseteq L$.
\item The relative cellular chain complex of $(L/T,K/T_K)$ is $0\to\Z^{(S)}\xrightarrow{\varepsilon_S}\Z^{(Y)}\to 0$. Hence
\[
H_2(L,K;R)\cong\ker(\varepsilon_S\otimes R),\qquad H_1(L,K;R)\cong\operatorname{coker}(\varepsilon_S\otimes R)
\]
for any coefficient ring $R$. In particular $S$ is independent if and only if $H_2(L,K;\Q)=0$.
\end{enumerate}
\end{lemma}

\begin{proof}
(1) $T\cap K$ is a forest in $K$ containing the maximal tree $T_K$; any further edge of $K$ would close a cycle with $T_K$, so $T\cap K=T_K$. Collapsing contractible subcomplexes is a homotopy equivalence of pairs.

(2) This is van Kampen's theorem applied to the cells of $L/T$ outside $K/T_K$. The attaching words of the new $2$-cells lie in $\pi_1\bigl(K^{(1)}/T_K\bigr)*F(Y)$, and we push them to $\pi_1K*F(Y)$.

(3) Both complexes have the same single vertex, so relative $0$-chains vanish. The cellular boundary of a $2$-cell in a one-vertex complex records the exponent sums of its attaching word, and in the relative complex only the new $1$-cells survive.
\end{proof}

By Lemma~\ref{lem:dictionary}(2), the solution group of a system of the pair is $\pi_1L$ for every choice of maximal trees, and by Lemma~\ref{lem:dictionary}(3), independence does not depend on the choices; we therefore speak of the system of the pair.

Thus independent systems over $\pi_1K$ correspond to pairs $K\subseteq L$ with $H_2(L,K;\Q)=0$, and the statement that $\pi_1K$ satisfies KLH says precisely that all such pairs are $\pi_1$-injective~\cite{How81}.

\subsection{Locally indicable groups and Adams's subgroup}

\begin{definition}\label{def:adams}
A group is \emph{locally indicable} if every nontrivial finitely generated subgroup of it maps onto $\Z$. A group $Q$ is \emph{conservative} if every homomorphism $f\colon E\to E'$ of finitely generated projective $\Z Q$-modules such that $1\otimes f\colon\Z\otimes_{\Z Q}E\to\Z\otimes_{\Z Q}E'$ is injective is itself injective~\cite[2.1]{Ge83}. \emph{Adams's subgroup} of a group $G$ is the smallest normal subgroup of $G$ with locally indicable quotient.
\end{definition}

Conservativity is due to Adams~\cite{Ad55}, who formulated it through coverings: for every regular covering $\widehat X\to X$ of $2$-complexes with covering group $Q$ and every abelian group $A$, $H_2(X;A)=0$ implies $H_2(\widehat X;A)=0$. By the theorems of Howie and Schneebeli~\cite[Theorems~1 and~2]{HS83} and of Gersten~\cite[Theorem~4.1]{Ge83}, this covering condition, the module condition of Definition~\ref{def:adams}, and local indicability are equivalent; the implication from conservativity to local indicability is due to Strebel~\cite{St74}. See~\cite[\S6]{Bo93}.

Adams's subgroup exists and is characteristic. Indeed, it is the intersection of all normal subgroups with locally indicable quotient. The quotient by this intersection embeds in a product of locally indicable groups. Such a product is locally indicable, because a nontrivial finitely generated subgroup of it has a nontrivial finitely generated image in some factor; this image maps onto $\Z$, and hence so does the subgroup. So Adams's subgroup is also the smallest normal subgroup with conservative quotient, the conservative radical of~\cite[\S6]{Bo93}, and the locally indicable residual of~\cite[\S3.1]{HS83}.

\section{Annihilable groups and perfect kernels}\label{sec:annihilable}

\subsection{Annihilable groups}

\begin{definition}\label{def:annihilable}
A group $N$ is \emph{annihilable} if there is an independent system $S$ over $N$ in some set of unknowns $Y$ with $\Gamma(N;S)=1$. We then say that $S$ \emph{annihilates} $N$, and call $S$ an \emph{annihilating system} for $N$.
\end{definition}

The trivial group is annihilable, by the empty system.

\begin{proposition}\label{prop:unimodular}
Let $S$ be an independent system over $N$ in unknowns $Y$ with $\Gamma(N;S)=1$. Then the exponent map $\varepsilon_S\colon\Z^{(S)}\to\Z^{(Y)}$ is an isomorphism, and $N$ is perfect. In particular, if $S$ is finite, then $Y$ is finite, $|S|=|Y|$, and the exponent matrix of $S$ has determinant $\pm1$.
\end{proposition}

\begin{proof}
Killing $N$ maps $\Gamma(N;S)$ onto $\langle Y\mid\cnt(S)\rangle$, where $\cnt(S)$ is the image of $S$ under $N*F(Y)\to F(Y)$, the content of $S$ (Section~\ref{sec:prelim}); so $\langle Y\mid\cnt(S)\rangle$ is trivial, and its abelianization $\operatorname{coker}\varepsilon_S$ vanishes. Since $\varepsilon_S\otimes\Q$ is injective and $\Z^{(S)}$ is torsion-free, $\varepsilon_S$ is injective. For perfectness, abelianize: $\Gamma(N;S)^{\ab}$ is the quotient of $N^{\ab}\oplus\Z^{(Y)}$ by the subgroup generated by the images $(c(s),\varepsilon_S(s))$ of the equations, where $c(s)\in N^{\ab}$ is the image of $s$ under the map killing $Y$, and $c$ is extended linearly to $\Z^{(S)}$. As $\varepsilon_S$ is an isomorphism, this subgroup is the graph of $c\circ\varepsilon_S^{-1}\colon\Z^{(Y)}\to N^{\ab}$, and the quotient is isomorphic to $N^{\ab}$ via $(a,v)\mapsto a-c(\varepsilon_S^{-1}v)$. Since $\Gamma(N;S)=1$, $N^{\ab}=0$.
\end{proof}

\begin{proposition}\label{prop:acyclic}
Let $D$ be an acyclic $2$-complex. Then $D$ is a subcomplex of a contractible $2$-complex if and only if $\pi_1D$ is annihilable.
\end{proposition}

\begin{proof}
Suppose $D\subseteq X$ with $X$ contractible. The exact sequence of the pair gives
\[
0=H_2(X)\to H_2(X,D)\to H_1(D)=0,
\]
and likewise with rational coefficients. By Lemma~\ref{lem:dictionary} the system $S$ of the pair over $\pi_1D$ is independent, and $\Gamma(\pi_1D;S)\cong\pi_1X=1$.

Conversely, let $S$ be an independent system over $\pi_1D$ in unknowns $Y$ with trivial solution group. Attach to $D$, at a base vertex, one loop for each unknown, and one $2$-cell along each word of $S$, reading each coefficient as a based edge loop in $D$. This gives a $2$-complex $X\supseteq D$ in which $X\smallsetminus D$ has one cell per unknown and one per equation. By van Kampen, $\pi_1X=\Gamma(\pi_1D;S)=1$. By Lemma~\ref{lem:dictionary}, $H_2(X,D;\Z)=\ker\varepsilon_S=0$, since $\varepsilon_S$ is injective over $\Q$ and $\Z^{(S)}$ is torsion-free. From $0=H_2(D)\to H_2(X)\to H_2(X,D)=0$ we get $H_2(X)=0$. A simply connected $2$-complex with $H_2=0$ is contractible by the Hurewicz and Whitehead theorems.
\end{proof}

The forward direction is essentially the argument of Brady, Leary and Nucinkis~\cite[Proposition~5]{BLN01}, who combined it with the theorem of Gerstenhaber and Rothaus.

\begin{proposition}\label{prop:closure}
The following hold.
\begin{enumerate}
\item A quotient of an annihilable group is annihilable.
\item If $A\trianglelefteq G$ and both $A$ and $G/A$ are annihilable, then $G$ is annihilable.
\item If a group $N$ is generated by a family of annihilable subgroups, then $N$ is annihilable. In particular free products and directed unions of annihilable groups are annihilable.
\end{enumerate}
\end{proposition}

\begin{proof}
(1) Let $S$ annihilate $N$ in unknowns $Y$ and let $\varphi\colon N\to Q$ be onto. Applying $\varphi*\mathrm{id}$ to $S$ gives a system $\varphi(S)$ over $Q$ with the same exponent map, hence independent. The map $\varphi*\mathrm{id}$ induces a surjection $\Gamma(N;S)\to\Gamma(Q;\varphi(S))$, so the latter is trivial.

(2) Put $Q=G/A$. Let $S_A$ annihilate $A$ in unknowns $Y_A$, and let $S_Q$ annihilate $Q$ in unknowns $Y_Q$, with $Y_A\cap Y_Q=\emptyset$. Choose preimages in $G$ of the coefficients of $S_Q$; this turns $S_Q$ into a system $S_Q^\sharp$ over $G$ in the unknowns $Y_Q$. The system $S=S_A\sqcup S_Q^\sharp$ over $G$ in unknowns $Y_A\sqcup Y_Q$ has block-diagonal exponent map, so it is independent. In $\Gamma(G;S)$ the image of $A*F(Y_A)$ factors through $\Gamma(A;S_A)=1$, so $A$ and $Y_A$ die. Since $S_A\subseteq\nc{A,Y_A}$, it follows that
\[
\Gamma(G;S)=\bigl(G*F(Y_A)*F(Y_Q)\bigr)/\nc{A,\;Y_A,\;S_Q^\sharp}\;\cong\;\Gamma(Q;S_Q)=1.
\]

(3) Let $N=\langle N_k:k\in I\rangle$ with $S_k$ annihilating $N_k$ in unknowns $Y_k$, the sets $Y_k$ pairwise disjoint. Regard each $S_k$ as a system over $N$ via $N_k\le N$. The disjoint union $S=\bigsqcup_kS_k$ in unknowns $\bigsqcup_kY_k$ has block-diagonal exponent map, so it is independent. In $\Gamma(N;S)$ the image of each $N_k*F(Y_k)$ factors through $\Gamma(N_k;S_k)=1$. Since the $N_k$ and the $Y_k$ generate, $\Gamma(N;S)=1$.
\end{proof}

\begin{proposition}\label{prop:obstruction}
Let $N\neq1$ be annihilable. Then:
\begin{enumerate}
\item $N$ does not satisfy KLH; in fact some finite independent system over $N$ is not solvable over $N$.
\item No nontrivial quotient of $N$ satisfies KLH.
\item In particular $N$ is perfect, admits no nontrivial homomorphism into a compact Lie group (equivalently, no nontrivial finite-dimensional unitary representation), and has no nontrivial quotient among the groups of Lemma~\textup{\ref{lem:KLHclosure}}.
\end{enumerate}
\end{proposition}

\begin{proof}
(1) $N$ dies in $\Gamma(N;S)=1$. By the proof of Lemma~\ref{lem:locality}, a finite subsystem of $S$ already kills some nontrivial element of $N$. (2) follows from (1) and Proposition~\ref{prop:closure}(1). For (3), perfectness is Proposition~\ref{prop:unimodular}. Let $\varphi\colon N\to C$ be a homomorphism to a compact Lie group, and embed $C$ in some unitary group $U(n)$. Let $S$ be a finite independent system over $\varphi(N)\le U(n)$, with $m$ equations. Its exponent matrix has rank $m$, so some $m$ of its columns form an $m\times m$ submatrix with nonzero determinant. Substituting $1$ for the other unknowns gives a square system over $\varphi(N)$ with this submatrix as exponent matrix. By~\cite{GR62}, the square system has a solution in $U(n)$, and hence so does $S$. Therefore $\varphi(N)\to\Gamma(\varphi(N);S)$ is injective. So $\varphi(N)$ satisfies KLH by Lemma~\ref{lem:locality}, and $\varphi(N)=1$ by (2). The last assertion is (2).
\end{proof}

For finite groups, Propositions~\ref{prop:acyclic} and~\ref{prop:obstruction} recover the theorem of Brady, Leary and Nucinkis \cite[Proposition~5]{BLN01} recalled in Section~\ref{sec:intro}; see also~\cite[Proposition~A.3]{SC20}.

\subsection{Descent}\label{sec:descent}

The following is a one-step version of the descent construction of Bartholdi and Mikhailov~\cite[Proposition~4.1]{BM26}, specialized to a contractible target.

\begin{proposition}[Descent]\label{prop:descent}
Let $K$ be a $2$-complex, $G=\pi_1K$, $N\trianglelefteq G$, and suppose that $D=K_N$ is acyclic with covering map $p\colon D\to K$. Let $X$ be a contractible $2$-complex containing $D$ as a subcomplex, where $D$ carries the cell structure lifted from $K$, so that $p$ is cellular. Let
\[
L=K\cup_pX
\]
be the pushout of $K\xleftarrow{\,p\,}D\subseteq X$: the cells of $K$ together with the cells of $X\smallsetminus D$, whose attaching maps are composed with $p$ on $D$. Then $L$ is an aspherical $2$-complex containing $K$ as a subcomplex, $\pi_1L\cong G/N$, and $\ker(\pi_1K\to\pi_1L)=N$. If $K$ is finite and $X\smallsetminus D$ has finitely many cells, then $L$ is finite, even when $D=K_N$ is infinite.
\end{proposition}

\begin{proof}
The cellular structure and finiteness are clear, since the cells of $L$ are those of $K$ and of $X\smallsetminus D$. Since $D\subseteq X$ is a cofibration, $L$ is homotopy equivalent to the double mapping cylinder
\[
W=K\cup_{p}(D\times[0,1])\cup X,
\]
with $D\times\{0\}$ glued to $K$ by $p$ and $D\times\{1\}$ glued to $X$ by the inclusion, and this equivalence is the identity on $K$. By van Kampen,
\[
\pi_1W\cong G*_{\pi_1D}\pi_1X=G*_N1=G/\nc{N}=G/N=:\Lambda,
\]
where $\pi_1D=N\to G$ is the inclusion. So $\ker(\pi_1K\to\pi_1L)=N$.

Now compute $H_2$ of the universal cover $\widetilde W$, which has deck group $\Lambda$. Subdivide the cylinder at $\tfrac12$, and write $W=W_U\cup W_V$, where
\[
W_U=K\cup_p\bigl(D\times[0,\tfrac12]\bigr),\qquad W_V=\bigl(D\times[\tfrac12,1]\bigr)\cup X,\qquad W_U\cap W_V=D\times\{\tfrac12\}.
\]
Let $U$ and $V$ be the preimages of $W_U$ and $W_V$ in $\widetilde W$. They are subcomplexes, $U\cup V=\widetilde W$, and $U\cap V$ is the preimage of $D\times\{\frac12\}$.

The complex $W_V$ deformation retracts onto $X$, so it is simply connected. Hence its preimage $V$ is a disjoint union of copies of $W_V$, indexed by $\Lambda$, and each copy is contractible. The fundamental group $N$ of $D\times\{\frac12\}$ maps trivially to $\Lambda$, so $U\cap V$ is a disjoint union of copies of $D$, indexed by $\Lambda$. The mapping cylinder $W_U$ deformation retracts onto $K$, and this deformation retraction lifts to a deformation retraction of $U$ onto the preimage of $K$. By Lemma~\ref{lem:preimage}, the preimage of $K$ consists of copies of $K_N=D$ indexed by $\Lambda/\im(G)$; since $G\to\Lambda$ is onto, it is a single copy $K^\flat\cong D$. So $U$ deformation retracts onto $K^\flat$; see Figure~\ref{fig:descent}(b). Since $D$ is acyclic, Mayer--Vietoris gives
\[
\underbrace{H_2(U)\oplus H_2(V)}_{=0}\to H_2(\widetilde W)\to\underbrace{H_1(U\cap V)}_{=0}.
\]
Hence $\pi_2L\cong\pi_2W\cong H_2(\widetilde W)=0$, and the $2$-complex $L$ is aspherical.
\end{proof}

\begin{figure}[htbp]
\centering
\begin{tikzpicture}[scale=0.75]
\begin{scope}
  \draw[thick,fill=gray!8] (0,0) ellipse (2.1 and 1.35);
  \node at (-2.3,1.05) {$X$};
  \draw[fill=gray!35] (0,-0.15) ellipse (1.35 and 0.45);
  \node[font=\small] at (0,-0.15) {$D=K_N$};
  \node[font=\footnotesize,align=center] at (0,0.75) {cells of $X\smallsetminus D$};
  \draw[thick,fill=gray!35] (4.4,-0.15) ellipse (0.75 and 0.45);
  \node at (4.4,-0.15) {$K$};
  \draw[arr] (1.45,-0.15) -- node[above,font=\small]{$p$} node[below,font=\scriptsize,xshift=8pt]{covering} (3.6,-0.15);
  \node[font=\small,align=center,anchor=north] at (1.6,-3.35) {(a) $L=K\cup_pX$: the cells of $X\smallsetminus D$\\ are attached to $K$ through $p$};
\end{scope}
\begin{scope}[xshift=10.6cm]
  \foreach \ang/\name in {90/{X_{\lambda_1}},18/{X_{\lambda_2}},-54/{X_{\lambda_3}},-126/{X_{\lambda_4}},162/{X_{\lambda_5}}}{
    \begin{scope}[rotate=\ang]
      \fill[gray!20] (0.7,-0.22) rectangle (1.75,0.22);
      \draw (0.7,-0.22) -- (1.75,-0.22) (0.7,0.22) -- (1.75,0.22);
      \draw[thick,fill=gray!8] (2.35,0) ellipse (0.66 and 0.52);
    \end{scope}
    \node[font=\footnotesize] at ($(\ang:2.35)$) {$\name$};
  }
  \draw[thick,fill=gray!35] (0,0) circle (0.74);
  \node[font=\scriptsize] at (0,0) {$K^\flat\cong D$};
  \draw[dashed,red!70!black] (0,0) circle (1.25);
  \node[red!70!black,font=\footnotesize] at (-1.02,1.08) {$U$};
  \node[font=\small,align=center,anchor=north] at (0,-3.35) {(b) the universal cover $\widetilde W$ of the\\ double mapping cylinder $W\simeq L$};
\end{scope}
\end{tikzpicture}
\caption{Descent (Proposition~\ref{prop:descent}). In (b), $\widetilde W$ consists of one copy $K^\flat$ of $D$, copies of the cylinder $D\times[0,1]$, which are attached to $K^\flat$ and are pairwise disjoint outside it, and copies $X_\lambda$ of $X$, $\lambda\in\Lambda=G/N$. Inside the dashed circle is $U\simeq D$; outside it is $V\simeq\bigsqcup_\lambda X_\lambda$. The two meet along the dashed circle, in copies of $D\times\{\frac12\}$. As $D$ is acyclic and each $X_\lambda$ is contractible, Mayer--Vietoris gives $H_2(\widetilde W)=0$, so $L$ is aspherical.}\label{fig:descent}
\end{figure}

\emph{Without acyclicity.} The proof shows what happens when $D=K_N$ is not assumed acyclic; the construction of $L$, the isomorphism $\pi_1L\cong G/N$ and the kernel $N$ are unchanged. Since $D$ is a subcomplex of the contractible $2$-complex $X$, still $H_2(D)=0$; put $A=H_1(D)=N^{\ab}$. The same Mayer--Vietoris sequence gives
\[
0\to\pi_2L\to\bigoplus_{\lambda\in\Lambda}A\to A\to0,
\]
where the $\lambda$-summand, the first homology of a copy of $D\times\{\frac12\}$, maps to $H_1(K^\flat)=A$ by the isomorphism induced by the deformation retraction of $U$ onto $K^\flat$. It is an isomorphism because each copy of $D\times[0,\frac12]$ is attached to $K^\flat$ by a lift of $p$; such a lift is a map of regular covers of $K$ corresponding to the same subgroup $N$ of $\pi_1K$, hence a homeomorphism. Projection of the kernel onto the summands with $\lambda\neq1$ is an isomorphism, so $\pi_2L\cong\bigoplus_{\lambda\in\Lambda\smallsetminus\{1\}}A$ as abelian groups; the $\Lambda$-module structure involves the deck action on $A$. Hence $L$ is aspherical if and only if $N=G$ or $N$ is perfect. When $N=G$, we have $L=X$. Thus, when $N\neq G$, perfectness of $N$ is necessary and sufficient for this descent construction to produce an aspherical complex. For example, the double cover $S^1\to S^1$ with $X=D^2$ gives $L=\RP^2$, with $\pi_2L\cong\Z$.

\subsection{The characterization}\label{sec:main}

\begin{theorem}\label{thm:main}
Let $K$ be a $2$-complex, $G=\pi_1K$, and $N\trianglelefteq G$. The following are equivalent:
\begin{enumerate}[label=\textup{(\roman*)}]
\item $K$ is a subcomplex of an aspherical $2$-complex $L$ with $\ker(\pi_1K\to\pi_1L)=N$ and $N$ perfect;
\item $K_N$ is acyclic and $N$ is annihilable.
\end{enumerate}
In \textup{(ii)$\Rightarrow$(i)} one may take $\pi_1L\cong G/N$, and $L$ finite if $K$ is finite and $N$ is annihilated by a finite system.
\end{theorem}

\begin{proof}
(i)$\Rightarrow$(ii). By Lemma~\ref{lem:preimage}, $K_N$ is a subcomplex of the contractible complex $\widetilde L$. Hence $H_2(K_N)\hookrightarrow H_2(\widetilde L)=0$, and $H_1(K_N)=N^{\ab}=0$ since $N$ is perfect. So $K_N$ is acyclic, and $N=\pi_1(K_N)$ is annihilable by Proposition~\ref{prop:acyclic}.

(ii)$\Rightarrow$(i). By Proposition~\ref{prop:acyclic}, $D=K_N$ embeds in a contractible $2$-complex $X$, and $X\smallsetminus D$ is finite if the system is finite, since then the unknowns are finite in number by Proposition~\ref{prop:unimodular}. Apply Proposition~\ref{prop:descent}, the one-step version of the descent construction of Bartholdi and Mikhailov~\cite[Proposition~4.1]{BM26}; it also gives $L$ finite when $K$ is. Note that $N$ is perfect because $H_1(K_N)=0$.
\end{proof}

In the construction of (ii)$\Rightarrow$(i), $L\smallsetminus K$ has one $1$-cell for each unknown and one $2$-cell for each equation of the annihilating system, and these are equinumerous by Proposition~\ref{prop:unimodular}. So if $K$ is finite and $N$ is annihilated by a finite system, then $L$ is a finite aspherical $2$-complex with $\chi(L)=\chi(K)$.

The force of Theorem~\ref{thm:main} is that a perfect kernel is annihilable, so that Proposition~\ref{prop:obstruction} applies to it.

\begin{corollary}[Beckmann {\cite{Be80t}} for locally finite kernels; cf.\ Cockcroft {\cite[Theorem~1(ii)]{Co54}}]\label{cor:finite}
Let $K$ be a subcomplex of an aspherical $2$-complex $L$, and let $M=\ker(\pi_1K\to\pi_1L)$. Suppose that $M$ satisfies KLH and that $M$ is perfect or a torsion group. Then $M=1$ and $K$ is aspherical. This applies, in particular, when $M$ is perfect and is one of the groups of Lemma~\textup{\ref{lem:KLHclosure}}, and when $M$ is locally finite.

Consequently, if a subcomplex of an aspherical $2$-complex has finite fundamental group, then it is contractible. Hence no $2$-complex that contains a subcomplex with nontrivial finite fundamental group is a subcomplex of an aspherical $2$-complex.
\end{corollary}

\begin{proof}
A torsion group $M$ is perfect. Indeed, $M^{\ab}$ is a torsion group, and it is free abelian by Lemma~\ref{lem:freeab}(2), so $M^{\ab}=0$. By Theorem~\ref{thm:main}, $M$ is annihilable, so $M=1$ by Proposition~\ref{prop:obstruction}(1). Then $\widetilde K$ embeds in $\widetilde L$, and $K$ is aspherical. A locally finite group is locally residually finite, hence satisfies KLH by Rothaus~\cite{Ro77}, building on Gerstenhaber and Rothaus~\cite{GR62}. For the last statements, let $K_0$ be a subcomplex of an aspherical $2$-complex $L$ with finite fundamental group. The group $\pi_1L$ is torsion-free, since it has a finite-dimensional $K(\pi,1)$; so the finite group $\pi_1K_0$ maps trivially to $\pi_1L$ and is the whole kernel of $\pi_1K_0\to\pi_1L$. This kernel is locally finite and hence trivial by the first part. Then $K_0$ is simply connected and aspherical, hence contractible.
\end{proof}

Beckmann's proof for locally finite kernels~\cite{Be80t}, see~\cite[Theorem~5.2]{Bo93}, also rests on the theorem of Gerstenhaber and Rothaus. Cockcroft~\cite[Theorem~1(ii)]{Co54} had shown that a finite non-aspherical $2$-complex with finite fundamental group remains non-aspherical when $2$-cells are attached to its $1$-skeleton. Dyer claimed the following~\cite[Theorem~2.1 and Corollary~2.2]{Dy93}, in the form stated in~\cite[Theorem~6.5]{Bo93}. Suppose that $K$ is a subcomplex of an aspherical $2$-complex, that $\pi_1K$ is finitely presented, and that $K_N$ is acyclic for some finite $N\trianglelefteq\pi_1K$. Then $N=1$ and $K$ is aspherical. Schafer showed that the proof is incorrect~\cite{Sc99}, and the statement remains open.

\begin{corollary}\label{cor:nonhyperlinear}
Suppose $K\subseteq L$ with $L$ aspherical, $K$ not aspherical, and $M=\ker(\pi_1K\to\pi_1L)$ perfect. Then $M$ is a nontrivial annihilable group, and therefore has all the properties in Proposition~\textup{\ref{prop:obstruction}}. In particular some finitely generated subgroup of $M$ does not satisfy KLH, and hence is neither hyperlinear nor sofic.
\end{corollary}

\begin{proof}
If $M=1$, then $\widetilde K$ embeds in $\widetilde L$, so $H_2(\widetilde K)=0$ and $K$ is aspherical. So $M\neq1$, and $M$ is annihilable by Theorem~\ref{thm:main}, applied with $N=M$. By Proposition~\ref{prop:obstruction}(1), $M$ does not satisfy KLH, so by Lemma~\ref{lem:KLHclosure}(2) neither does some finitely generated subgroup of $M$. Hyperlinear groups, and in particular sofic groups, satisfy KLH.
\end{proof}

Non-hyperlinear and non-sofic groups have only recently been announced; see~\cite{ALT26,FF26} and the references there. Proposition~\ref{prop:obstruction}(3) says more: a nontrivial annihilable group has no nontrivial hyperlinear quotient at all.

Let $K\subseteq L$ with $L$ aspherical, let $M=\ker(\pi_1K\to\pi_1L)$, and let $N$ be Adams's subgroup of $M$ (Definition~\ref{def:adams}). Equivalently, $N$ is the intersection of the characteristic subgroups $M_\alpha$ of $M$ whose quotients $M/M_\alpha$ are conservative; this is the description used in~\cite[p.~87]{Ha94}. Being characteristic in $M$, the subgroup $N$ is normal in $\pi_1K$. Since $K_M$ is a subcomplex of the contractible complex $\widetilde L$, we have $H_2(K_M)=0$, and $H_1(K_M)$ is free abelian (Lemma~\ref{lem:freeab}(1)). By Adams's theorem in the form of~\cite[Theorem~6.2]{Bo93}, which includes an observation of Cohen~\cite[p.~103]{Coh78}, the cover $K_N$ is acyclic; see also~\cite{Ad55} and~\cite[p.~87]{Ha94}. The vanishing of $H_2(K_N)$ comes from the covering form of conservativity (the paragraph after Definition~\ref{def:adams}), applied to the regular covering $K_N\to K_M$, whose covering group $M/N$ is locally indicable. Since $H_1(K_N)=0$, the group $N=\pi_1K_N$ is perfect, and Hopf's exact sequence $H_2(K_N)\to H_2(N)\to0$ gives $H_2(N)=0$; thus $N$ is superperfect.

Three subgroups of the kernel should be kept apart here. The whole kernel $M$ is the fundamental group of the subcomplex $K_M$ of $\widetilde L$; it need not be perfect, and then $K_M$ is not acyclic. Adams's subgroup $N$ of $M$, considered above, is perfect and has acyclic cover $K_N$. The maximal perfect subgroup $P$ of $M$, the intersection of its transfinite derived series, contains $N$; it is the subgroup $P$ used by Brandenburg, Dyer and Strebel (Theorem~\ref{thm:BDS}), and its regular cover $K_P$ is also acyclic~\cite[Theorem~6.4]{Bo93}. In general, an acyclic regular cover does not make its fundamental group annihilable. For example, the dodecahedral spine $D$ of Example~\ref{ex:spines} is acyclic, but $\pi_1D=\mathrm{SL}(2,5)$ is not annihilable, by Proposition~\ref{prop:obstruction}. By Theorem~\ref{thm:main}, the group $N$ is annihilable exactly when $K$ is a subcomplex of some aspherical $2$-complex whose kernel is $N$, and the given complex $L$ is such a complex only when $N=M$. Whether Adams's subgroup is always annihilable is the following question.

\begin{question}\label{q:Q}
Let $K$ be a subcomplex of an aspherical $2$-complex $L$, and let $M=\ker(\pi_1K\to\pi_1L)$. Is Adams's subgroup of $M$ always annihilable?
\end{question}

A positive answer would make Theorem~\ref{thm:main} a characterization of all subcomplexes of aspherical $2$-complexes:
\[
\begin{gathered}
K\text{ is a subcomplex of an aspherical $2$-complex}\\
\Longleftrightarrow\\
\exists\,N\trianglelefteq\pi_1K:\quad K_N\text{ is acyclic and }N\text{ is annihilable}.
\end{gathered}
\]
The implication from right to left is Theorem~\ref{thm:main}; a positive answer supplies the other, with $N$ Adams's subgroup. This concerns the existence of an aspherical $2$-complex containing $K$, not the kernel of a given one. Combined with Conjecture~\ref{conj:howie} it would imply a positive answer to Whitehead's question: if $K$ is not aspherical, Adams's subgroup is nontrivial~\cite{Ad55}, while a nontrivial annihilable group violates the conjecture (Proposition~\ref{prop:obstruction}). Under the conjecture, a positive answer to Question~\ref{q:Q} is equivalent to the local indicability of all such kernels $M$; see Appendix~\ref{app:KLH}.

Theorem~\ref{thm:main} does not settle Question~\ref{q:Q}, for the following reason. The natural system to try is the system of the pair $K_M\subseteq\widetilde L$ (Lemma~\ref{lem:dictionary}). It is a system over $M$, not over Adams's subgroup $N$, and its solution group $\pi_1\widetilde L$ is trivial. If $M$ is perfect, this system is independent and shows that $M$ is annihilable; this is Theorem~\ref{thm:main} with $N=M$. If $M$ is not perfect, the system is not independent. Indeed, by Lemma~\ref{lem:dictionary} the kernel of its rational exponent map is $H_2(\widetilde L,K_M;\Q)$. By the exact sequence of the pair, this group is isomorphic to $H_1(K_M;\Q)\cong M^{\ab}\otimes\Q$. By Lemma~\ref{lem:freeab}(2), it is nonzero unless $M$ is perfect.

A related question of Bogley and Howie~\cite[\S10, Question~3]{Bo93} asks whether Adams's subgroup of $M$ is minimal among the subgroups $Q$ of $\pi_1K$ for which $K$ is $Q$-Cockcroft. If $M$ is locally indicable, then Adams's subgroup of $M$ is trivial, so the universal cover $\widetilde K$ is acyclic, hence contractible, and $K$ is aspherical; Howie and Schneebeli noted that it is unknown whether such kernels are always locally indicable~\cite[\S3.1]{HS83}.

\section{Complexes in three-manifolds}\label{sec:3mfd}

We show that a subcomplex of an aspherical $2$-complex is aspherical as soon as it lies in a $3$-manifold, or is homotopy equivalent to a $2$-complex that does. Recall from Section~\ref{sec:intro} that a $2$-complex $K$ lies in, or is in, a $3$-manifold $V$ if the space $K$ has a triangulation in which every closed cell of $K$ is a union of simplices, and $K$ with this triangulation is isomorphic to a subcomplex of a triangulation of $V$. Subcomplexes of $K$ then also lie in $V$. A \emph{spine} of a compact PL manifold $Q$ with nonempty boundary is a compact subpolyhedron of lower dimension onto which $Q$ collapses; it is homotopy equivalent to $Q$. For a triangulated compact connected $3$-manifold with nonempty boundary, Lemma~\ref{lem:relspine} below with $J=\emptyset$ produces a spine of dimension at most $2$. As in the rest of the paper, $2$-complexes are connected unless stated otherwise; in particular the ambient complex $L$ below is connected.

We shall subdivide $K$ so that it becomes a subcomplex of a triangulation of the $3$-manifold, and we need $K$ to remain a subcomplex of $L$ (proof of Theorem~\ref{thm:thick}). This is indeed the case. Suppose that $K$ is a subcomplex of a $2$-complex $L$ and that $K$ is subdivided. Then each old cell of $K$ is a union of new cells, so the old skeleta lie in the new ones. Hence the attaching maps of the cells of $L\smallsetminus K$ still land in the appropriate skeleta. So the cells of $L\smallsetminus K$, together with the new cells of $K$, form a CW structure on the same space $L$, in which the subdivided complex $K$ is a subcomplex. In Theorem~\ref{thm:thick} below, the complex $K$ may be infinite, and the $3$-manifold may be non-compact and may have boundary. Regular neighborhoods are taken in a second derived subdivision. A regular neighborhood of a finite subcomplex of a triangulated $3$-manifold is a compact $3$-manifold that deformation retracts onto it~\cite[Chapter~3]{RS72}. The second derived neighborhood of a locally finite subcomplex is likewise a $3$-manifold that deformation retracts onto it, since the construction is local.

The first lemma says that the property of being a subcomplex of an aspherical $2$-complex depends only on the homotopy type of the subcomplex.

\begin{lemma}\label{lem:rebuild}
Let $K\subseteq L$ be connected $2$-complexes and let $h\colon K\to K'$ be a cellular homotopy equivalence to a $2$-complex $K'$. Then there is a $2$-complex $L'\supseteq K'$, with one cell of $L'\smallsetminus K'$ for each cell of $L\smallsetminus K$, and a homotopy equivalence $L\to L'$ extending $h$. In particular, if $L$ is aspherical, or contractible, then so is $L'$.
\end{lemma}

\begin{proof}
Let $L_{(0)}=K\cup(\text{$0$-cells of }L\smallsetminus K)$ and $L_{(1)}=L_{(0)}\cup(\text{$1$-cells of }L\smallsetminus K)$. Let $L'_{(0)}$ be the disjoint union of $K'$ and the $0$-cells of $L\smallsetminus K$, and extend $h$ by the identity to $h_{(0)}\colon L_{(0)}\to L'_{(0)}$. Attach to $L'_{(0)}$ one $1$-cell for each $1$-cell of $L\smallsetminus K$, at the images under $h_{(0)}$ of its endpoints, which are $0$-cells since $h$ is cellular; call the result $L'_{(1)}$ and extend $h_{(0)}$ by the identity on the new cells to $h_{(1)}\colon L_{(1)}\to L'_{(1)}$. Then attach to $L'_{(1)}$ one $2$-cell for each $2$-cell of $L\smallsetminus K$, along the composite of its attaching map $S^1\to L_{(1)}$ with $h_{(1)}$, and extend $h_{(1)}$ by the identity on the new cells. The attaching map of a $2$-cell lands in the $1$-skeleton of $L$, and $h$ is cellular, so the composite lands in the $1$-skeleton of $L'_{(1)}$; hence $L'$ is a CW complex. At each of the three steps, the new complexes are obtained from the previous ones by attaching the same cells along attaching maps that correspond under the previous map, and the inclusion of the boundary spheres into the cells is a cofibration. Since the previous map is a homotopy equivalence, so is the new one, by the gluing theorem~\cite[7.5.7]{Br06}. Asphericity and contractibility are homotopy invariants.
\end{proof}

\begin{lemma}\label{lem:relspine}
Let $V$ be a compact connected triangulated $3$-manifold and $J\subseteq\partial V$ a subcomplex with $\partial V\not\subseteq J$. Then $V$ collapses, by a finite sequence of elementary collapses each removing a $3$-simplex and a $2$-face of it not in $J$, onto a subcomplex $D_0$ of dimension at most $2$ with $J\subseteq D_0$. In particular $V$ deformation retracts onto $D_0$, fixing $D_0$ throughout.
\end{lemma}

\begin{proof}
Let $\mathcal D$ be the graph with one vertex for each $3$-simplex of $V$ and one edge for each $2$-simplex of $V$ not in $\partial V$, joining the two $3$-simplices that contain it. The union of the open $3$-simplices and of the open $2$-simplices not in $\partial V$ is $\operatorname{int}V$ minus the $1$-skeleton. This set is connected, because a subpolyhedron of codimension $2$ does not separate a connected manifold; so $\mathcal D$ is connected. Since $\partial V$ is a closed surface, it is the union of its $2$-simplices, so some $2$-simplex $f_0\subseteq\partial V$ is not in $J$; let $\tau_0$ be the unique $3$-simplex containing it. Choose a spanning tree of $\mathcal D$, and list the $3$-simplices as $\tau_0,\tau_1,\dots,\tau_n$ so that for $i\ge1$ the neighbor of $\tau_i$ on the tree path to $\tau_0$ comes earlier; let $f_i$ be the $2$-simplex corresponding to the tree edge between them. Remove $\tau_0$ with $f_0$, then $\tau_1$ with $f_1$, and so on. When $\tau_i$ is removed, $f_i$ lies in no other remaining simplex: $f_0$ lies only in $\tau_0$, and for $i\ge1$ the other $3$-simplex containing $f_i$ has already been removed. So each step is an elementary collapse. The faces $f_i$ with $i\ge1$ are not in $\partial V\supseteq J$, and $f_0\not\subseteq J$; so no simplex of $J$ is removed, while every $3$-simplex is.
\end{proof}

\begin{lemma}\label{lem:model}
Let $Q$ be a compact connected $3$-manifold with $\partial Q\neq\emptyset$, and let $W\subseteq\operatorname{int}Q$ be a compact connected $3$-submanifold whose boundary is a $2$-sphere $S$. Take a triangulation of $Q$ in which $W$ is a subcomplex, and let $D\subseteq W$ be a subcomplex of dimension at most $2$ obtained by applying Lemma~\textup{\ref{lem:relspine}} to $W$ and the empty subcomplex. Then $Q$ is homotopy equivalent to a finite $2$-complex $Z$ that contains $D$ as a subcomplex.
\end{lemma}

\begin{proof}
Let $Q_1$ be the closure of $Q\smallsetminus W$. It is a subcomplex of the triangulation and a compact $3$-manifold with $\partial Q_1=S\sqcup\partial Q$. It is connected: as $Q$ is connected, each component of $Q_1$ meets $W$, hence meets $W\cap Q_1=S$, which is connected. Since $\partial Q\neq\emptyset$, Lemma~\ref{lem:relspine} shows that $Q_1$ deformation retracts onto a $2$-complex $D_1\supseteq S$, fixing $S$ throughout. Hence $Q=W\cup_SQ_1$ deformation retracts onto $W\cup_SD_1$. Let $r\colon W\to D$ be the retraction given by the collapse, that is, the end map of the deformation retraction, and $\sigma=r|_S\colon S\to D$. Each elementary collapse in Lemma~\ref{lem:relspine} removes a $3$-simplex and a $2$-simplex and fixes every point outside their interiors, so no edge is removed and $r$ fixes the $1$-skeleton of $W$ pointwise; hence $\sigma$ is cellular for the given triangulations of $S$ and $D$. Let
\[
Z=D\cup_\sigma D_1
\]
be the space obtained from the disjoint union of $D$ and $D_1$ by identifying each point $x$ of $S\subseteq D_1$ with $\sigma(x)\in D$. The space $W\cup_SD_1$ is obtained in the same way from $W$ and $D_1$, with the inclusion $S\to W$ in place of $\sigma$. The inclusion $S\to D_1$ of a subcomplex is a cofibration, and $r\colon W\to D$ is a homotopy equivalence with $r|_S=\sigma$. By the gluing theorem~\cite[7.5.7]{Br06}, the map $W\cup_SD_1\to Z$ that is $r$ on $W$ and the identity on $D_1$ is a homotopy equivalence. Hence $Q$ is homotopy equivalent to $Z$. Since $S$ is a subcomplex of $D_1$ and $\sigma$ is cellular, $Z$ is a finite CW complex whose cells are the cells of $D$ and the cells of $D_1$ that are not in $S$. So $Z$ is a finite $2$-complex, and it contains $D$ as a subcomplex.
\end{proof}

\begin{lemma}\label{lem:bound}
Let $Q$ be a compact connected $3$-manifold with $H_2(Q;\Z/2)=0$. Then every closed connected surface $\Sigma\subseteq\operatorname{int}Q$, PL embedded, bounds a compact connected $3$-submanifold $W\subseteq\operatorname{int}Q$, that is, $\partial W=\Sigma$. In particular $Q$ contains no PL embedded projective plane.
\end{lemma}

\begin{proof}
Subdivide so that $\Sigma$ is a subcomplex. Since $[\Sigma]=0$ in $H_2(Q;\Z/2)$, every embedded loop $\gamma\subseteq\operatorname{int}Q$ transverse to $\Sigma$ meets it in an even number of points: the number of intersection points modulo $2$ is the value on $[\gamma]$ of the class in $H^1(Q;\Z/2)$ that corresponds, under Lefschetz duality $H_2(Q,\partial Q;\Z/2)\cong H^1(Q;\Z/2)$, to the image of $[\Sigma]$. Every one-sided closed surface in $\operatorname{int}Q$, and every two-sided one that does not separate $Q$, meets some embedded loop transversely in exactly one point. Since every transverse loop meets $\Sigma$ in an even number of points, $\Sigma$ is two-sided and separates $Q$, and $Q=W\cup W'$ with $W\cap W'=\Sigma$, where $W$ and $W'$ are the closures of the two components of $Q\smallsetminus \Sigma$; the boundary of each consists of $\Sigma$ and some components of $\partial Q$. Consider the exact sequence of the pair $(Q,\Sigma)$ with coefficients in $\Z/2$,
\[
H_3(W,\Sigma;\Z/2)\oplus H_3(W',\Sigma;\Z/2)\cong H_3(Q,\Sigma;\Z/2)\longrightarrow H_2(\Sigma;\Z/2)\longrightarrow H_2(Q;\Z/2)=0.
\]
The isomorphism on the left holds by excision, since $Q=W\cup W'$ and $W\cap W'=\Sigma$. Since $H_2(Q;\Z/2)=0$, the map $H_3(Q,\Sigma;\Z/2)\to H_2(\Sigma;\Z/2)$ is onto. Since $H_2(\Sigma;\Z/2)\cong\Z/2$, at least one of the two groups $H_3(W,\Sigma;\Z/2)$ and $H_3(W',\Sigma;\Z/2)$ is nonzero. We may assume that $H_3(W,\Sigma;\Z/2)\neq0$. By Lefschetz duality $H_3(W,\Sigma;\Z/2)\cong H^0(W,\partial W\smallsetminus \Sigma;\Z/2)$, which vanishes unless $\partial W=\Sigma$. So $\partial W=\Sigma$, and $W\subseteq\operatorname{int}Q$.

If $Q$ contained a PL embedded projective plane, then after pushing it into $\operatorname{int}Q$ along a collar of $\partial Q$ it would bound a compact $3$-manifold $W$; but $\chi(W)=\chi(\partial W)/2$ is an integer, and $\chi(\RP^2)/2$ is not.
\end{proof}

\begin{theorem}[Core case of Theorem~B]\label{thm:thick}
Let $L$ be an aspherical $2$-complex and $K\subseteq L$ a connected subcomplex that is in a $3$-manifold. Then $K$ is aspherical.
\end{theorem}

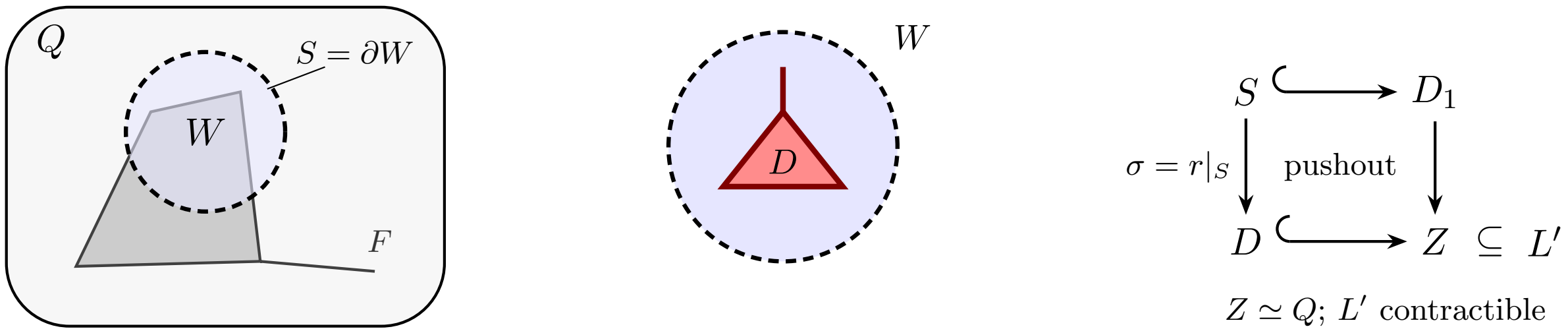
\begin{figure}[htbp]
\centering
\begin{tikzpicture}
\begin{scope}
  \draw[thick,fill=gray!6,rounded corners=18pt] (-2.2,-1.6) rectangle (2.2,1.6);
  \node at (-1.75,1.25) {$Q$};
  \fill[gray!40] (-1.5,-1.0) -- (0.35,-0.95) -- (0.15,0.75) -- (-0.75,0.55) -- cycle;
  \draw[gray!50!black,thick] (-1.5,-1.0) -- (0.35,-0.95) -- (0.15,0.75) -- (-0.75,0.55) -- cycle (0.35,-0.95) -- (1.5,-1.05);
  \node[gray!40!black,font=\footnotesize] at (1.55,-0.75) {$F$};
  \draw[very thick,densely dashed,fill=blue!10,fill opacity=0.55] (-0.2,0.35) circle (0.8);
  \node at (-0.2,0.35) {$W$};
  \node[font=\footnotesize] at (1.3,1.15) {$S=\partial W$};
  \draw[thin] (1.0,1.0) -- (0.42,0.78);
  \node[font=\small,align=center,anchor=north] at (0,-1.85) {(a) $Q$, a regular\\ neighborhood of $F$;\\ an essential sphere\\ $S$ bounds $W$};
\end{scope}
\begin{scope}[xshift=5.6cm]
  \draw[very thick,densely dashed,fill=blue!10] (0,0.2) circle (1.15);
  \fill[red!45] (-0.6,-0.2) -- (0,0.55) -- (0.6,-0.2) -- cycle;
  \draw[line width=1.6pt,red!50!black] (-0.6,-0.2) -- (0,0.55) -- (0.6,-0.2) -- cycle (0,0.55) -- (0,1.0);
  \node[font=\small] at (0.0,0.05) {$D$};
  \node[font=\small] at (1.3,1.3) {$W$};
  \node[font=\small,align=center,anchor=north] at (0,-1.85) {(b) $W$ collapses onto\\ a $2$-complex $D$\\ (Lemma~\ref{lem:relspine})};
\end{scope}
\begin{scope}[xshift=11.2cm]
  \node (S) at (-0.95,0.75) {$S$};
  \node (D1) at (0.95,0.75) {$D_1$};
  \node (D) at (-0.95,-0.75) {$D$};
  \node (Z) at (0.95,-0.75) {$Z$};
  \node (L) at (2.05,-0.75) {$L'$};
  \draw[thick,{Hooks[right,length=1.4mm]}-{Stealth[length=2mm]}] (S) -- (D1);
  \draw[arr] (S) -- node[left,font=\footnotesize] {$\sigma=r|_S$} (D);
  \draw[arr] (D1) -- (Z);
  \draw[thick,{Hooks[right,length=1.4mm]}-{Stealth[length=2mm]}] (D) -- (Z);
  \node at (1.5,-0.75) {$\subseteq$};
  \node[font=\footnotesize] at (0,0) {pushout};
  \node[font=\footnotesize,align=center,anchor=north] at (0.45,-1.15) {$Z\simeq Q$; $L'$ contractible};
  \node[font=\small,align=center,anchor=north] at (0,-1.85) {(c) $Z=D\cup_\sigma D_1$ contains\\ $D$, and $Z\subseteq L'$\\ (Lemmas~\ref{lem:model} and~\ref{lem:rebuild})};
\end{scope}
\end{tikzpicture}
\caption{The proof of Theorem~\ref{thm:thick}. Since $D$ lies in a contractible $2$-complex and $\chi(D)=1$, it is acyclic, so $\pi_1D=\pi_1W$ is annihilable; it is also the fundamental group of the closed $3$-manifold $W^+=W\cup_SB^3$, hence residually finite. By the theorem of Gerstenhaber and Rothaus, or, in the language of this paper, by Propositions~\ref{prop:acyclic} and~\ref{prop:obstruction}, $\pi_1W=1$, $W$ is contractible, and $S$ is nullhomotopic, a contradiction. In~(a), the shaded region is a schematic picture of the finite $2$-complex $F$. In~(c), $D_1$ is the $2$-complex onto which the closure of $Q\smallsetminus W$ collapses, $r\colon W\to D$ is the retraction given by the collapse, and $Z$ is the pushout of $D\xleftarrow{\ \sigma\ }S\hookrightarrow D_1$; the map $D_1\to Z$ may identify points of $S$.}\label{fig:thick}
\end{figure}

\begin{proof}
A nonzero element of $\pi_2K$ is carried by a finite connected subcomplex $K_0\subseteq K$, in which it is nonzero, and $K_0$ is again in a $3$-manifold. So it suffices to treat finite $K$. Attaching an external collar to the boundary of the $3$-manifold, and extending the triangulation over the collar, we may also assume that $K$ lies in the interior of the $3$-manifold. Let $\mathcal N$ be a regular neighborhood of $K$ in the $3$-manifold: a compact $3$-manifold, triangulated with $K$ as a subcomplex, that deformation retracts onto $K$. Put $M=\ker(\pi_1K\to\pi_1L)$ and let $\mathcal N_M\to\mathcal N$ be the covering with fundamental group $M$, with the lifted triangulation. The covering $\mathcal N_M$ deformation retracts onto the preimage of $K$, which is the covering $K_M$ of $K$ with fundamental group $M$. By Lemma~\ref{lem:preimage}, each component of the preimage of $K$ in the contractible universal cover $\widetilde L$ is a copy of $K_M$; we use this to regard $K_M$, with the subdivision lifted from $\mathcal N$, as a subcomplex of $\widetilde L$, by the remark at the beginning of this section. Suppose that $\pi_2K\neq0$. Figure~\ref{fig:thick} illustrates Steps~1 and~2 below; its caption summarizes Step~3.

\emph{Step 1: an essential sphere bounding a compact piece.} Since $\pi_2K_M\cong\pi_2K\neq0$, a nonzero element of $\pi_2K_M$ is carried by a finite connected subcomplex $F\subseteq K_M$, in which it is nonzero. Let $Q\subseteq\mathcal N_M$ be a regular neighborhood of $F$, a compact connected $3$-manifold that deformation retracts onto $F$. This neighborhood is taken in a further subdivision. In Step~2 we use only the cell structure of $F$ lifted from $\mathcal N$, in which $F$ is a subcomplex of $\widetilde L$; later subdivisions of $Q$ do not affect it. Since $F$ is a subcomplex of the $2$-complex $\widetilde L$, the group $H_2(F;R)$ embeds in $H_2(\widetilde L;R)=0$ for $R=\Z$ and $R=\Z/2$ (Section~\ref{sec:prelim}). Hence
\[
\pi_2Q\cong\pi_2F\neq0,\qquad H_2(Q;\Z)=H_2(Q;\Z/2)=0,
\]
and $\partial Q\neq\emptyset$. Indeed, $H_3(Q;\Z/2)\cong H_3(F;\Z/2)=0$, whereas a closed $3$-manifold has $H_3(\,\cdot\,;\Z/2)\cong\Z/2$.

By Lemma~\ref{lem:bound}, $Q$ contains no projective plane. Since $\pi_2Q\neq0$, the projective plane theorem~\cite[Theorem~4.12]{Hem76} (see also~\cite[Theorem~I.9 and Remark~I.10]{Ja80}) gives a map $g\colon S^2\to Q$ that represents a nonzero element of $\pi_2Q$ and is either an embedding or a double covering onto an embedded two-sided projective plane. As $Q$ contains no projective plane, $g$ is an embedding. After pushing its image into $\operatorname{int}Q$ we obtain a PL $2$-sphere $S\subseteq\operatorname{int}Q$ with $[S]\neq0$ in $\pi_2Q$. By Lemma~\ref{lem:bound}, $S=\partial W$ for a compact connected $3$-submanifold $W\subseteq\operatorname{int}Q$.

\emph{Step 2: a $2$-complex model.} Subdivide so that $W$ is a subcomplex. Let $D\subseteq W$ be a subcomplex obtained by applying Lemma~\ref{lem:relspine} to $W$ and the empty subcomplex. By Lemma~\ref{lem:model}, there is a finite $2$-complex $Z\simeq Q\simeq F$ that contains $D$ as a subcomplex. By Lemma~\ref{lem:rebuild}, applied to a cellular approximation $F\to Z$ of the composite homotopy equivalence $F\hookrightarrow Q\simeq Z$ and to the contractible complex $\widetilde L\supseteq F$, there is a contractible $2$-complex $L'$ containing $Z$; in particular, $D$ is a subcomplex of $L'$.

\emph{Step 3: the contradiction.} By Lemma~\ref{lem:freeab}(1), applied to $D\subseteq L'$, $H_2(D)=0$ and $H_1(D)$ is free abelian. Since $\chi(D)=\chi(W)=\chi(S)/2=1$, this free abelian group has rank zero. Hence $D$, and therefore $W$, is acyclic. In particular $H^1(W;\Z/2)=0$, so $W$ is orientable, and $W^+=W\cup_SB^3$ is a closed orientable $3$-manifold with $\pi_1W^+\cong\pi_1W\cong\pi_1D$. The fundamental group of a closed $3$-manifold is residually finite, by Hempel's theorem~\cite{Hem87} and the geometrization theorem; see~\cite[Chapter~3]{AFW15}. By Proposition~\ref{prop:acyclic}, $\pi_1D$ is annihilable, since $D$ is an acyclic subcomplex of the contractible $2$-complex $L'$. A nontrivial annihilable group has no nontrivial finite quotient, by Proposition~\ref{prop:obstruction}(3), and so $\pi_1D=1$. (Equivalently, as $H_2(L',D)\cong H_1(D)=0$, the theorem of Gerstenhaber and Rothaus, in the form of~\cite[p.~321]{Bo93}, shows that $\pi_1D\to\pi_1L'=1$ is injective.) Then $D$ is a simply connected acyclic $2$-complex, hence contractible, and so is $W$. Hence $S=\partial W$ is nullhomotopic in $W\subseteq Q$, contrary to the choice of $S$.
\end{proof}

\begin{corollary}\label{cor:thickhtpy}
Let $L$ be an aspherical $2$-complex and $K\subseteq L$ a connected subcomplex. If $K$ is homotopy equivalent to a $2$-complex that is in a $3$-manifold, then $K$ is aspherical.
\end{corollary}

\begin{proof}
Let $K'$ be a $2$-complex in a $3$-manifold and $h\colon K\to K'$ a homotopy equivalence, which we may take cellular by cellular approximation. By Lemma~\ref{lem:rebuild} there is an aspherical $2$-complex $L'$ that contains $K'$ as a subcomplex. By Theorem~\ref{thm:thick}, $K'$ is aspherical, and so is $K$.
\end{proof}

Corollary~\ref{cor:thickhtpy} is stated up to homotopy because whether a complex lies in a $3$-manifold depends on the complex, not only on its homotopy type.

Theorem~\ref{thm:thick} combines with a result of Chemtov and Wise on towers. A \emph{tower map} to a $2$-complex $X$ is a composite of finitely many inclusions of subcomplexes and covering maps between connected complexes, ending at $X$. Following~\cite{CW26}, $X$ has \emph{nonpositive towers} if for every tower map $Y\to X$ with $Y$ compact and connected, either $\chi(Y)\le0$ or $Y$ is contractible. Chemtov and Wise~\cite[Theorem~2.11]{CW26} proved that an aspherical compact connected $2$-complex that PL-embeds in a $3$-manifold has nonpositive towers. So if a compact connected $2$-complex $K$ PL-embeds in a $3$-manifold and is a subcomplex of an aspherical $2$-complex, then $K$ is aspherical by Theorem~\ref{thm:thick}, and hence $K$ has nonpositive towers.

Theorem~\ref{thm:thick} and Corollary~\ref{cor:thickhtpy} also follow from the group-theoretic results of Section~\ref{sec:groups}; see the paragraph after the proof of Corollary~\ref{cor:scott}. That route rests on the theorem of Brandenburg, Dyer and Strebel, on the change of coefficients of Section~\ref{sec:coeff}, on annihilability through Proposition~\ref{prop:obstruction}, on the residual finiteness of $3$-manifold groups, on Howie's theorem on elements of finite order (Theorem~\ref{thm:howietorsion}), on Howie's theorem on locally nonperfect groups~\cite{How79}, and on the local indicability of the remaining $3$-manifold groups~\cite{HoS85}. On the group-theoretic side, the proof of Theorem~\ref{thm:thick} uses only the theorem of Gerstenhaber and Rothaus, in the form of annihilability (Propositions~\ref{prop:acyclic} and~\ref{prop:obstruction}), and the residual finiteness of closed $3$-manifold groups; it uses neither the theorem of Brandenburg, Dyer and Strebel nor the change of coefficients.

Steps~2 and~3 of the proof of Theorem~\ref{thm:thick} also give the following. Let $Q$ be a compact connected $3$-manifold with $\partial Q\neq\emptyset$, and suppose that $Q$ has a connected summand $V_0$ that is a closed homology $3$-sphere with $\pi_1V_0\neq1$. Then no spine of $Q$ is a subcomplex of a contractible $2$-complex. Indeed, $V_0$ minus an open ball embeds in $\operatorname{int}Q$ as a submanifold $W$ bounded by a $2$-sphere. By Lemma~\ref{lem:model}, $Q$ is homotopy equivalent to a finite $2$-complex $Z$ that contains a spine $D$ of $W$. If a spine of $Q$ were a subcomplex of a contractible $2$-complex, then by Lemma~\ref{lem:rebuild} so would be $Z$, and hence $D$. But $D$ is acyclic and $\pi_1D=\pi_1V_0$ is nontrivial and residually finite, which Propositions~\ref{prop:acyclic} and~\ref{prop:obstruction} exclude.

This also follows from Corollary~\ref{cor:compact3mfd}(1), which applies to every $2$-complex with fundamental group $\pi_1Q$ and to every aspherical ambient complex. Indeed, some prime summand $V_1$ of $V_0$ has $\pi_1V_1\neq1$. Since $H_1$ is additive under connected sum, $V_1$ is a closed homology $3$-sphere, and so it is not an $S^2$-bundle over $S^1$. Write $Q$ as the connected sum of $V_0$ and a second manifold, and cap off the $2$-sphere boundary components of the latter with balls. Prime decompositions of the two summands together give a prime decomposition of the manifold obtained from $Q$ by capping off its $2$-sphere boundary components, and $V_1$ occurs in it. This is the hypothesis of Corollary~\ref{cor:compact3mfd}(1).

\begin{example}\label{ex:spines}
The classical acyclic non-aspherical $2$-complexes are spines of punctured homology $3$-spheres: the dodecahedral spine of the punctured Poincar\'e homology sphere, that is, the $2$-skeleton of its dodecahedral cell structure, with fundamental group $\mathrm{SL}(2,5)$~\cite{BLN01,Coh78}; a spine of the punctured Brieskorn homology sphere $\Sigma(2,3,7)$, with fundamental group $\langle a,b\mid a^7=(ab)^2=b^3\rangle$~\cite{Du80}, which is the group $G(2,3,7)$ (see the remarks after Corollary~\ref{cor:G237}); and spines of the punctured Dehn homology spheres $\Sigma(2,3,6k-1)$, $k\ge2$ (cf.~\cite{Be80}). All of them lie in $3$-manifolds. They are not aspherical, because their fundamental groups have torsion, as $\mathrm{SL}(2,5)$ does, or are fundamental groups of closed aspherical $3$-manifolds and so have cohomological dimension~$3$. So by Theorem~\ref{thm:thick} none of them is a subcomplex of an aspherical $2$-complex. For every $2$-complex with one of these fundamental groups, this also follows from group-theoretic results. The group $\mathrm{SL}(2,5)$ is finite and nontrivial, so Corollary~\ref{cor:finite} applies. The homology spheres $\Sigma(2,3,7)$ and $\Sigma(2,3,6k-1)$, $k\ge2$, are closed aspherical $3$-manifolds, so Corollary~\ref{cor:3mfd} of Section~\ref{sec:groups} applies. For $\Sigma(2,3,7)$, see also Corollary~\ref{cor:G237}.
\end{example}

When the ambient aspherical complex $L$ itself lies in a $3$-manifold, the conclusion of Theorem~\ref{thm:thick} is due to Chemtov and Wise: if a locally finite aspherical $2$-complex $L$ PL-embeds in a $3$-manifold, then every subcomplex of $L$ is aspherical~\cite[Corollary~2.8]{CW26}. In this case there is a direct argument, in the spirit of Papakyriakopoulos's proof of the asphericity of knot complements; compare also~\cite{Wh39}. We give it in the notation of the proof of Theorem~\ref{thm:thick}, for comparison. Let $\widetilde{\mathcal N}$ be the universal cover of a regular neighborhood of $L$; here $L$ is locally finite, and the regular neighborhood is the second derived neighborhood described at the beginning of this section. It is simply connected and contains the preimage of $K$, hence a copy of $K_M$. Take $F$ and its regular neighborhood $Q\subseteq\widetilde{\mathcal N}$ as in Step~1. Since $\widetilde{\mathcal N}$ is simply connected, $Q$ is orientable. The sphere theorem~\cite{Pap57},~\cite[Theorem~4.3]{Hem76} gives an essential embedded $2$-sphere $S\subseteq\operatorname{int}Q$, and Lemma~\ref{lem:bound}, which applies because $H_2(Q;\Z/2)\cong H_2(F;\Z/2)=0$ as $F\subseteq\widetilde L$, shows that $S$ bounds a compact submanifold $W\subseteq\operatorname{int}Q$. By van Kampen's theorem, $\pi_1\widetilde{\mathcal N}$ is the free product of $\pi_1W$ and $\pi_1(\widetilde{\mathcal N}\smallsetminus\operatorname{int}W)$, so $\pi_1W=1$. Then $W$ is simply connected with $H_2(W)\cong H^1(W,S)=0$ and $H_3(W)=0$, so $W$ is contractible and $S$ is nullhomotopic in $Q$, a contradiction. This route needs neither Lemma~\ref{lem:model} nor residual finiteness. In Theorem~\ref{thm:thick} only the subcomplex $K$ is assumed to lie in a $3$-manifold. Then the hypotheses provide no simply connected ambient $3$-manifold containing $Q$, the argument with van Kampen's theorem is not available, and the contractibility of $W$ is obtained instead from annihilability and residual finiteness.

For pairs $K\subseteq L$ in which only $K$ lies in a $3$-manifold, we have not found Theorem~\ref{thm:thick} or Corollary~\ref{cor:thickhtpy} stated in the literature. In the survey~\cite[p.~320]{Bo93}, labeled oriented tree complexes arising as spines of knot complements are discussed, and $3$-manifold methods enter through towers and framed links.

\section{Change of coefficients}\label{sec:coeff}

We use Howie's dictionary (Lemma~\ref{lem:dictionary}) in the following form. A pair $K\subseteq L$ of connected $2$-complexes determines a system $S$ over $\pi_1K$ in unknowns $Y$, with $\Gamma(\pi_1K;S)\cong\pi_1L$ compatibly with the inclusion, and
\[
H_2(L,K;\Q)\cong\ker(\varepsilon_S\otimes\Q),\qquad H_1(L,K;\Q)\cong\operatorname{coker}(\varepsilon_S\otimes\Q).
\]
Under this identification the connecting map $H_2(L,K;\Q)\to H_1(K;\Q)$ sends $b\in\ker(\varepsilon_S\otimes\Q)$ to $\sum_s b_s\,\kappa(s)$, where $\kappa\colon\pi_1K*F(Y)\to H_1(K;\Q)$ is the homomorphism that kills the unknowns. Indeed, in the one-vertex pair $(L/T,K/T_K)$ of Lemma~\ref{lem:dictionary}, the cellular boundary of the $2$-cell $e_s$ of $s$ is the sum of two parts. The first is the $1$-chain $\varepsilon_S(s)$ on the unknowns. The second is the $1$-cycle of $K/T_K$ formed by the coefficients of $s$, each of which is a closed edge path, and its class is $\kappa(s)$. A relative $2$-cycle $b=\sum_sb_se_s$ satisfies $\varepsilon_S(b)=0$, so the parts on the unknowns cancel in $\partial b$. What remains is a $1$-cycle in $K$ whose class is $\sum_sb_s\kappa(s)$, and this class is the image of $b$ under the connecting map.

\subsection{Reading a system over another group}
Let $B$ be a group, $S_0$ a system over $B$ in unknowns $Y_0$, and $G=\Gamma(B;S_0)$, with quotient map $q\colon B*F(Y_0)\to G$. Let $K\subseteq L$ be connected $2$-complexes, fix an isomorphism $\pi_1K\cong G$, and let $S$ be the system of the pair over $G$ in unknowns $Y$, as above. Choosing a preimage under $q$ of every coefficient of every $s\in S$ gives an element $s^\sharp\in B*F(Y_0\sqcup Y)$. The system
\[
S^B=S_0\sqcup S^\sharp\quad\text{over }B\text{ in unknowns }Y_0\sqcup Y,\qquad S^\sharp=(s^\sharp)_{s\in S},
\]
is the system of $K\subseteq L$ \emph{read over $B$}. Since
\[
\Gamma(B;S^B)=\bigl(B*F(Y_0)*F(Y)\bigr)/\nc{S_0,S^\sharp}=\bigl(G*F(Y)\bigr)/\nc S=\Gamma(G;S),
\]
there is an isomorphism $\Gamma(B;S^B)\cong\pi_1L$ compatible with $B\to G\cong\pi_1K\to\pi_1L$.

\begin{proposition}\label{prop:coeff}
Suppose that $S_0$ is independent. Then $S^B$ is independent if and only if
\begin{enumerate}[label=\textup{(\roman*)}]
\item $H_2(K;\Q)\to H_2(L;\Q)$ is onto, and
\item $\ker\bigl(H_1(K;\Q)\to H_1(L;\Q)\bigr)\cap\im\bigl(H_1(B;\Q)\to H_1(K;\Q)\bigr)=0$.
\end{enumerate}
In that case, if $B$ satisfies KLH then $B\to\pi_1L$ is injective, and if $L$ is simply connected then $B$ is annihilable.
\end{proposition}

\begin{proof}
Let $\mathcal V=\Q^{(Y_0)}/\varepsilon_{S_0}(\Q^{(S_0)})$. The homomorphism $B*F(Y_0)\to\Q^{(Y_0)}$ that kills $B$ and records exponent sums carries $S_0$ into $\varepsilon_{S_0}(\Q^{(S_0)})$, so it induces $\theta\colon H_1(G;\Q)\to\mathcal V$. We claim $\ker\theta=\im(H_1(B;\Q)\to H_1(G;\Q))$. Indeed $H_1(G;\Q)$ is the quotient of $H_1(B;\Q)\oplus\Q^{(Y_0)}$ by the span of the pairs $(c_0(s),\varepsilon_{S_0}(s))$, $s\in S_0$, where $c_0(s)$ is the class in $H_1(B;\Q)$ of the image of $s$ under the map killing $Y_0$, and $\theta(a,v)$ is the class of $v$. If $v=\varepsilon_{S_0}(w)$, then $(a,v)$ is congruent to $(a-c_0(w),0)$, which lies in the image of $H_1(B;\Q)$; the converse is clear.

Over $\Q$, the exponent map of $S^B$ is $(u,b)\mapsto\bigl(\varepsilon_{S_0}(u)+c(b),\ \varepsilon_S(b)\bigr)$ for $u\in\Q^{(S_0)}$ and $b\in\Q^{(S)}$, where $c(b)\in\Q^{(Y_0)}$ records the exponent sums of the unknowns $Y_0$ in the lifted coefficients. Killing $B$ and $Y$ in $s^\sharp$ leaves the $Y_0$-exponents of the lifted coefficients, so the class of $c(b)$ in $\mathcal V$ is $\theta\bigl(\sum_sb_s\kappa(s)\bigr)$, with $\kappa$ as above. As $\varepsilon_{S_0}\otimes\Q$ is injective, $S^B$ is independent if and only if every $b\in\ker(\varepsilon_S\otimes\Q)$ with $\theta(\sum_sb_s\kappa(s))=0$ vanishes. By the paragraph at the beginning of this section, $b\mapsto\sum_sb_s\kappa(s)$ is the connecting map $\partial\colon H_2(L,K;\Q)\to H_1(K;\Q)$. So $S^B$ is independent if and only if $\theta\circ\partial$ is injective, that is, $\partial$ is injective and $\im\partial\cap\ker\theta=0$. By the exact sequence of the pair, $\partial$ is injective if and only if~(i) holds, and $\im\partial=\ker(H_1(K;\Q)\to H_1(L;\Q))$; with the description of $\ker\theta$ this gives~(ii).

If $S^B$ is independent and $B$ satisfies KLH, then $B\to\Gamma(B;S^B)\cong\pi_1L$ is injective. If $\pi_1L=1$, then $S^B$ is an independent system over $B$ with trivial solution group.
\end{proof}

For $B=G$ and $S_0=\emptyset$, condition~(ii) says that $H_1(K;\Q)\to H_1(L;\Q)$ is injective, and with~(i) this is $H_2(L,K;\Q)=0$, the independence criterion of the dictionary.

\subsection{The Kurosh form}
Passing to the universal cover of the ambient complex makes condition~(i) of Proposition~\ref{prop:coeff} automatic and reduces condition~(ii) to $H_1(B;\Q)=0$; since the universal cover is simply connected, no KLH hypothesis is needed to conclude that $B$ is annihilable.

\begin{theorem}\label{thm:kurosh}
Let $S_0$ be any system over a group $B$ in unknowns $Y_0$, let $G=\Gamma(B;S_0)$, let $C$ be the content complex of $S_0$, and let $\Lambda_0=\pi_1C=G/\nc B$. Let $K\subseteq L$ be connected $2$-complexes with $L$ aspherical and $\pi_1K\cong G$. Suppose that $B$ maps trivially to $\pi_1L$ and $H_1(B;\Q)=0$. Let $\Lambda$ be the image of $G$ in $\pi_1L$, a quotient of $\Lambda_0$, and let $\widehat C$ be the connected regular covering of $C$ with fundamental group $\ker(\Lambda_0\to\Lambda)$, so that its deck group is $\Lambda$. If $H_2(\widehat C;\Q)=0$, then the free product $\Ast_{\lambda\in\Lambda}B$ of copies of $B$ is annihilable; in particular $B$ is annihilable.
\end{theorem}

Both hypotheses on $B$ hold if $\rho(B)=B$; this is shown in the paragraph after the proof. The idea of the proof is as follows. Passing to the universal cover of the ambient complex replaces $B$ by a free product $\Pi$ of conjugates of $B$, one for each element $\lambda$ of $\Lambda$. Let $M$ be the kernel of $G\to\pi_1L$. By the Kurosh subgroup theorem, $\Pi$ is a free factor of the preimage $M^*$ of $M$ in $B*F(Y_0)$. As a result, $M$ is the solution group of a system over $\Pi$ (Step~1). The exponent map of this system is the cellular boundary map of the covering $\widehat C$ of the content complex, so the system is independent when $H_2(\widehat C;\Q)=0$ (Step~2). Finally, Proposition~\ref{prop:coeff}, applied to a component of the preimage of $K$ in the contractible complex $\widetilde L$, shows that $\Pi$ is annihilable (Step~3).

\begin{proof}
Let $M=\ker(G\to\pi_1L)$, so that $G/M\cong\Lambda$. Put $F^*=B*F(Y_0)$, and let $M^*$ be the preimage of $M$ in $F^*$; then $F^*/M^*\cong\Lambda$, and $B\le M^*$ because $B$ maps trivially to $\pi_1L$.

\emph{Step 1: a presentation of $M$ over a free product of copies of $B$.} Let $\psi\colon F^*\to F(Y_0)$ be the retraction that kills $B$. Its kernel is the normal closure $\nc B$ of $B$ in $F^*$, and by the Kurosh subgroup theorem~\cite[I.5.5]{Se80}
\[
\nc B=\Ast_{f\in F(Y_0)}fBf^{-1},
\]
so that $F^*=\nc B\rtimes F(Y_0)$. Since $M^*$ is normal and contains $B$, it contains $\nc B$. Put $E=M^*\cap F(Y_0)$. Then $E=\psi(M^*)$: if $m\in M^*$, then $m=n\,\psi(m)$ with $n\in\nc B\le M^*$, so $\psi(m)\in M^*$. Hence $M^*=\nc B\rtimes E$, the subgroup $E$ is normal in $F(Y_0)$, and $F(Y_0)/E\cong F^*/M^*\cong\Lambda$. Choose a transversal $(x_\lambda)_{\lambda\in\Lambda}$ of the right cosets of $E$ in $F(Y_0)$, so that $F(Y_0)=\bigsqcup_\lambda Ex_\lambda$. Then $(x_\lambda)$ is also a transversal of the right cosets of $M^*$ in $F^*$, since $F^*=M^*F(Y_0)$ and $M^*\cap F(Y_0)=E$. Grouping the factors of $\nc B$ according to the decomposition $f=ex_\lambda$ gives
\[
\nc B=\Ast_{e\in E}e\,\Pi\,e^{-1},\qquad \Pi=\Ast_{\lambda\in\Lambda}x_\lambda Bx_\lambda^{-1}\cong\Ast_{\lambda\in\Lambda}B .
\]
For any groups $\Pi$ and $E$, the kernel of the retraction $\Pi*E\to E$ is $\Ast_{e\in E}e\,\Pi\,e^{-1}$. The map $\Pi*E\to M^*=\nc B\rtimes E$ induced by the inclusions is the identity on $E$, and by the decomposition just obtained it carries this kernel onto $\nc B$, factor by factor. So it is an isomorphism, and
\[
M^*=\Pi*E .
\]
The subgroup $E$ of the free group $F(Y_0)$ is free; let $Y_0'$ be a basis, so $E=F(Y_0')$. The normal closure of $S_0$ in $F^*$ lies in $M^*$ and is the normal closure in $M^*$ of the family $S_0'$ of the elements $x_\lambda sx_\lambda^{-1}$ with $\lambda\in\Lambda$ and $s\in S_0$: every $f\in F^*$ can be written $f=mx_\lambda$ with $m\in M^*$, and then $fsf^{-1}=m\,(x_\lambda sx_\lambda^{-1})\,m^{-1}$. Regarding $S_0'$ as a system over $\Pi$ in the unknowns $Y_0'$, we obtain $M\cong\Gamma(\Pi;S_0')$, compatibly with $\Pi\to M^*\to M$.

\begin{figure}[htbp]
\centering
\begin{tikzpicture}[scale=0.95]
\begin{scope}
  \foreach \j in {0,1,2} {
    \foreach \i in {0,1,2} { \draw[lote] (1.5*\i,1.5*\j) -- (1.5*\i+1.5,1.5*\j); }
    \draw[thick,dashed] (-0.5,1.5*\j) -- (0,1.5*\j);
    \draw[thick,dashed] (4.5,1.5*\j) -- (5.0,1.5*\j);
  }
  \foreach \i in {0,1,2,3} {
    \foreach \j in {0,1} { \draw[lote] (1.5*\i,1.5*\j) -- (1.5*\i,1.5*\j+1.5); }
    \draw[thick,dashed] (1.5*\i,-0.5) -- (1.5*\i,0);
    \draw[thick,dashed] (1.5*\i,3.0) -- (1.5*\i,3.5);
  }
  \foreach \i in {0,1,2,3} { \foreach \j in {0,1,2} {
    \draw[fill=gray!55] (1.5*\i+0.16,1.5*\j+0.16) circle (0.226);
    \fill (1.5*\i,1.5*\j) circle (1.6pt);
  } }
  \node[font=\footnotesize,fill=white,inner sep=1pt] at (0.75,3.25) {$y_1$};
  \node[font=\footnotesize,fill=white,inner sep=1pt] at (-0.3,2.25) {$y_2$};
  \draw[thin] (0,0) -- (-0.45,-0.85);
  \node[font=\footnotesize,anchor=north] at (-0.45,-0.85) {vertex $E$};
  \draw[thin] (4.72,3.2) -- (4.9,3.75);
  \node[font=\footnotesize,align=center,anchor=south] at (4.6,3.75) {copy of $X(B)$ based at\\ the vertex $Ex_\lambda$};
  \node[font=\small,align=center,anchor=north] at (2.25,-1.35) {(a) Step~1: the covering of $X(B)\vee C^{(1)}$\\ with fundamental group $M^*=\Pi*E$};
\end{scope}
\begin{scope}[xshift=8.2cm]
  \fill[gray!30] (1.5,0) rectangle (3.0,1.5);
  \foreach \j in {0,1,2} {
    \foreach \i in {0,1,2} { \draw[lote] (1.5*\i,1.5*\j) -- (1.5*\i+1.5,1.5*\j); }
    \draw[thick,dashed] (-0.5,1.5*\j) -- (0,1.5*\j);
    \draw[thick,dashed] (4.5,1.5*\j) -- (5.0,1.5*\j);
  }
  \foreach \i in {0,1,2,3} {
    \foreach \j in {0,1} { \draw[lote] (1.5*\i,1.5*\j) -- (1.5*\i,1.5*\j+1.5); }
    \draw[thick,dashed] (1.5*\i,-0.5) -- (1.5*\i,0);
    \draw[thick,dashed] (1.5*\i,3.0) -- (1.5*\i,3.5);
    \foreach \j in {0,1,2} { \fill (1.5*\i,1.5*\j) circle (1.6pt); }
  }
  \draw[-{Stealth[length=1.8mm]},thick] (2.25,0.75) ++(-60:0.38) arc[start angle=-60,end angle=240,radius=0.38];
  \node[font=\footnotesize,fill=white,inner sep=1pt] at (0.75,3.25) {$y_1$};
  \node[font=\footnotesize,fill=white,inner sep=1pt] at (-0.3,2.25) {$y_2$};
  \draw[thin] (1.5,0) -- (1.2,-0.85);
  \node[font=\footnotesize,anchor=north] at (1.2,-0.85) {vertex $Ex_\lambda$};
  \draw[thin] (2.6,1.15) -- (4.75,3.75);
  \node[font=\footnotesize,align=center,anchor=south] at (4.6,3.75) {the $2$-cell of $\widehat C$ at $Ex_\lambda$;\\ its boundary represents\\ $x_\lambda[y_1,y_2]x_\lambda^{-1}\in E$};
  \node[font=\small,align=center,anchor=north] at (2.25,-1.35) {(b) Step~2: $W_E$ with a $2$-cell\\ of the covering $\widehat C$};
\end{scope}
\end{tikzpicture}
\caption{The proof of Theorem~\ref{thm:kurosh}, drawn for $Y_0=\{y_1,y_2\}$ and $\Lambda_0=\Z^2$, for instance when $S_0$ is a single equation whose content is $[y_1,y_2]=y_1y_2y_1^{-1}y_2^{-1}$, and for $\Lambda=\Lambda_0$, so that $\widehat C$ is the universal cover of the torus $C$. Here $X(B)$ is a space with fundamental group $B$, and $C^{(1)}$ is the wedge of circles $y_1,y_2$, so that $\pi_1(X(B)\vee C^{(1)})=B*F(Y_0)=F^*$. (a)~The graph $W_E$, with $\pi_1W_E=E$, and one copy of $X(B)$ based at each vertex. The vertices correspond to the elements of $\Lambda$, and the copy of $X(B)$ at the vertex $Ex_\lambda$ contributes the free factor $x_\lambda Bx_\lambda^{-1}$ of $\Pi$; so $M^*=\Pi*E$. The boundary of each square is a nontrivial loop in $W_E$. (b)~The covering $\widehat C$ of the content complex $C$ has $W_E$ as its $1$-skeleton and one $2$-cell for each vertex and each member of $S_0$. The boundary of the shaded $2$-cell is a cycle in $W_E$, and its class in $H_1(W_E)=E^{\ab}$ is the value of the exponent map of $S_0'$ on $x_\lambda sx_\lambda^{-1}$.}\label{fig:kurosh}
\end{figure}

\emph{Step 2: $S_0'$ is independent.} Figure~\ref{fig:kurosh} illustrates Steps~1 and~2. The normal closure of $\Pi$ in $M^*=\Pi*E$ is $\Ast_{e\in E}e\,\Pi\,e^{-1}=\nc B$, and killing it is the retraction $M^*\to E$, which is the restriction of $\psi$. So the exponent map of $S_0'$, as a system over $\Pi$ in the unknowns $Y_0'$, is the composite of $\psi$ with $E\to E^{\ab}$, followed by the identification $E^{\ab}\cong\Z^{(Y_0')}$.

The group $E$ is normal in $F(Y_0)$, it contains the content $\cnt(s)=\psi(s)$ of every $s\in S_0$, because $S_0\subseteq M^*$, and $F(Y_0)/E\cong\Lambda$, where the map $F(Y_0)\to\Lambda$ factors through $\Lambda_0=F(Y_0)/\nc{\cnt(S_0)}$. Hence $E$ is the preimage in $F(Y_0)$ of $\ker(\Lambda_0\to\Lambda)$, and $E=\pi_1W_E$ for the covering $W_E$ of the wedge of circles $C^{(1)}$. The graph $W_E$ is the $1$-skeleton of $\widehat C$.

The vertices of $W_E$ are the right cosets $Ex_\lambda$, which correspond to $\Lambda$, and $\widehat C$ has one $2$-cell for each pair $(\lambda,s)$, the lift of the $2$-cell of $\cnt(s)$ at the vertex $Ex_\lambda$. Its boundary, joined to the base vertex $E$ by the path reading $x_\lambda$, represents $x_\lambda\cnt(s)x_\lambda^{-1}\in E$, so its class in $H_1(W_E)=E^{\ab}$ is the image of $x_\lambda\cnt(s)x_\lambda^{-1}=\psi(x_\lambda sx_\lambda^{-1})$, which is the value of the exponent map of $S_0'$ on $x_\lambda sx_\lambda^{-1}$. Thus $\varepsilon_{S_0'}\otimes\Q$ takes values in $E^{\ab}\otimes\Q=H_1(W_E;\Q)$, the group of $1$-cycles of the graph $W_E$. Now compose $\varepsilon_{S_0'}\otimes\Q$ with the inclusion of $H_1(W_E;\Q)$ into $C_1(W_E;\Q)=C_1(\widehat C;\Q)$. The composite is the cellular boundary map $C_2(\widehat C;\Q)\to C_1(\widehat C;\Q)$. The inclusion is injective, so the two maps have the same kernel, namely $H_2(\widehat C;\Q)=0$.

\emph{Step 3: $\Pi$ is annihilable.} Let $K_M$ be a component of the preimage of $K$ in the contractible complex $\widetilde L$; then $\pi_1K_M\cong M\cong\Gamma(\Pi;S_0')$ (Lemma~\ref{lem:preimage}). Apply Proposition~\ref{prop:coeff} to the pair $K_M\subseteq\widetilde L$, with $\Pi$, $S_0'$ and $Y_0'$ in place of $B$, $S_0$ and $Y_0$; the system $S_0'$ is independent by Step~2. Condition~(i) holds because $H_2(\widetilde L;\Q)=0$, and condition~(ii) holds because $H_1(\Pi;\Q)\cong\bigoplus_\Lambda H_1(B;\Q)=0$. As $\widetilde L$ is simply connected, $\Pi$ is annihilable, and so is its quotient $B$ (Proposition~\ref{prop:closure}(1)).
\end{proof}

We now show that the hypotheses of Theorem~\ref{thm:kurosh} on $B$ hold if $\rho(B)=B$. The group $\pi_1L$ is torsion-free because $L$ is an aspherical $2$-complex, so the image of $B$ in $\pi_1L$ is a torsion-free quotient of $B$. The quotient of $B^{\ab}$ by its torsion subgroup is another torsion-free quotient of $B$. Both quotients are therefore trivial, and so $H_1(B;\Q)=0$.

\begin{corollary}\label{cor:PF}
Let $K$ be a connected subcomplex of an aspherical $2$-complex $L$ with $\pi_1K\cong B*F$, where $F$ is free of any rank. Suppose that $B$ maps trivially to $\pi_1L$ and $H_1(B;\Q)=0$, as holds if $\rho(B)=B$. Then $B$ is annihilable. In particular, if $\rho(B)=B\neq1$ and $B$ has a nontrivial quotient satisfying KLH, for instance a nontrivial finite quotient, then no such $K$ exists.
\end{corollary}

\begin{proof}
Take $S_0=\emptyset$ and $Y_0$ a basis of $F$. Then $C$ is a wedge of circles, every covering of $C$ is a graph, and Theorem~\ref{thm:kurosh} applies. The last claim follows from Proposition~\ref{prop:obstruction}.
\end{proof}

For $F$ of rank at most one and $B$ satisfying KLH, Corollary~\ref{cor:PF} also follows directly from Proposition~\ref{prop:coeff}. By Lemma~\ref{lem:surjective}, we may replace $L$ by the covering whose fundamental group is the image $\Lambda$ of $\pi_1K$. Since $B$ maps trivially, $\Lambda$ is a torsion-free quotient of $F$, so $\Lambda$ is $1$ or $\Z$, and $H_2(L;\Q)=H_2(\Lambda;\Q)=0$ because $L$ is aspherical. Thus, with $S_0=\emptyset$ and $Y_0$ a basis of $F$, condition~(i) of Proposition~\ref{prop:coeff} holds, and condition~(ii) holds because $H_1(B;\Q)=0$. Proposition~\ref{prop:coeff} then shows that $B\to\pi_1L$ is injective. Since $B$ maps trivially to $\pi_1L$, this forces $B=1$.

Theorem~\ref{thm:kurosh} needs neither KLH for $B$ nor a bound on the rank of $F$. When $F$ has rank at least two, $H_2(\Lambda;\Q)$ may be nonzero, and then condition~(i) of Proposition~\ref{prop:coeff}, applied to the pair $K\subseteq L$, can fail. Theorem~\ref{thm:kurosh} avoids this by applying Proposition~\ref{prop:coeff} to a component of the preimage of $K$ in $\widetilde L$, where condition~(i) holds automatically.

\begin{proposition}\label{prop:PH}
Let $K$ be a connected subcomplex of an aspherical $2$-complex $L$ with $\pi_1K\cong B*H$, where $H$ has geometric dimension at most $2$. Suppose that $B$ maps trivially to $\pi_1L$ and $H_1(B;\Q)=0$, as holds if $\rho(B)=B$. Then $B$ is annihilable. In particular, if $\rho(B)=B\neq1$ and $B$ has a nontrivial quotient satisfying KLH, no such $K$ exists.
\end{proposition}

\begin{proof}
Collapsing a maximal tree in a $2$-dimensional $K(H,1)$, and homotoping the attaching maps of the $2$-cells to reduced edge paths, gives an aspherical presentation complex $C$ of $H$, for a presentation $\langle Y_0\mid S_0\rangle$. Regard $S_0$ as a system without coefficients over $B$ in the unknowns $Y_0$. Then $\Gamma(B;S_0)=B*H$, the content complex of $S_0$ is $C$, and $\Lambda_0=\pi_1C=H$. Let $\Lambda$ be the image of $B*H$ in $\pi_1L$, which is the image of $H$, and $M=\ker(B*H\to\pi_1L)$. By Theorem~\ref{thm:kurosh} it suffices to show $H_2(\widehat C;\Q)=0$, where $\widehat C$ is the connected covering of $C$ with fundamental group $J=\ker(H\to\Lambda)=M\cap H$.

Since $C$ is aspherical, so is $\widehat C$, and $H_2(\widehat C;\Q)=H_2(J;\Q)$. By the Kurosh subgroup theorem, applied to $M\le B*H$, the group $M\cap H$ is a free factor of $M$ (it is the factor belonging to the trivial double coset $M\cdot1\cdot H$), so $H_2(J;\Q)$ is a direct summand of $H_2(M;\Q)$. By Lemma~\ref{lem:preimage} a component $K_M$ of the preimage of $K$ in the contractible complex $\widetilde L$ has $\pi_1K_M\cong M$, and $H_2(K_M)=0$ by Lemma~\ref{lem:freeab}(1). Hopf's exact sequence $H_2(K_M)\to H_2(M)\to0$ gives \mbox{$H_2(M)=0$}. Hence $H_2(\widehat C;\Q)=0$, and Theorem~\ref{thm:kurosh} shows that $\Ast_{\lambda\in\Lambda}B$, and so $B$, is annihilable. The last claim is Proposition~\ref{prop:obstruction}.
\end{proof}

For $H$ free this is Corollary~\ref{cor:PF}. Examples of groups $H$ of geometric dimension at most $2$: free groups, fundamental groups of closed surfaces other than $\RP^2$, torsion-free one-relator groups, knot groups, fundamental groups of compact orientable irreducible $3$-manifolds with nonempty boundary, groups of aspherical LOT complexes, Higman's acyclic group~\cite{DV73,Hi51}, and free products of these. The hypothesis is on geometric, not cohomological, dimension: the proof above uses a two-dimensional $K(H,1)$, so it needs $\gd H\le2$. Whether every group of cohomological dimension~$2$ has geometric dimension~$2$ is the Eilenberg--Ganea problem. We do not know whether Proposition~\ref{prop:PH} holds for groups $H$ of cohomological dimension~$2$.

\begin{example}\label{ex:SL25}
The group $G=\mathrm{SL}(2,5)*\Z^2$ satisfies WC: no $2$-complex with this fundamental group is a subcomplex of an aspherical $2$-complex, by Proposition~\ref{prop:PH} with $B=\mathrm{SL}(2,5)$ and $H=\Z^2$. Indeed, $B$ is generated by elements of finite order, so $\rho(B)=B$; $B$ is a nontrivial finite group, hence a nontrivial quotient of itself that satisfies KLH; and $\gd\Z^2=2$. The following other criteria do not apply. First, neither Adams's criterion~\cite{Ad55} nor Howie's criterion for locally nonperfect groups~\cite{How79} applies, since $G$ contains the nontrivial finitely generated perfect subgroup $\mathrm{SL}(2,5)$. Second, $G$ is not generated by elements of finite order, so~\cite[Example~4.1]{BDS83} does not apply; nor does~\cite[Example~4.2]{BDS83}, since $\cd\Z^2=2$ and the factor $\mathrm{SL}(2,5)$ is perfect. Third, every element of finite order of $G$ lies in a conjugate of the finitely generated perfect group $\mathrm{SL}(2,5)$, so Corollary~\ref{cor:fgperfect} below does not apply. Finally, Corollary~\ref{cor:PF} gives no conclusion. Indeed, by the Grushko--Neumann theorem the only decomposition $G=B*F$ with $F$ free has $F=1$ and $B=G$, and then $H_1(B;\Q)\cong\Q^2\neq0$.

With $\Z^2$ replaced by any non-free group $H$ of geometric dimension at most $2$, the first sentence of the example and the first three observations carry over directly. The last observation holds only in a weaker form: we show that $\rho(B)\neq B$ for every decomposition $G=B*F$ with $F$ free, so that the hypothesis of Corollary~\ref{cor:PF} that $B$ maps trivially to $\pi_1L$ cannot be obtained from $\rho(B)=B$ as in the paragraph after the proof of Theorem~\ref{thm:kurosh}. For this, let $G=B*F$ with $F$ free. The normal closure of the elements of finite order of $G$ is that of $\mathrm{SL}(2,5)$, and also that of the elements of finite order of $B$, since every element of finite order of $B*F$ is conjugate into $B$. Dividing by it gives $H\cong B'*F$, where $B'$ is the quotient of $B$ by the normal closure of its elements of finite order. Since $H$ is not free, $B'\neq1$, and $B'$ is torsion-free, being a free factor of the group $H$, which has finite geometric dimension. So $\rho(B)\neq B$. For Higman's group $H$, which is acyclic and has no nontrivial finite quotient, $G=\mathrm{SL}(2,5)*H$ is even superperfect, so arguments using $G^{\ab}$ or $H_2(G)$ are unavailable. The groups $\mathrm{SL}(2,5)*H$ with $\gd H\le2$ are also covered by Theorem~\ref{thm:treegroups} below, which combines Proposition~\ref{prop:PH} with the theorem of Brandenburg, Dyer and Strebel: apply it to the tree of groups with a single vertex, whose group $G_T=\mathrm{SL}(2,5)$ satisfies $\rho(G_T)=G_T$ and is finite.
\end{example}

\section{Obstructions for groups}\label{sec:groups}

In this section WC is the Whitehead condition and $\rho(G)$ the torsion-free radical, both defined in Section~\ref{sec:intro}. Recall that if $G$ has torsion or cohomological dimension at least $3$, then no $2$-complex with fundamental group $G$ is aspherical, and WC says that no such complex is a subcomplex of an aspherical $2$-complex.

Table~\ref{tab:groups} lists the classes of groups for which this section, and Section~\ref{sec:coeff}, prove the Whitehead condition. In the table, ``no $K$'' means that no $2$-complex with fundamental group $G$ is a subcomplex of an aspherical $2$-complex; this implies WC. A quotient ``with KLH'' is a nontrivial quotient satisfying KLH; nontrivial finite groups and nontrivial residually finite groups have such quotients. The subgroup $\mathfrak P(G)$ in the table is defined in Section~\ref{sec:fgperfect}, and condition $\Hone$ in Section~\ref{sec:trees}.

\begin{table}[!htb]
\caption{Classes of groups for which the Whitehead condition WC is proved. The dependence of the main results on one another is shown in Figure~\ref{fig:structure}.}\label{tab:groups}
\small
\renewcommand{\arraystretch}{1.12}
\begin{tabularx}{\textwidth}{@{}>{\raggedright\arraybackslash}X >{\raggedright\arraybackslash}p{3.3cm} >{\raggedright\arraybackslash}p{2.2cm}@{}}
\toprule
Groups $G$ & Conclusion & Result \\
\midrule
Fundamental groups of compact $3$-manifolds; finitely generated subgroups of fundamental groups of arbitrary $3$-manifolds & WC & Cors.~\ref{cor:compact3mfd}, \ref{cor:scott} \\
Virtually $PD_3$ groups that are not superperfect or have a quotient with KLH; e.g.\ groups with a subgroup of finite index isomorphic to the fundamental group of a closed aspherical $3$-manifold & no $K$ & Cor.~\ref{cor:vPD3} \\
$G(2,3,7)$ and the fundamental groups of aspherical Brieskorn homology spheres; $G(m,n,p)$ with $m,n,p\in\Z$; $\langle a,b\mid a^m=b^n=(ab)^p\rangle$ with $1\le m\le n$, $p\ge1$ & WC for all; no $K$ unless $G$ is free & Cor.~\ref{cor:G237} \\
$G_1*\cdots*G_k*F$, $k\ge1$, $F$ free, each $G_i\neq1$ virtually $PD_3$ or with $\rho(G_i)=G_i$ & no $K$ if some $G_i$ is not superperfect or has a quotient with KLH & Thm.~\ref{thm:freeprod} \\
$G_T*H$ with $\gd H\le2$, where $G_T\neq1$ is the fundamental group of a finite tree of groups whose vertex groups $G_v$ are virtually $PD_3$ or satisfy $\rho(G_v)=G_v$, whose edge groups satisfy $\Hone$, and in which the orientation character of each non-orientable virtually $PD_3$ vertex group extends to $G_T$ & no $K$ if $G_T$ is not superperfect or has a quotient with KLH & Thm.~\ref{thm:treegroups} \\
$G\neq1$ in which every normal subgroup is abelian or of finite index, e.g.\ infinite simple groups & WC if $G$ is not superperfect or has a quotient with KLH & Cor.~\ref{cor:justinf} \\
$G\neq1$ with $\rho(G)=G$, e.g.\ generated by elements of finite order & no $K$ if $G$ is not superperfect or has a quotient with KLH & Cor.~\ref{cor:torsiongen} \\
Torsion groups satisfying KLH & WC & Cor.~\ref{cor:torsiongroups} \\
Groups with an element of finite order outside $\mathfrak P(G)$ & no $K$ & Cor.~\ref{cor:fgperfect} \\
$H\rtimes C$ with $C$ finite and not perfect; one-relator groups with torsion & no $K$ & Cor.~\ref{cor:howieapps} \\
Fundamental groups of finite graphs of finite groups whose underlying graph is a tree, or whose edges outside some maximal tree have trivial groups & WC & Cor.~\ref{cor:ff} \\
\midrule
$B*H$ with $\rho(B)=B\neq1$, $B$ with a quotient with KLH, $\gd H\le2$; e.g.\ $\mathrm{SL}(2,5)*\Z^2$ & no $K$ & Prop.~\ref{prop:PH}, Ex.~\ref{ex:SL25} \\
\bottomrule
\end{tabularx}
\end{table}

\subsection{The theorem of Brandenburg, Dyer and Strebel}
A subgroup $U$ of a group $G$ is a \emph{$\mathcal C$-subgroup} if there is a projective resolution $Q_*\to\Z$ over $\Z G$ such that $1\otimes\partial_3\colon\Z\otimes_{\Z U}Q_3\to\Z\otimes_{\Z U}Q_2$ is zero~\cite[Definition~2.1]{BDS83}. Restricting $Q_*$ to $\Z G'$ shows that $U$ is then a $\mathcal C$-subgroup of every subgroup $G'$ with $U\le G'\le G$.

\begin{lemma}[{\cite[Proposition~2.4(b)]{BDS83}}]\label{lem:H3}
If $U$ is a $\mathcal C$-subgroup of $G$, then the map $H_3(U;\Z)\to H_3(G;\Z)$ induced by inclusion is onto.
\end{lemma}

\begin{proof}
With $Q_*$ as above, $\Z\otimes_{\Z U}Q_3\to\Z\otimes_{\Z G}Q_3$ is onto, and every element of $\Z\otimes_{\Z U}Q_3$ is a cycle because $1\otimes\partial_3=0$. So every $3$-cycle over $G$ lifts to a cycle over $U$.
\end{proof}

\begin{theorem}[{Brandenburg, Dyer and Strebel~\cite[Main Theorem~3.6]{BDS83}}]\label{thm:BDS}
Let $K$ be a connected non-aspherical subcomplex of an aspherical $2$-complex $L$, let $G=\pi_1K$ and $M=\ker(\pi_1K\to\pi_1L)$. Then the intersection $P$ of the transfinite derived series of $M$ is a nontrivial superperfect normal $\mathcal C$-subgroup of $G$, and $\cd(G/P)\le2$; in particular $G/P$ is torsion-free.
\end{theorem}

The statement of~\cite[Main Theorem~3.6]{BDS83} asserts the existence of $P$. The inclusion $P\le M$ is part of their proof rather than of their statement: the proof takes for $P$ the last term of the derived series of the kernel~\cite[Main Theorem~3.6 and its proof]{BDS83}. It is used in Lemma~\ref{lem:P=G} and the results that rely on it, and in Theorems~\ref{thm:freeprod} and~\ref{thm:treegroups}. We therefore deduce Theorem~\ref{thm:BDS}, in the form stated, from the acyclicity of the regular cover $K_P$ for the maximal perfect subgroup $P$ of $M$, as stated in~\cite[Theorem~6.4]{Bo93}. Since that statement concerns this particular subgroup of $M$, the inclusion $P\le M$ is built in.

\begin{proof}
The intersection $P$ of the transfinite derived series of $M$ is the maximal perfect subgroup of $M$~\cite[\S6]{Bo93}. It is characteristic in $M$, hence normal in $G$, and $P\le M$. By~\cite[Theorem~6.4]{Bo93}, which is due to Brandenburg and Dyer and to Brandenburg, Dyer and Strebel~\cite{BD81,BDS83}, the regular cover $K_P$ is acyclic. No finiteness assumption on $K$ or $L$ is needed.

If $P=1$, then $K_P=\widetilde K$ is acyclic and simply connected, hence contractible, and $K$ is aspherical, contrary to the hypothesis. So $P\neq1$. Next, $H_1(P)=H_1(K_P)=0$, and Hopf's exact sequence $H_2(K_P)\to H_2(P)\to0$ gives $H_2(P)=0$; so $P$ is superperfect. The augmented cellular chain complex $C_*(K_P)\to\Z\to0$ is a free resolution of $\Z$ over $\Z[G/P]$ of length two, so $\cd(G/P)\le2$~\cite[VIII.2]{Br82},~\cite[Theorem~6.3]{Bo93}. In particular $G/P$ is torsion-free.

It remains to show that $P$ is a $\mathcal C$-subgroup of $G$. Let $C_*=C_*(\widetilde K)$. The sequence $C_2\to C_1\to C_0\to\Z\to0$ is exact except at $C_2$, where the kernel of $\partial_2$ is $H_2(\widetilde K)$. Choose a projective $\Z G$-module $Q_3$ and a homomorphism $\partial_3\colon Q_3\to C_2$ onto this kernel, and extend to a projective resolution $Q_*\to\Z$ with $Q_i=C_i$ for $i\le2$. Then $\Z\otimes_{\Z P}Q_i=C_i(K_P)$ for $i\le2$. Since $(1\otimes\partial_2)(1\otimes\partial_3)=0$, the image of $1\otimes\partial_3\colon\Z\otimes_{\Z P}Q_3\to C_2(K_P)$ consists of cellular $2$-cycles of $K_P$. As $K_P$ has no $3$-cells, these cycles form $H_2(K_P)=0$. Hence $1\otimes\partial_3=0$, and $P$ is a $\mathcal C$-subgroup of $G$.
\end{proof}

For finite $K$, the proof of~\cite[Corollary~3.7]{BDS83} shows that the center of $G$ lies in $P$ if $G$ is finitely presented and $\operatorname{def}G\neq1$; it uses the Euler characteristic of $K$. Dyer~\cite[p.~8]{Dy87} drops the hypothesis $\operatorname{def}G\neq1$, and states that $\Z\times H$ satisfies WC for every finitely presented group $H$; like the proof of~\cite[Corollary~3.7]{BDS83}, his argument uses the Euler characteristic, and so it applies to finite complexes. The following observation connects Theorem~\ref{thm:BDS} with annihilability.

\begin{lemma}\label{lem:P=G}
In Theorem~\textup{\ref{thm:BDS}}, if $P=G$, then $K$ is acyclic, it embeds in the contractible complex $\widetilde L$, and $G$ is annihilable. Consequently $G$ has no nontrivial quotient satisfying KLH.
\end{lemma}

\begin{proof}
Since $P\le M$, we have $M=G$, so by Lemma~\ref{lem:preimage} each component of the preimage of $K$ in $\widetilde L$ is a copy of $K_M=K$. Hence $H_2(K)=0$ (Lemma~\ref{lem:freeab}(1)), and $H_1(K)=G^{\ab}=0$ because $P=G$ is superperfect. So $K$ is an acyclic subcomplex of a contractible $2$-complex, and $G$ is annihilable by Proposition~\ref{prop:acyclic}. As $G=P\neq1$, the last claim is Proposition~\ref{prop:obstruction}.
\end{proof}

\subsection{A basic criterion}\label{sec:basic}

\begin{proposition}\label{prop:basic}
Let $G$ be a group such that every perfect normal subgroup $N\neq1$ of $G$ with $G/N$ torsion-free of cohomological dimension at most $2$ is $G$ itself. If $G$ is not superperfect, or $G$ has a nontrivial quotient satisfying KLH, then $G$ satisfies WC.
\end{proposition}

\begin{proof}
Let $K$ be a non-aspherical $2$-complex with $\pi_1K\cong G$ that is a subcomplex of an aspherical $2$-complex. The subgroup $P$ of Theorem~\ref{thm:BDS} is nontrivial, perfect and normal, and $G/P$ is torsion-free of cohomological dimension at most $2$; so $P=G$, and by Lemma~\ref{lem:P=G} the group $G$ is superperfect and annihilable, with no nontrivial quotient satisfying KLH. This contradicts the hypothesis on $G$. Hence every $2$-complex with fundamental group $G$ that is a subcomplex of an aspherical $2$-complex is aspherical, that is, $G$ satisfies WC.
\end{proof}

Groups without nontrivial torsion-free quotients are treated directly in Section~\ref{sec:torsion}. Here is a class of groups, including the infinite simple groups, to which Proposition~\ref{prop:basic} applies.

\begin{corollary}\label{cor:justinf}
Let $G\neq1$ be a group in which every normal subgroup is abelian or of finite index. If $G$ is not superperfect, or has a nontrivial quotient satisfying KLH, for instance if $G$ is residually finite, then $G$ satisfies WC. In particular, an infinite simple group satisfies WC if it is not superperfect, or if it satisfies KLH.
\end{corollary}

\begin{proof}
Let $N\neq1$ be a perfect normal subgroup of $G$ with $G/N$ torsion-free. A perfect abelian group is trivial, so $N$ is not abelian, and hence it has finite index in $G$. Then $G/N$ is finite and torsion-free, so $N=G$. Thus $G$ satisfies the hypothesis of Proposition~\ref{prop:basic}, and the first assertion follows. If $G$ is residually finite, then $G\neq1$ is a nontrivial quotient of itself that satisfies KLH. For a simple group the only nontrivial normal subgroup is $G$, and the only nontrivial quotient is $G$.
\end{proof}

The last assertion applies to every infinite simple group satisfying KLH, in particular to every infinite simple hyperlinear group, and hence to every infinite simple amenable or sofic group~\cite{Pe08}.

\subsection{Groups without torsion-free quotients}\label{sec:torsion}

\begin{proposition}\label{prop:tfradical}
Let $K$ be a connected subcomplex of an aspherical $2$-complex $L$, and suppose that $\rho(\pi_1K)=\pi_1K$. Then:
\begin{enumerate}
\item $K$ is acyclic, it is a subcomplex of a contractible $2$-complex, and $\pi_1K$ is annihilable;
\item if $\pi_1K\neq1$, then no nontrivial quotient of $\pi_1K$ satisfies KLH; in particular $\pi_1K$ has no nontrivial finite quotient, no nontrivial finite-dimensional unitary representation, and no nontrivial locally residually finite, locally indicable or hyperlinear quotient;
\item if $\pi_1K$ satisfies KLH, then $K$ is contractible.
\end{enumerate}
\end{proposition}

\begin{proof}
Since $L$ is a $2$-dimensional $K(\pi_1L,1)$, the group $\pi_1L$ is torsion-free. The image of $\pi_1K$ in it is a torsion-free quotient of $\pi_1K$, so it is trivial because $\rho(\pi_1K)=\pi_1K$. By Lemma~\ref{lem:preimage}, $K$ lifts to a subcomplex of the contractible universal cover $\widetilde L$. Hence $H_2(K)=0$ and $H_1(K)$ is free abelian (Lemma~\ref{lem:freeab}(1)); as $H_1(K)$ is a torsion-free quotient of $\pi_1K$, it vanishes. So $K$ is acyclic and $\pi_1K$ is annihilable (Proposition~\ref{prop:acyclic}). This proves~(1), and~(2) follows from Proposition~\ref{prop:obstruction}. For~(3), an annihilable group satisfying KLH is trivial; so $K$ is simply connected with $H_2(K)=0$, hence contractible.
\end{proof}

\begin{corollary}\label{cor:torsiongen}
Let $G\neq1$ be a group with $\rho(G)=G$, for instance one generated by elements of finite order. If $G$ has a nontrivial quotient satisfying KLH, or if $G$ is not superperfect, then no $2$-complex with fundamental group $G$ is a subcomplex of an aspherical $2$-complex; so $G$ satisfies WC.
\end{corollary}

\begin{proof}
Let $K$ be a $2$-complex with $\pi_1K\cong G$ that is a subcomplex of an aspherical $2$-complex. If $G$ has a nontrivial quotient satisfying KLH, this contradicts Proposition~\ref{prop:tfradical}(2). Otherwise $G$ is not superperfect. By Proposition~\ref{prop:tfradical}(1), however, $K$ is acyclic, so $H_1(G)=H_1(K)=0$, and Hopf's exact sequence $H_2(K)\to H_2(G)\to0$ gives $H_2(G)=0$. So $G$ is superperfect, a contradiction.
\end{proof}

For groups generated by elements of finite order that are not superperfect this is~\cite[Example~4.1]{BDS83}. For superperfect ones with a nontrivial residually finite quotient it could also be obtained from the argument of~\cite[Example~4.1]{BDS83}, which gives $P=G$, together with Lemma~\ref{lem:P=G}: a nontrivial residually finite quotient has a nontrivial finite quotient, which satisfies KLH. When $G$ itself is locally residually finite, the remark after~\cite[Proposition~5]{BLN01} can be used instead of Lemma~\ref{lem:P=G}. The following superperfect groups are covered.
\begin{enumerate}
\item free products of at least two nontrivial finite superperfect groups, such as $\mathrm{SL}(2,5)*\mathrm{SL}(2,5)$, which are generated by elements of finite order, superperfect, and map onto nontrivial finite groups;
\item the Steinberg groups $\mathrm{St}(n,\Z)$, $n\ge5$, the universal central extensions of $\mathrm{SL}(n,\Z)$~\cite[remark after Theorem~5.10, and \S10]{Mi71}; they are superperfect, they map onto the finite groups $\mathrm{SL}(n,\Z/p)$, and they are generated by elements of finite order. Indeed, $\mathrm{SL}(n,\Z)$ is generated by the elementary matrices $e_{ij}(1)$, $i\neq j$, and each of them is a product of two elements of finite order. In $\mathrm{SL}(2,\Z)$ the matrix $\left(\begin{smallmatrix}1&1\\0&1\end{smallmatrix}\right)$ equals $u^{-1}v$, where $u=\left(\begin{smallmatrix}0&-1\\1&0\end{smallmatrix}\right)$ and $v=\left(\begin{smallmatrix}0&-1\\1&1\end{smallmatrix}\right)$ have orders $4$ and $6$. For $i\neq j$, let $u_{ij}$ and $v_{ij}$ be the matrices obtained from the $n\times n$ identity matrix by placing the entries of $u$ and of $v$ at the positions $(i,i)$, $(i,j)$, $(j,i)$, $(j,j)$. They have orders $4$ and $6$, and $e_{ij}(1)=u_{ij}^{-1}v_{ij}$. Lifts of these elements of finite order to $\mathrm{St}(n,\Z)$ have finite order, since the kernel of $\mathrm{St}(n,\Z)\to \mathrm{SL}(n,\Z)$ is finite and central. The subgroup $T_0$ that they generate maps onto $\mathrm{SL}(n,\Z)$, so $\mathrm{St}(n,\Z)$ is generated by $T_0$ and this central kernel. Hence the commutator subgroup of $\mathrm{St}(n,\Z)$ equals $[T_0,T_0]\le T_0$, and since $\mathrm{St}(n,\Z)$ is perfect, $T_0=\mathrm{St}(n,\Z)$.
\end{enumerate}

\begin{corollary}\label{cor:torsiongroups}
A torsion group satisfying KLH satisfies WC. Hence, under Conjecture~\textup{\ref{conj:howie}}, every torsion group satisfies WC; unconditionally, so does every torsion group with a nontrivial locally residually finite or hyperlinear quotient.
\end{corollary}

\begin{proof}
Let $G$ be a torsion group. If $G=1$, a $2$-complex with trivial fundamental group that is a subcomplex of an aspherical $2$-complex $L$ lifts to $\widetilde L$ (Lemma~\ref{lem:preimage}), so it has $H_2=0$ and is contractible. If $G\neq1$, then $\rho(G)=G$, since $G$ is generated by elements of finite order. If $G$ satisfies KLH, then $G$ is a nontrivial quotient of itself satisfying KLH, and Corollary~\ref{cor:torsiongen} applies. Under Conjecture~\ref{conj:howie} every group satisfies KLH. Finally, nontrivial locally residually finite and hyperlinear groups satisfy KLH (Section~\ref{sec:prelim}), so Corollary~\ref{cor:torsiongen} also applies to a nontrivial torsion group with such a quotient.
\end{proof}

This answers~\cite[Question~1(e)]{BDS83}, on superperfect torsion groups, for those satisfying KLH; locally finite groups were treated by Beckmann~\cite{Be80t}, see~\cite{BDS83}. Without the conjecture, the first open cases are superperfect torsion groups that have no nontrivial quotient known to satisfy KLH, for instance superperfect infinite simple torsion groups. By Proposition~\ref{prop:tfradical}, such a group is the fundamental group of a subcomplex of an aspherical $2$-complex only if it is annihilable, and by Proposition~\ref{prop:obstruction} this does not happen if the conjecture holds. The Tarski monsters of~\cite[Theorem~28.1]{Ol91} are not of this kind: by~\cite[Corollary~31.1]{Ol91}, their Schur multipliers are free abelian of infinite rank, so they are not superperfect, and since they are generated by elements of finite order, they satisfy WC by Corollary~\ref{cor:torsiongen}.

\subsection{Torsion and finitely generated perfect subgroups}\label{sec:fgperfect}

Call a group \emph{locally nonperfect} if it has no nontrivial finitely generated perfect subgroup, and write $\mathfrak P(G)$ for the subgroup of $G$ generated by all finitely generated perfect subgroups of $G$. It is fully invariant and perfect. Locally indicable groups are locally nonperfect, since a nontrivial finitely generated subgroup of such a group has infinite abelianization. Howie proved that if $K$ is a connected subcomplex of an aspherical $2$-complex $L$ and the kernel of $\pi_1K\to\pi_1L$ is locally nonperfect, then $K$ is aspherical~\cite{How79},~\cite[Theorem~7.1]{Bo93}; so locally nonperfect groups satisfy WC. He also proved the following local statement about torsion~\cite[Theorem~2]{How81b},~\cite[Theorem~7.2]{Bo93}, which we restate with its short derivation.

\begin{theorem}[Howie {\cite{How81b}}; see {\cite[Theorem~7.2]{Bo93}}]\label{thm:howietorsion}
Let $K$ be a connected subcomplex of an aspherical $2$-complex $L$ and $M=\ker(\pi_1K\to\pi_1L)$. Then every element of finite order of $\pi_1K$ lies in a finitely generated perfect subgroup of $M$. In particular, all elements of finite order of $\pi_1K$ lie in $\mathfrak P(M)\le\mathfrak P(\pi_1K)$.
\end{theorem}

\begin{proof}
The statement is~\cite[Theorem~7.2]{Bo93}, which has no finiteness hypothesis; we recall the deduction from~\cite{How81b}. An element $c$ of finite order dies in the torsion-free group $\pi_1L$, so $c\in M$. By Lemma~\ref{lem:preimage}, $K_M$ is a subcomplex of the contractible complex $\widetilde L$, so $H_2(K_M)=0$ and $H_1(K_M)$ is free abelian (Lemma~\ref{lem:freeab}(1)). In Howie's terminology, $K_M$ is \emph{almost-acyclic}~\cite{How81b}, so~\cite[Theorem~2]{How81b} applies to $M=\pi_1K_M$: the finitely generated subgroup $\langle c\rangle$ of $M$ lies in a finitely generated subgroup $Q\le M$ such that $Q^{\ab}$ is free abelian and $\langle c\rangle^{\ab}\to Q^{\ab}$ has finite cokernel. As $\langle c\rangle$ is finite, $Q^{\ab}$ is finite and free abelian, hence trivial: $Q$ is perfect.
\end{proof}

The following consequences do not seem to have been recorded.

\begin{corollary}\label{cor:fgperfect}
Let $G$ be a group with an element of finite order that does not lie in $\mathfrak P(G)$; this holds in particular if some element of finite order of $G$ has nontrivial image in a locally nonperfect quotient of $G$. Then no $2$-complex with fundamental group $G$ is a subcomplex of an aspherical $2$-complex.
\end{corollary}

\begin{proof}
If $Q$ is a locally nonperfect quotient of $G$, the image of $\mathfrak P(G)$ in $Q$ is generated by finitely generated perfect subgroups, hence trivial; so an element of finite order with nontrivial image in $Q$ is not in $\mathfrak P(G)$. Now Theorem~\ref{thm:howietorsion} gives the claim.
\end{proof}

\begin{corollary}\label{cor:howieapps}
For each of the following groups $G$, no $2$-complex with fundamental group $G$ is a subcomplex of an aspherical $2$-complex; in particular, $G$ satisfies WC.
\begin{enumerate}
\item $H\rtimes C$, for every group $H$, every finite group $C$ that is not perfect, and every action of $C$ on $H$; in particular $H\times\Z/m$ and $H\rtimes\Z/m$ for every group $H$ and every $m\ge2$.
\item Every one-relator group with torsion $\langle\mathcal A\mid r^n\rangle$, where $n\ge2$ and $r$ is a nontrivial element of the free group $F(\mathcal A)$.
\end{enumerate}
\end{corollary}

\begin{proof}
(1) The abelianization $C^{\ab}\neq0$ is a quotient of $H\rtimes C$. It is abelian, hence locally nonperfect, and some element of $C$, which has finite order, has nontrivial image in it. Corollary~\ref{cor:fgperfect} applies.

(2) Writing $r$ as a power of a word that is not a proper power, we may assume that $r$ is not a proper power. Let $G=\langle\mathcal A\mid r^n\rangle$ and $N=\nc r$. By Fischer, Karrass and Solitar~\cite{FKS72}, $N$ is a free product of cyclic groups of order $n$, the conjugates of $\langle r\rangle$. By the Kurosh subgroup theorem, a finitely generated subgroup of $N$ is the free product of a free group and of finite cyclic groups; it is perfect only if every free factor is perfect, that is, only if it is trivial. So $N$ is locally nonperfect. The quotient $G/N=\langle\mathcal A\mid r\rangle$ is locally indicable by Brodskii's theorem~\cite{Br84},~\cite[Corollary~4.3]{How82}, and so locally nonperfect, since a nontrivial finitely generated subgroup of a locally indicable group has infinite abelianization. A finitely generated perfect subgroup $Q$ of $G$ has finitely generated perfect image in $G/N$, which is therefore trivial; so $Q\le N$, and $Q=1$. Hence $G$ is locally nonperfect, so $\mathfrak P(G)=1$. The element $r$ of $G$ is nontrivial and has finite order (it has order exactly $n$~\cite{FKS72}), so Corollary~\ref{cor:fgperfect} applies.
\end{proof}

For torsion-free one-relator groups WC is classical, since they are locally indicable; the case with torsion seems not to have been recorded, although it follows from the cited results. A group $G$ generated by elements of finite order that is not perfect has an element of finite order with nontrivial image in $G^{\ab}$, so Corollary~\ref{cor:fgperfect} contains~\cite[Example~4.1]{BDS83} except for perfect $G$ that are not superperfect, which Corollary~\ref{cor:torsiongen} covers.

\begin{remark}\label{rem:cohen}
Cohen conjectured that the fundamental group of a subcomplex of a contractible $2$-complex is torsion-free~\cite[Conjecture~2]{Coh78}. By Theorem~\ref{thm:howietorsion}, every element of finite order of such a group lies in a finitely generated perfect subgroup, so the conjecture reduces to showing that the finitely generated perfect subgroups of such groups are torsion-free. Now consider a group $B*F$, with $F$ free and $B\neq1$ generated by elements of finite order. Then $\rho(B)=B$, so $B$ maps trivially to the fundamental group of the ambient complex and $H_1(B;\Q)=0$. Hence, by Corollary~\ref{cor:PF}, the group $B*F$ is never the fundamental group of a subcomplex of a contractible $2$-complex, provided that $B$ has a nontrivial quotient satisfying KLH. Under Conjecture~\ref{conj:howie} this proviso holds automatically. Cohen's conjecture therefore holds for such groups in the strongest form: they do not occur at all.
\end{remark}

\subsection{Poincar\'e duality groups of dimension three and free products}\label{sec:PD3}

A \emph{$PD_3$-group} is a Poincar\'e duality group of dimension $3$~\cite{BE73}; it is \emph{orientable} if its orientation character is trivial, and then $H_3(G;\Z)\cong\Z$. Every subgroup of infinite index in a $PD_3$-group has cohomological dimension at most $2$ (Strebel~\cite{St77}). Subgroups of finite index in $PD_3$-groups are $PD_3$-groups, and the orientation subgroup of a non-orientable $PD_3$-group is an orientable one. Fundamental groups of closed aspherical $3$-manifolds are $PD_3$-groups.

We say that a group $A$ is \emph{virtually $PD_3$} if it has a normal subgroup $A_0$ of finite index that is an orientable $PD_3$-group. Conjugation by elements of $A$ acts on $H_3(A_0;\Z)\cong\Z$, hence by $\pm1$, and inner automorphisms of $A_0$ act trivially. This defines a character $w_A\colon A\to\{\pm1\}$, the \emph{orientation character} of $A$, and we call $A$ \emph{orientable} if $w_A$ is trivial. The character $w_A$ does not depend on the choice of $A_0$. Indeed, suppose first that $A_0'\le A_0$ is another such subgroup. The inclusion induces an $A$-equivariant map $H_3(A_0';\Q)\to H_3(A_0;\Q)$, and its composite with the transfer is multiplication by $[A_0:A_0']$. Both groups are isomorphic to $\Q$, so this map is an isomorphism. Two arbitrary choices $A_0$ and $A_0'$ are compared through $A_0\cap A_0'$. For a $PD_3$-group this notion of orientability agrees with the one in the previous paragraph. Examples of virtually $PD_3$ groups are the fundamental groups of closed aspherical $3$-orbifolds that are finitely covered by manifolds; among them are the crystallographic groups of $\mathbb R^3$ with torsion. A torsion-free virtually $PD_3$ group has cohomological dimension $3$ by Serre's theorem~\cite[VIII.3.1]{Br82}.

\begin{lemma}\label{lem:vPD3}
Let $A$ be an orientable virtually $PD_3$ group and $U\trianglelefteq A$ with $A/U$ torsion-free. If $H_3(U;\Q)\to H_3(A;\Q)$ is onto, then $U=A$.
\end{lemma}

\begin{proof}
Let $A_0\trianglelefteq A$ be as in the definition. Let $\mathrm{cor}\colon H_3(A_0;\Q)\to H_3(A;\Q)$ be induced by inclusion and $\mathrm{tr}\colon H_3(A;\Q)\to H_3(A_0;\Q)$ the transfer. Then $\mathrm{cor}\circ\mathrm{tr}$ is multiplication by $[A:A_0]$. The composite $\mathrm{tr}\circ\mathrm{cor}$ is the sum of the actions of coset representatives on $H_3(A_0;\Q)$~\cite[III.9]{Br82}, which is also multiplication by $[A:A_0]$ because $w_A=1$. Hence $\mathrm{cor}$ is an isomorphism and $H_3(A;\Q)\cong\Q$. Since $H_3(U;\Q)$ maps onto $H_3(A;\Q)$, it is nonzero. As $U\cap A_0$ has finite index in $U$, the corestriction $H_3(U\cap A_0;\Q)\to H_3(U;\Q)$ is onto, so $H_3(U\cap A_0;\Q)\neq0$. By Strebel's theorem, a subgroup of infinite index in $A_0$ has cohomological dimension at most $2$, and so its rational $H_3$ vanishes. Hence $U\cap A_0$ has finite index in $A_0$. So $U$ has finite index in $A$, and $A/U$ is finite and torsion-free, hence trivial.
\end{proof}

\begin{lemma}\label{lem:freeprodC}
Let $G=\Ast_{i\in I}G_i*F$ be a free product with $F$ free, and let $U\trianglelefteq G$ be a $\mathcal C$-subgroup of $G$ with $G/U$ torsion-free.
\begin{enumerate}
\item If $G_i$ is an orientable virtually $PD_3$ group, then $G_i\le U$.
\item If $G_i$ is a non-orientable virtually $PD_3$ group, then $U$ is not perfect.
\item If $\rho(G_i)=G_i$, then $G_i\le U$.
\end{enumerate}
\end{lemma}

\begin{proof}
(3) The image of $G_i$ in the torsion-free group $G/U$ is a torsion-free quotient of $G_i$, hence trivial.

(1) By the Kurosh subgroup theorem and the normality of $U$, the group $U$ is the free product of a free group and of the subgroups $g(U\cap G_j)g^{-1}$, $j\in I$, where $g$ runs over representatives of the double cosets $U\backslash G/G_j$. In degree~$3$ the rational homology of a free product is the direct sum of that of the factors, and the free factor contributes nothing. So $H_3(G;\Q)=\bigoplus_jH_3(G_j;\Q)$, and the image of $H_3(U;\Q)$ in it is spanned by the images of the groups $H_3(g(U\cap G_j)g^{-1};\Q)$. Since conjugation by $g$ induces the identity on $H_*(G;\Q)$, each of these images equals the image of $H_3(U\cap G_j;\Q)$, which lies in the summand $H_3(G_j;\Q)$. Applying the retraction $G\to G_i$ that kills the other factors, we find that the image of $H_3(U;\Q)$ in $H_3(G_i;\Q)$ is the image of $H_3(U\cap G_i;\Q)$. By Lemma~\ref{lem:H3}, tensored with $\Q$, the map $H_3(U;\Q)\to H_3(G;\Q)$ is onto, so $H_3(U\cap G_i;\Q)\to H_3(G_i;\Q)$ is onto. Since $U\cap G_i$ is normal in $G_i$ and $G_i/(U\cap G_i)$ embeds in the torsion-free group $G/U$, Lemma~\ref{lem:vPD3} gives $U\cap G_i=G_i$.

(2) Let $w\colon G\to\{\pm1\}$ be the homomorphism that is $w_{G_i}$ on $G_i$ and trivial on the other factors and on $F$, and let $G'=\ker w$. Suppose $U$ is perfect; then $U\le G'$, and $U$ is a $\mathcal C$-subgroup of $G'$ with $G'/U\le G/U$ torsion-free. By the Kurosh subgroup theorem, $G'$ is a free product of a free group and of the groups $G'\cap gG_jg^{-1}$, where $g$ runs over representatives of the double cosets $G'\backslash G/G_j$. Since $w(G_i)\neq1$ and $G'$ has index $2$, we have $G'G_i=G$, so the double coset of $g=1$ is the only one for $j=i$, and the group $G_i^+=G'\cap G_i=\ker w_{G_i}$ is one of the factors. It contains a subgroup $A_0$ as in the definition of a virtually $PD_3$ group, for $A=G_i$, and it acts trivially on $H_3(A_0;\Q)$, so it is an orientable virtually $PD_3$ group. By~(1), applied in $G'$, $G_i^+\le U$. So the image of $G_i$ in the torsion-free group $G/U$ has order at most $2$, hence is trivial, and $G_i\le U\le G'=\ker w$, contradicting $w(G_i)\neq1$.
\end{proof}

\begin{theorem}\label{thm:freeprod}
Let $G=G_1*\cdots*G_k*F$ with $k\ge1$ and $F$ free of any rank, where each $G_i\neq1$ is a virtually $PD_3$ group or satisfies $\rho(G_i)=G_i$. Let $K$ be a $2$-complex with $\pi_1K\cong G$, and suppose that $K$ is a subcomplex of an aspherical $2$-complex $L$. Then:
\begin{enumerate}
\item every $G_i$ is superperfect; in particular no $G_i$ is a non-orientable virtually $PD_3$ group, and the subgroup $P$ of Theorem~\textup{\ref{thm:BDS}} is the normal closure of $G_1,\dots,G_k$;
\item every $G_i$ maps trivially to $\pi_1L$;
\item the free product $G_1*\cdots*G_k$ is annihilable; if $F=1$, then $G$ is superperfect.
\end{enumerate}
Consequently, if some $G_i$ is not superperfect, or has a nontrivial quotient satisfying KLH, for instance a nontrivial finite quotient, then $K$ does not exist.
\end{theorem}

\begin{proof}
The complex $K$ is not aspherical: a virtually $PD_3$ group has torsion or cohomological dimension $3$, and a nontrivial group $G_i$ with $\rho(G_i)=G_i$ has torsion, since otherwise $G_i$ would be a nontrivial torsion-free quotient of itself. Let $P\le M=\ker(G\to\pi_1L)$ be the subgroup of Theorem~\ref{thm:BDS}. As $P$ is perfect, Lemma~\ref{lem:freeprodC}(2) excludes non-orientable virtually $PD_3$ factors, and Lemma~\ref{lem:freeprodC}(1),(3) give $G_i\le P\le M$ for all $i$, which is~(2). Since $P$ is normal and contains every $G_i$, the Kurosh subgroup theorem shows that $P$ is the free product of a free group $F_P$ and of conjugates of the $G_i$, each $G_i$ occurring. In positive degrees the homology of a free product is the direct sum of the homology of the factors. As $H_1(P)=H_2(P)=0$, every $G_i$ is superperfect and $F_P=1$, so $P=\nc{G_1,\dots,G_k}$; this is~(1). Now $\pi_1K\cong(G_1*\cdots*G_k)*F$, where $G_1*\cdots*G_k$ maps trivially to $\pi_1L$ and has $H_1(G_1*\cdots*G_k;\Q)=0$; Corollary~\ref{cor:PF} shows that it is annihilable. If $F=1$, then $P=\nc{G_1,\dots,G_k}=G$, so $G$ is superperfect. The final assertion follows from Proposition~\ref{prop:obstruction}, since $G_i$ is a quotient of $G_1*\cdots*G_k$.
\end{proof}

If some $G_i$ is not superperfect, in particular if some $G_i$ is a non-orientable virtually $PD_3$ group or an orientable one with $b_1(G_i)>0$, the conclusion needs only~\cite{BDS83}, Strebel's theorem and Lemma~\ref{lem:freeprodC}; the annihilability obstruction and the KLH hypothesis are used only when every $G_i$ is superperfect, for instance for the fundamental groups of aspherical homology $3$-spheres. For an orientable $PD_3$-group, superperfect is the same as perfect, since $H_2(G_i)\cong H^1(G_i)$.

We single out the case of one factor.

\begin{corollary}\label{cor:vPD3}
Let $G$ be a virtually $PD_3$ group that is not superperfect, or that has a nontrivial quotient satisfying KLH. Then no $2$-complex with fundamental group $G$ is a subcomplex of an aspherical $2$-complex. This applies to every group with a subgroup of finite index isomorphic to the fundamental group of a closed aspherical $3$-manifold, for instance to the fundamental group of every closed aspherical $3$-orbifold that is finitely covered by a manifold.
\end{corollary}

\begin{proof}
The first sentence is Theorem~\ref{thm:freeprod} with $k=1$ and $F=1$. For the second, let $G$ have a subgroup of finite index isomorphic to $\pi_1V$, where $V$ is a closed aspherical $3$-manifold. The normal core of this subgroup has finite index in $G$ and is the fundamental group of a finite cover of $V$, again a closed aspherical $3$-manifold. Its orientation subgroup is characteristic in the core, hence normal in $G$, and it is a normal subgroup of finite index that is an orientable $PD_3$-group. So $G$ is virtually $PD_3$. Fundamental groups of compact $3$-manifolds are residually finite, by Hempel's theorem and geometrization~\cite{AFW15,Hem87}; for a non-orientable manifold one applies this to the orientation double cover, since a group with a residually finite subgroup of finite index is residually finite. So $G$ is infinite and has a residually finite subgroup of finite index; hence $G$ is residually finite and has a nontrivial finite quotient, which satisfies KLH~\cite{GR62}.
\end{proof}

\begin{corollary}\label{cor:3mfd}
Let $V=V_1\#\cdots\#V_k\#V'$ be a closed connected $3$-manifold, where $k\ge1$, each $V_i$ is closed and either is aspherical or has finite nontrivial fundamental group, and $V'$ is a connected sum of $r\ge0$ copies of $S^2$-bundles over $S^1$. Then no $2$-complex with fundamental group $\pi_1V$ is a subcomplex of an aspherical $2$-complex. In particular this holds for every closed aspherical $3$-manifold $V$, and for every closed orientable $3$-manifold whose fundamental group is not free.
\end{corollary}

\begin{proof}
We have $\pi_1V=\pi_1V_1*\cdots*\pi_1V_k*F_r$. Fundamental groups of closed aspherical $3$-manifolds are $PD_3$-groups, and finite groups $H$ have $\rho(H)=H$. As recalled in the proof of Corollary~\ref{cor:vPD3}, fundamental groups of compact $3$-manifolds, orientable or not, are residually finite. So each $\pi_1V_i\neq1$ has a nontrivial finite quotient, which satisfies KLH~\cite{GR62}. Apply Theorem~\ref{thm:freeprod}. For the last claim, by the Kneser--Milnor decomposition and the sphere theorem, a closed orientable prime $3$-manifold is $S^2\times S^1$, or has finite fundamental group, or is aspherical~\cite[Chapter~1]{AFW15}; prime summands with trivial fundamental group are $S^3$ by the Poincar\'e conjecture and can be omitted. If $\pi_1V$ is not free, some summand has finite nontrivial fundamental group or is aspherical.
\end{proof}

\begin{remark}\label{rem:degree}
For a closed aspherical $3$-manifold $V$, Corollary~\ref{cor:3mfd} also follows quickly from~\cite{BDS83} and the theorem of Gerstenhaber and Rothaus. Let $G=\pi_1V$, and let $K\subseteq L$ with $L$ aspherical and $\pi_1K\cong G$. Then $K$ is not aspherical, since $\cd G=3$; let $P$ be as in Theorem~\ref{thm:BDS}.

The proof of Lemma~\ref{lem:H3} works equally with coefficients in $\Z/2$, since the differential $1\otimes\partial_3$ remains zero after reduction modulo $2$. Hence the map $H_3(P;\Z/2)\to H_3(G;\Z/2)\cong H_3(V;\Z/2)\cong\Z/2$ is onto. The covering $V_P$ of $V$ with fundamental group $P$ is aspherical, so $H_3(P;\Z/2)\cong H_3(V_P;\Z/2)$. If $P$ had infinite index, then $V_P$ would be a connected non-compact $3$-manifold, and $H_3(V_P;\Z/2)$ would vanish. So $P$ has finite index, and since $G/P$ is torsion-free, $P=G$.

By Lemma~\ref{lem:P=G}, $K$ is an acyclic subcomplex of the contractible universal cover $\widetilde L$. Hence $H_2(\widetilde L,K)\cong H_1(K)=0$. As $G$ is residually finite, the theorem of Gerstenhaber and Rothaus, in the form of~\cite[p.~321]{Bo93}, shows that $G\to\pi_1\widetilde L=1$ is injective, a contradiction. In the language of this paper, the last step is Lemma~\ref{lem:P=G} with Proposition~\ref{prop:obstruction}, and the argument with the index of $P$ is the geometric content of Lemma~\ref{lem:vPD3}. The same argument, with Theorem~\ref{thm:freeprod}(1) in place of the argument with the index, covers free products $G_1*\cdots*G_k$ in which each $G_i$ is the fundamental group of a closed aspherical $3$-manifold or a finite group; such a free product is residually finite, since a free product of residually finite groups is residually finite~\cite{Gr57}. Among the cases that Theorem~\ref{thm:freeprod} and Corollary~\ref{cor:compact3mfd} add beyond this is the case in which the fundamental group has a nontrivial free factor of geometric dimension at most two, coming from $S^2$-bundle summands or from summands with nonempty boundary; our proof of this case uses the change of coefficients of Section~\ref{sec:coeff}. For the free factor $F$ of Theorem~\ref{thm:freeprod} this enters through Corollary~\ref{cor:PF}; for a general free factor $H$ of geometric dimension at most two, our proof of Corollary~\ref{cor:compact3mfd} uses Proposition~\ref{prop:PH} through Theorem~\ref{thm:treegroups}. The other cases of Corollary~\ref{cor:compact3mfd}, manifolds that contain a two-sided projective plane and manifolds with locally indicable fundamental group, rest on Howie's theorems (Corollary~\ref{cor:fgperfect} and~\cite{How79}).
\end{remark}

\begin{corollary}\label{cor:G237}
The group $G(2,3,7)=\langle a,b,c\mid a^2=b^3=c^7=abc\rangle$ satisfies WC: no $2$-complex with this fundamental group is a subcomplex of an aspherical $2$-complex. The same holds for the fundamental groups of all aspherical Brieskorn homology spheres $\Sigma(p_1,p_2,p_3)$. Moreover, let $G$ be one of the following groups:
\begin{enumerate}
\item $G(m,n,p)=\langle a,b,c\mid a^m=b^n=c^p=abc\rangle$ with $m,n,p\in\Z$, the family studied in~\cite[4.4]{BDS83};
\item $\langle a,b\mid a^m=b^n=(ab)^p\rangle$ with $1\le m\le n$ and $p\ge1$, the family studied in~\cite[4.3]{BDS83}.
\end{enumerate}
Then $G$ satisfies WC, and $G$ is the fundamental group of a connected subcomplex of an aspherical $2$-complex if and only if $G$ is free.
\end{corollary}

\begin{proof}
The fundamental groups of aspherical Brieskorn homology spheres, among them the group $G(2,3,7)$, which is the fundamental group of $\Sigma(2,3,7)$~\cite{Mi75}, are fundamental groups of closed aspherical $3$-manifolds, so Corollary~\ref{cor:3mfd} with $k=1$ applies.

For both families, we first treat the case in which the group $G$ is cyclic or a free product of two cyclic groups. Such a group has no nontrivial perfect subgroup, since it is residually soluble, being free-by-abelian, so it satisfies WC by Adams's theorem~\cite{Ad55}. If $G$ is free, then a point or a wedge of circles with fundamental group $G$ is aspherical. If $G$ is not free, then it has a nontrivial element of finite order: a cyclic group that is not free is finite and nontrivial, and a free product of two cyclic groups that is not free has a nontrivial finite factor. The fundamental group of an aspherical $2$-complex is torsion-free. So, by WC, no $2$-complex with fundamental group $G$ is a subcomplex of an aspherical $2$-complex.

Consider the first family. If one of the parameters equals $1$ or $-1$, then $G$ is cyclic, and if one of them equals $0$, then $G$ is a free product of two cyclic groups; see the proof of~\cite[Proposition~4.4.1]{BDS83}. Since $abc$, $bca$ and $cab$ are conjugate and $abc$ is central, all three are equal, so a cyclic permutation of $(m,n,p)$ does not change $G$, and we may take $m$ to be this parameter. If $m=1$, then $bc=1$, so $G$ is generated by $b$. If $m=-1$, then $a=b^{-n}$ and $bc=a^{-2}$, so $c=b^{2n-1}$ and again $G$ is generated by $b$. If $m=0$, then $G=\langle b,c\mid b^n=c^p=1\rangle$. These cases were treated above. So let $|m|,|n|,|p|\ge2$, and put $h=abc$. Then $h=a^m$ commutes with $a$, $h=b^n$ commutes with $b$ and $h=c^p$ commutes with $c$, so $h$ is central, and
\[
G=\langle a,b,c,h\mid h\text{ central},\ a^mh^{-1}=b^nh^{-1}=c^ph^{-1}=1,\ abc=h\rangle.
\]
If $m<0$, then the relation $a^mh^{-1}=1$ is equivalent to $a^{|m|}h=1$, and similarly for $n$ and $p$. So this is the standard presentation of the fundamental group of the closed orientable Seifert fibered $3$-manifold with base $S^2$, three exceptional fibers with invariants $(|m|,-\operatorname{sgn}m)$, $(|n|,-\operatorname{sgn}n)$, $(|p|,-\operatorname{sgn}p)$ and obstruction class $1$~\cite{Or72}. We show below that $G$ is not free. Then Corollary~\ref{cor:3mfd}, by its last claim, shows that no $2$-complex with fundamental group $G$ is a subcomplex of an aspherical $2$-complex, and in particular $G$ satisfies WC.

Consider the second family. If $m=1$, then $a=b^n$, and $G$ is cyclic, generated by $b$. If $p=1$, then $b=a^{m-1}$, and $G$ is cyclic, generated by $a$. These cases were treated above. So let $m,n,p\ge2$, and put $h=a^m$ and $c=(ab)^{-1}$. Then $h$ commutes with $a$, and $h=b^n$ commutes with $b$, so $h$ is central. Since $c^{-p}=(ab)^p=h$, we obtain
\[
G=\langle a,b,c,h\mid h\text{ central},\ a^mh^{-1}=b^nh^{-1}=c^ph=1,\ abc=1\rangle.
\]
In the convention used above, this is the standard presentation of the fundamental group of the closed orientable Seifert fibered $3$-manifold with base $S^2$, three exceptional fibers with invariants $(m,-1)$, $(n,-1)$, $(p,1)$, and obstruction class $0$~\cite{Or72}. So again it suffices to show that $G$ is not free.

In both families, in the remaining cases the quotient $G/\langle h\rangle$ is the triangle group of type $(|m|,|n|,|p|)$, all of whose entries are at least $2$. It is not cyclic: it is a dihedral group of order at least $4$, one of $A_4$, $S_4$, $A_5$, or an infinite group that contains $\Z^2$ or a nonabelian free group~\cite{Mi75}. If $G$ were free, then, having a noncyclic quotient, it would be free of rank at least $2$, so its center would be trivial and $h=1$. Then $a^m=1$ with $m\neq0$ in a free group, so $a=1$, and similarly $b=1$ and $c=1$; so $G=1$, a contradiction. Hence $G$ is not free.

Brandenburg, Dyer and Strebel divide the second family into four types~\cite[4.3]{BDS83}: the infinite cyclic group for $(m,n,p)=(2,2,1)$, the finite cyclic groups for the other triples with $m=1$ or $p=1$, the finite groups for the triples with $m,n,p\ge2$ and $1/m+1/n+1/p>1$, and orientable $PD_3$-groups for the remaining triples. The argument above does not use this classification.
\end{proof}

The group $G(2,3,7)$ has the presentation $\langle a,b\mid a^7=(ab)^2=b^3\rangle$~\cite{Du80}. Also, in $G(2,3,7)=\langle a,b,c\mid a^2=b^3=c^7=abc\rangle$ the relation $a^2=abc$ gives $a=bc$, and eliminating $a$ gives $G(2,3,7)\cong\langle b,c\mid b^3=c^7=(bc)^2\rangle$, the member $(m,n,p)=(3,7,2)$ of the family of~\cite[4.3]{BDS83}. So $G(2,3,7)$ belongs to both families. Brandenburg, Dyer and Strebel~\cite[Proposition~4.3.1]{BDS83} prove WC with respect to finite complexes for the members of the family $\langle a,b\mid a^m=b^n=(ab)^p\rangle$ that are not perfect and have deficiency zero, and they show~\cite[Note~4.3.3]{BDS83} that all members other than the infinite cyclic one have deficiency zero; Corollary~\ref{cor:G237} covers all members and arbitrary complexes.

For finite $K$ and $G=G(2,3,7)$, the equality $P=G$ can also be obtained from~\cite{BDS83} without the argument of Remark~\ref{rem:degree}: since $G(2,3,7)$ is finitely presented of deficiency $0\neq1$,~\cite[Corollary~3.7]{BDS83} shows that the center $\langle abc\rangle$ lies in $P$, so $G/P$ is a torsion-free quotient of the triangle group $\langle a,b,c\mid a^2,b^3,c^7,abc\rangle$, which is generated by elements of finite order, and hence $P=G$, as in the proof of~\cite[Proposition~4.4.1]{BDS83}. The contradiction then comes from Lemma~\ref{lem:P=G} and the theorem of Gerstenhaber and Rothaus, as in Remark~\ref{rem:degree}. For arbitrary $K$, and for every closed aspherical $3$-manifold, Remark~\ref{rem:degree} gives $P=G$ and the contradiction directly. For free products, and for virtually $PD_3$ groups in general, the inclusion of the factors in $P$ comes from Lemma~\ref{lem:freeprodC}(1) and~(3), and part~(2) excludes non-orientable factors; part~(1) rests on Lemmas~\ref{lem:H3} and~\ref{lem:vPD3} and on Strebel's theorem. When every $G_i$ is superperfect, the contradiction in the proof of Theorem~\ref{thm:freeprod} comes from annihilability, by Theorem~\ref{thm:freeprod}(3), which uses Corollary~\ref{cor:PF}. For free products of closed aspherical $3$-manifold groups and finite groups, with no free factor $F$, the argument of Remark~\ref{rem:degree}, with Theorem~\ref{thm:freeprod}(1) in place of the argument with the index, avoids Corollary~\ref{cor:PF}.

\subsection{Trees of groups, factors of geometric dimension at most two, and compact $3$-manifolds}\label{sec:trees}

Say that a group $E$ satisfies condition $\Hone$ if $H_n(E';\Q)=0$ for all $n\ge2$ and all subgroups $E'\le E$. This holds if $E$ has rational homological dimension at most $1$ in the usual sense, that is, if $H_n(E;\mathcal M)=0$ for all $n\ge2$ and all $\Q E$-modules $\mathcal M$: by Shapiro's lemma, $H_n(E';\Q)\cong H_n(E;\Q[E/E'])$. Finite, free and virtually free groups satisfy $\Hone$. A virtually $PD_3$ group $A$ has orientation character $w_A$ (Section~\ref{sec:PD3}).

\begin{lemma}\label{lem:tree}
Let $G$ be the fundamental group of a finite connected graph of groups $\mathcal G$ whose edge groups $G_e$ satisfy $\Hone$, and let $\mathcal T$ be its Bass--Serre tree. Let $U\trianglelefteq G$ be a $\mathcal C$-subgroup with $G/U$ torsion-free, and let $G_v$ be a vertex group.
\begin{enumerate}
\item If $G_v$ is an orientable virtually $PD_3$ group, then $G_v\le U$.
\item If $G_v$ is a non-orientable virtually $PD_3$ group and $w_{G_v}$ extends to a homomorphism $w\colon G\to\{\pm1\}$, then $U$ is not perfect. The extension exists, for instance, if $w_{G_v}$ is trivial on the images of the edge groups adjacent to $v$: take $w$ trivial on the other vertex groups and on the stable letters.
\item If $\rho(G_v)=G_v$, then $G_v\le U$.
\end{enumerate}
\end{lemma}

\begin{proof}
(3) is clear, as in Lemma~\ref{lem:freeprodC}(3). For~(1) we argue in three steps.

\emph{Step 1: the homology of $G$.} In the Mayer--Vietoris sequence of the action of $G$ on $\mathcal T$~\cite[VII.9]{Br82}, the edge terms $H_3(G_e;\Q)$ and $H_2(G_e;\Q)$ vanish by $\Hone$. So the inclusions induce an isomorphism $\bigoplus_uH_3(G_u;\Q)\cong H_3(G;\Q)$, where $u$ runs over the vertices of the graph; we call the image of $H_3(G_u;\Q)$ the summand of $u$.

\emph{Step 2: the homology of $U$.} The group $U$ also acts on $\mathcal T$. Its edge stabilizers are subgroups of conjugates of edge groups, so their rational $H_2$ vanishes; this is where condition $\Hone$ is needed for all subgroups of the edge groups. The quotient graph $U\backslash\mathcal T$ may be infinite, but the Mayer--Vietoris sequence still applies. It shows that $\bigoplus_{v'}H_3(U_{v'};\Q)\to H_3(U;\Q)$ is onto, where $v'$ runs over representatives of the $U$-orbits of vertices of $\mathcal T$.

\emph{Step 3: comparison.} For each vertex $u$ of the graph, let $v_u$ be the vertex of $\mathcal T$ with stabilizer $G_u$. If $v'=gv_u$, then $U_{v'}=U\cap gG_ug^{-1}=g(U\cap G_u)g^{-1}$, since $U$ is normal. Conjugation acts trivially on $H_*(G;\Q)$, so the image of $H_3(U_{v'};\Q)$ in $H_3(G;\Q)$ equals the image of $H_3(U\cap G_u;\Q)$, and this lies in the summand of $u$. By Lemma~\ref{lem:H3}, tensored with $\Q$, the map $H_3(U;\Q)\to H_3(G;\Q)$ is onto. Comparing the summands of $v$, we find that the map $H_3(U\cap G_v;\Q)\to H_3(G_v;\Q)\cong\Q$ is onto. As $U\cap G_v\trianglelefteq G_v$ and $G_v/(U\cap G_v)$ embeds in $G/U$, Lemma~\ref{lem:vPD3} gives $G_v\le U$.

(2) Let $w$ be the extension. If $U$ is perfect, then $U\le G'=\ker w$, and $U$ is a $\mathcal C$-subgroup of $G'$ with $G'/U$ torsion-free. The group $G'$ acts on $\mathcal T$ with finite quotient graph, its edge stabilizers are subgroups of conjugates of edge groups, and the stabilizer of $v$ is $G'\cap G_v=\ker w_{G_v}$, an orientable virtually $PD_3$ group. The argument of~(1), applied to $G'$ and the graph of groups $G'\backslash\!\backslash\mathcal T$ given by the action of $G'$ on $\mathcal T$~\cite[I.5]{Se80}, gives $\ker w_{G_v}\le U$. Then the image of $G_v$ in the torsion-free group $G/U$ has order at most $2$, so $G_v\le U\le\ker w$, contradicting $w(G_v)\neq1$.
\end{proof}

\begin{theorem}\label{thm:treegroups}
Let $G=G_T*H$, where $\gd H\le2$ and $G_T\neq1$ is the fundamental group of a finite tree of groups $T$, with vertex groups $G_v$ and edge groups $G_e$, with the following properties: every vertex group $G_v$ is a virtually $PD_3$ group or satisfies $\rho(G_v)=G_v$, every edge group $G_e$ satisfies $\Hone$, and for every non-orientable virtually $PD_3$ vertex group $G_v$ the orientation character $w_{G_v}$ extends to a homomorphism $G_T\to\{\pm1\}$, for instance because it is trivial on the adjacent edge groups. Let $K$ be a $2$-complex with $\pi_1K\cong G$ that is a subcomplex of an aspherical $2$-complex $L$. Then:
\begin{enumerate}
\item no vertex group is a non-orientable virtually $PD_3$ group, and every vertex group maps trivially to $\pi_1L$;
\item $G_T$ is superperfect and annihilable.
\end{enumerate}
Consequently, if $G_T$ is not superperfect, or has a nontrivial quotient satisfying KLH, for instance if $G_T$ is residually finite, then no such $K$ exists.
\end{theorem}

\begin{proof}
The complex $K$ is not aspherical, since some vertex group is nontrivial, and a nontrivial group that is virtually $PD_3$ or satisfies $\rho(G_v)=G_v$ has torsion or cohomological dimension $3$. Let $P$ be the subgroup of Theorem~\ref{thm:BDS}. Regard $G$ as the fundamental group of the graph of groups obtained from the tree by adding a vertex with group $H$, joined to some vertex by an edge with trivial group; a homomorphism $G_T\to\{\pm1\}$ extends to $G$ by the trivial map on $H$. Lemma~\ref{lem:tree}, with $U=P$, excludes non-orientable virtually $PD_3$ vertices and gives $G_v\le P\le\ker(G\to\pi_1L)$ for all vertices $v$ of the tree; this is~(1). So $G_T=\langle G_v\rangle\le P$. By the Kurosh subgroup theorem for the normal subgroup $P$ of $G_T*H$ containing $G_T$, the group $G_T$ is a free factor of $P$. As $P$ is superperfect, so is $G_T$. Now Proposition~\ref{prop:PH}, applied to the decomposition $G=G_T*H$ with $B=G_T$, shows that $G_T$ is annihilable. This is~(2), and the final claim follows from Proposition~\ref{prop:obstruction}.
\end{proof}

For a tree with trivial edge groups, $G_T=G_1*\dots*G_k$, and for $H$ free this is Theorem~\ref{thm:freeprod}. In Theorem~\ref{thm:treegroups}, superperfectness of $G_T$ is a condition on the tree of groups, not on the individual vertex groups. For instance, if $A$ is the fundamental group of a closed aspherical homology $3$-sphere and $c\in A$ has infinite order, the double $A_2=A*_{\langle c\rangle}A$ has $H_1(A_2)=0$ but $H_2(A_2)\cong H_1(\langle c\rangle)\cong\Z$ by Mayer--Vietoris. So $A_2$ is not superperfect. Hence, for every $H$ with $\gd H\le2$, no $2$-complex with fundamental group $A_2*H$ is a subcomplex of an aspherical $2$-complex, by~\cite{BDS83}, Lemma~\ref{lem:tree} and the Kurosh subgroup theorem alone; in particular $A_2*H$ satisfies WC. More generally, let $A$ be the fundamental group of any closed aspherical $3$-manifold, and let $E\le A$ satisfy $\Hone$; for instance, $E$ may be cyclic or free. The double $A*_EA$ retracts onto $A$, so it has a nontrivial finite quotient. If $A$ is non-orientable, then $w_A$ on both copies defines a character of the double, because the two inclusions of $E$ agree. Hence Theorem~\ref{thm:treegroups} shows that, for every $H$ with $\gd H\le2$, no $2$-complex with fundamental group $A*_EA*H$ is a subcomplex of an aspherical $2$-complex; in particular this group satisfies WC.

\begin{corollary}\label{cor:compact3mfd}
Let $V$ be a compact connected $3$-manifold, possibly with boundary and not necessarily orientable.
\begin{enumerate}
\item Suppose that $V$ contains a two-sided projective plane (for instance, that $\partial V$ has a projective plane component, which can be pushed into the interior along a collar), or that, after the $2$-sphere boundary components are capped off by balls, $V$ has a prime summand that is closed, has nontrivial fundamental group and is not an $S^2$-bundle over $S^1$. Then no $2$-complex with fundamental group $\pi_1V$ is a subcomplex of an aspherical $2$-complex.
\item Otherwise $\pi_1V$ is locally indicable, so every $2$-complex with fundamental group $\pi_1V$ that is a subcomplex of an aspherical $2$-complex is aspherical.
\end{enumerate}
In particular, $\pi_1V$ satisfies WC. If $V$ is closed and $\pi_1V$ is not free, then~\textup{(1)} applies.
\end{corollary}

\begin{proof}
Capping off $2$-sphere boundary components does not change $\pi_1V$. It also does not change whether $V$ contains a two-sided projective plane, since a two-sided projective plane in the capped manifold can be isotoped off the capping balls. So we assume that $\partial V$ contains no $2$-sphere.

Suppose first that $V$ contains a two-sided projective plane $\mathcal P$. (A projective plane component of $\partial V$ is parallel to such a plane in the interior of $V$, obtained by pushing it into a collar.) Let $w\colon\pi_1V\to\{\pm1\}$ be the orientation character of $V$, and let $g\in\pi_1V$ be the image of the generator of $\pi_1\mathcal P$. A regular neighborhood of $\mathcal P$ is a product $\mathcal P\times[-1,1]$, so a loop in $\mathcal P$ reverses the orientation of $V$ if and only if it reverses the orientation of $\mathcal P$. Hence $w(g)=-1$; in particular $g\neq1$. Since $\pi_1\mathcal P\cong\Z/2$, we have $g^2=1$, so $g$ has order $2$. Its image in the abelian quotient $\{\pm1\}$ of $\pi_1V$ is nontrivial. An abelian group is locally nonperfect, so Corollary~\ref{cor:fgperfect} shows that no $2$-complex with fundamental group $\pi_1V$ is a subcomplex of an aspherical $2$-complex.

Suppose now that $V$ contains no two-sided projective plane. By Kneser's theorem, $V$ is a connected sum of prime $3$-manifolds, and a prime $3$-manifold is irreducible or an $S^2$-bundle over $S^1$~\cite[Chapter~3]{Hem76}. A two-sided projective plane in a summand can be moved off the ball that is removed in forming the connected sum, and then it lies in $V$. So the irreducible summands contain no two-sided projective plane; that is, they are \emph{$P^2$-irreducible}.

Let $W$ be a $P^2$-irreducible compact $3$-manifold with infinite fundamental group. We claim that $W$ is aspherical. First, $\pi_2W=0$. Otherwise the projective plane theorem~\cite[Theorem~4.12]{Hem76} (see also~\cite[Theorem~I.9 and Remark~I.10]{Ja80}) gives a map $f\colon S^2\to W$ that represents a nonzero element of $\pi_2W$ and is either an embedding or a double covering onto an embedded two-sided projective plane. This is impossible. The second case is excluded because $W$ contains no two-sided projective plane. In the first case the embedded sphere bounds a ball, since $W$ is irreducible, so $f$ is nullhomotopic. The universal cover $\widetilde W$ is a non-compact simply connected $3$-manifold with $\pi_2\widetilde W=0$. So $H_2(\widetilde W)=0$ by the Hurewicz theorem, and $H_n(\widetilde W)=0$ for $n\ge3$ because $\widetilde W$ is non-compact. Hence $\widetilde W$ is contractible.

It follows that a closed irreducible summand of $V$ either has finite fundamental group or is aspherical. In the second case its fundamental group is a $PD_3$-group, and so it is virtually $PD_3$ in the sense of Section~\ref{sec:PD3}. Now let $W$ be an irreducible summand of $V$ with nonempty boundary. The boundary of $W$ consists of components of $\partial V$. It contains no $2$-sphere, since these were capped off, and no projective plane, since a projective plane component of $\partial V$ would give a two-sided projective plane in $V$, the case treated above. Hence $b_1(W)>0$~\cite[Lemma~3.3]{BRW05}. In particular $\pi_1W$ is infinite, and $W$ is aspherical. Every $3$-manifold, possibly with boundary, is triangulable~\cite[Theorem~2(1)]{Ham76}, and like every compact connected triangulated $3$-manifold with nonempty boundary, $W$ collapses onto a $2$-dimensional subcomplex of its triangulation (Lemma~\ref{lem:relspine}). Hence $\gd\pi_1W\le2$. Moreover $\pi_1W$ is locally indicable, by a theorem of Howie and Short~\cite{HoS85}; see~\cite[Theorem~3.1]{BRW05}. For orientable $W$ this also follows from~\cite[Corollary~6.2]{How82}, since $W$ is prime and has nonempty boundary. Finally, the fundamental group of an $S^2$-bundle over $S^1$ is $\Z$.

Write $\pi_1V=G_T*H$, where $G_T$ is the free product of the fundamental groups of the closed irreducible summands with nontrivial fundamental group (the subscript refers to the tree of groups to which Theorem~\ref{thm:treegroups} is applied below), and $H$ is the free product of copies of $\Z$ and of the fundamental groups of the summands with boundary. Then $\gd H\le2$, and $G_T$ is a free product of $PD_3$-groups and finite groups.

(1) The case of a two-sided projective plane was treated above. In the other case $G_T\neq1$. Fundamental groups of compact $3$-manifolds are residually finite, as recalled in the proof of Corollary~\ref{cor:vPD3}. Free products of residually finite groups are residually finite~\cite{Gr57}. So $G_T$ is residually finite. Apply Theorem~\ref{thm:treegroups} to the tree of groups with trivial edge groups whose vertex groups are the free factors of $G_T$; the orientation character of a non-orientable $PD_3$ factor extends to $G_T$ because the edge groups are trivial.

(2) Now $G_T=1$, and $\pi_1V=H$ is a free product of copies of $\Z$ and of locally indicable groups. A free product of locally indicable groups is locally indicable: by the Kurosh subgroup theorem, a nontrivial finitely generated subgroup of it is a free product of a free group and of finitely many finitely generated subgroups of the factors, and so maps onto $\Z$. So $\pi_1V$ is locally indicable, and Howie's theorem on locally nonperfect groups~\cite{How79} applies.

For the last assertion, let $V$ be closed, and suppose that~(1) does not apply. Then $V$ contains no two-sided projective plane, every summand is closed, and $G_T=1$. So $\pi_1V=H$ is a free product of copies of $\Z$, a free group.
\end{proof}

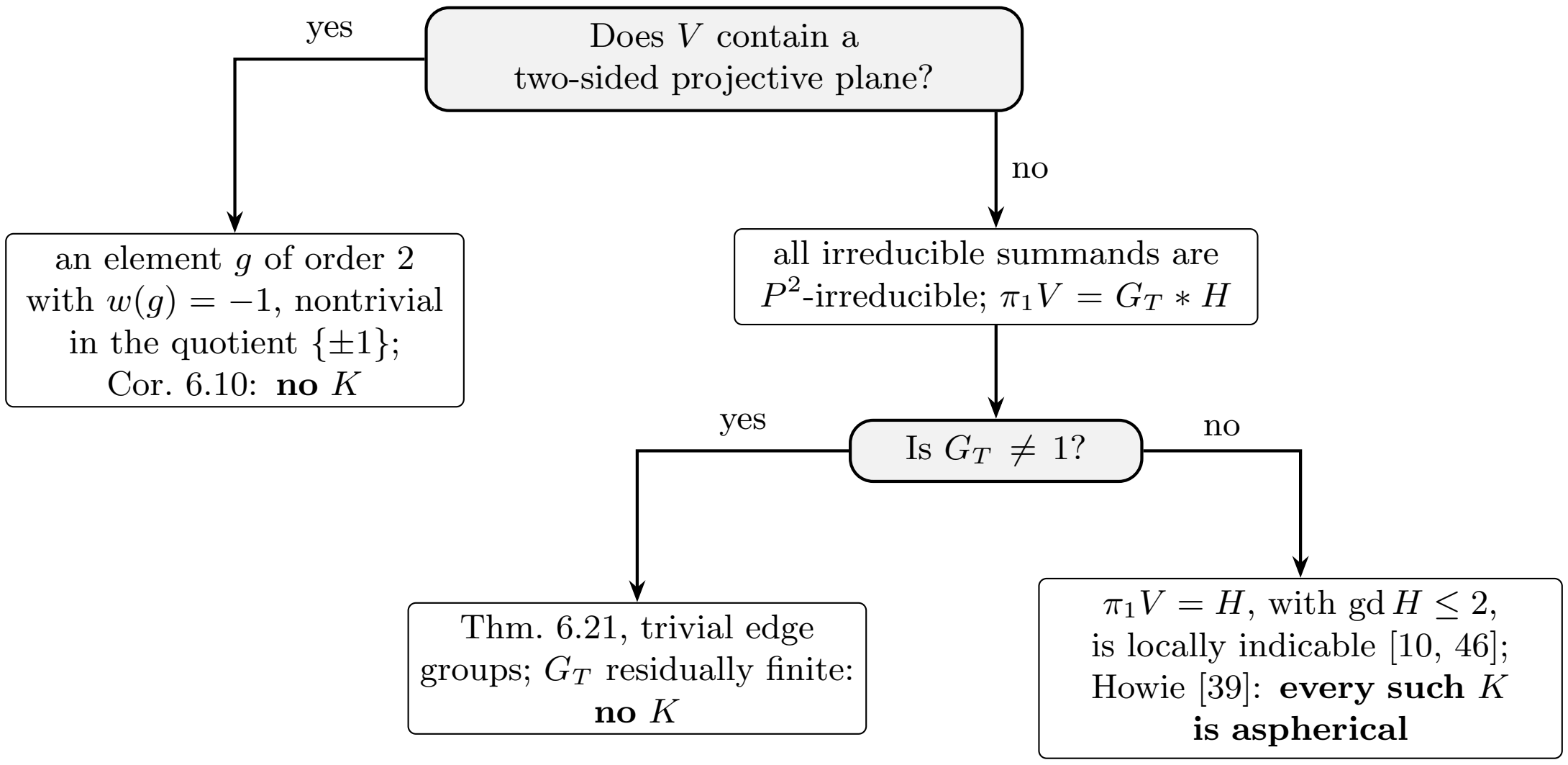
\begin{figure}[htbp]
\centering
\begin{tikzpicture}
  \node[qbox=5.2cm] (q1) at (5.1,0) {Does $V$ contain a\\ two-sided projective plane?};
  \node[box=4.0cm] (r1) at (0.6,-2.4) {an element $g$ of order $2$\\ with $w(g)=-1$, nontrivial\\ in the quotient $\{\pm1\}$;\\ Cor.~\ref{cor:fgperfect}: \textbf{no $K$}};
  \node[box=4.6cm] (n1) at (7.6,-2.0) {all irreducible summands are\\ $P^2$-irreducible; $\pi_1V=G_T*H$};
  \node[qbox=2.4cm] (q2) at (7.6,-3.6) {Is $G_T\neq1$?};
  \node[box=4.0cm] (r2) at (4.3,-5.6) {Thm.~\ref{thm:treegroups}, trivial edge groups; $G_T$ residually finite:\\ \textbf{no $K$}};
  \node[box=4.6cm] (r3) at (10.4,-5.6) {\mbox{$\pi_1V=H$}, with \mbox{$\gd H\le2$},\\ is locally indicable~\cite{BRW05,HoS85};\\ Howie~\cite{How79}: \textbf{every such $K$}\\ \textbf{is aspherical}};
  \draw[arr] (q1.west) -| node[pos=0.25,above,font=\footnotesize] {yes} (r1.north);
  \draw[arr] (q1.south -| n1.north) -- node[right,font=\footnotesize] {no} (n1.north);
  \draw[arr] (n1) -- (q2);
  \draw[arr] (q2.west) -| node[pos=0.25,above,font=\footnotesize] {yes} (r2.north);
  \draw[arr] (q2.east) -| node[pos=0.25,above,font=\footnotesize] {no} (r3.north);
\end{tikzpicture}
\caption{The proof of Corollary~\ref{cor:compact3mfd}, and so of the statement of Theorem~A for compact $3$-manifolds. Here $V$ is a compact connected $3$-manifold whose $2$-sphere boundary components have been capped off, and $w$ is its orientation character. ``No $K$'' means that no $2$-complex with fundamental group $\pi_1V$ is a subcomplex of an aspherical $2$-complex. If $V$ contains no two-sided projective plane, then $G_T$ is the free product of the fundamental groups of the closed irreducible summands with nontrivial fundamental group, each of these groups being finite or a $PD_3$-group, and $H$ is the free product of the fundamental groups of the summands with boundary and of copies of $\Z$, one for each $S^2$-bundle over $S^1$. In the last case $\gd H\le2$, so $2$-complexes with fundamental group $\pi_1V$ that are subcomplexes of aspherical $2$-complexes exist, and all of them are aspherical.}\label{fig:compact3mfd}
\end{figure}

Figure~\ref{fig:compact3mfd} summarizes the proof of Corollary~\ref{cor:compact3mfd}.

\begin{corollary}\label{cor:scott}
Every finitely generated subgroup of the fundamental group of a $3$-manifold satisfies WC. In particular, every finitely generated $3$-manifold group satisfies WC.
\end{corollary}

\begin{proof}
Let $V$ be a connected $3$-manifold, not necessarily compact, and let $G$ be a finitely generated subgroup of $\pi_1V$. Let $V_G\to V$ be the covering with $\pi_1V_G=G$. By Scott's compact core theorem~\cite{Sco73}, which needs neither compactness nor orientability and allows boundary, $V_G$ contains a compact connected $3$-dimensional submanifold whose inclusion induces an isomorphism of fundamental groups. So $G$ is the fundamental group of a compact $3$-manifold, and Corollary~\ref{cor:compact3mfd} applies.
\end{proof}

Corollary~\ref{cor:compact3mfd} implies that a subcomplex $K$ of an aspherical $2$-complex $L$ that lies in a $3$-manifold is aspherical. Indeed, after subdividing $K$, which keeps $K$ a subcomplex of $L$ by the remark at the beginning of Section~\ref{sec:3mfd}, we may assume that $K$ is a subcomplex of a triangulation of the $3$-manifold. Then every map $S^2\to K$ has image in a finite connected subcomplex $K_0$ of $K$, which is again a subcomplex of $L$. A regular neighborhood $\mathcal N$ of $K_0$ in the $3$-manifold is a compact $3$-manifold that collapses onto $K_0$, so $\pi_1\mathcal N\cong\pi_1K_0$. Since $\pi_1\mathcal N$ satisfies WC, the complex $K_0$ is aspherical, and the map $S^2\to K$ is nullhomotopic. Through Lemma~\ref{lem:rebuild}, the same argument gives Corollary~\ref{cor:thickhtpy}. So Theorem~B also follows from this section.

Corollary~\ref{cor:3mfd} is the case of Corollary~\ref{cor:compact3mfd}(1) in which $V$ is closed and contains no two-sided projective plane. Indeed, a manifold as in Corollary~\ref{cor:3mfd} has a prime summand with nontrivial fundamental group that is not an $S^2$-bundle over $S^1$, namely a prime summand of $V_1$. The manifold $V$ contains no two-sided projective plane: such a plane would give an element $g$ of order $2$ with $w(g)=-1$, as in the proof of Corollary~\ref{cor:compact3mfd}, but every element of finite order of $\pi_1V$ is conjugate into the fundamental group of a summand with finite fundamental group, and such a summand is orientable, since a closed non-orientable $3$-manifold has infinite first homology. The new cases are manifolds that contain two-sided projective planes, such as $\RP^2\times S^1$, and manifolds that have summands with boundary. For example, let $\kappa$ be a knot in $S^3$ and $\nu\kappa$ an open tubular neighborhood of $\kappa$. Then no $2$-complex with fundamental group $\pi_1(\Sigma(2,3,7)\#(S^3\smallsetminus\nu\kappa))$ is a subcomplex of an aspherical $2$-complex.

\subsection{Free-by-finite groups}\label{sec:ff}

Every finitely generated virtually free group, that is, every finitely generated free-by-finite group, is the fundamental group $G=\pi_1(\mathcal G)$ of a finite graph of finite groups $\mathcal G$ on a finite connected graph $\mathbb G$~\cite{KPS73}; see~\cite[\S5]{BDS83}. Let $n=b_1(\mathbb G)$ and let $N\trianglelefteq G$ be the normal closure of the vertex groups $G_v$, so $G/N\cong\pi_1(\mathbb G)\cong F_n$. If all $G_v$ are trivial, $G$ is free and satisfies WC by Adams's theorem. Brandenburg, Dyer and Strebel asked whether all free-by-finite groups satisfy WC~\cite[Question~1(d)]{BDS83}; we consider finitely generated ones. They showed the following~\cite[Theorem~5.1]{BDS83}. If such a group $G$ does not satisfy WC, then its maximal perfect subgroup is $N$ and is superperfect, $H_1(G)\cong\Z^n$, and $H_2(G)=0$. They also state that $G$ has deficiency $n$; the proof of this part uses the Euler-characteristic argument of~\cite[Corollary~3.7]{BDS83}, which applies when the complex that violates WC is finite.

\begin{theorem}\label{thm:ff}
Let $G=\pi_1(\mathcal G)$ as above with some $G_v\neq1$, let $K$ be a $2$-complex with $\pi_1K\cong G$ that is a subcomplex of an aspherical $2$-complex $L$, and let $\Lambda$ be the image of $G$ in $\pi_1L$. Then:
\begin{enumerate}
\item $N$ maps trivially to $\pi_1L$, so $\Lambda$ is a quotient of $G/N\cong F_n$;
\item the surjection $F_n\to\Lambda$ is not injective; in particular $n\ge1$, and if $n=1$ then $\Lambda=1$;
\item for every maximal tree $T$ of $\mathbb G$, some edge of $\mathbb G$ outside $T$ has a nontrivial edge group.
\end{enumerate}
\end{theorem}

\begin{proof}
(1) The vertex groups are finite and $\pi_1L$ is torsion-free.

(2) Suppose $F_n\to\Lambda$ is injective. Then $N=\ker(G\to\pi_1L)$. By definition, $N$ is generated by the conjugates of the finite groups $G_v$. So $N^{\ab}$ is generated by elements of finite order, and it is a torsion group. It is also free abelian (Lemma~\ref{lem:freeab}(2)), so $N$ is perfect. As a subgroup of the finitely generated virtually free, hence residually finite, group $G$, the group $N$ is residually finite and satisfies KLH, by Lemma~\ref{lem:KLHclosure}(3) and~\cite{GR62}. By Corollary~\ref{cor:finite}, $N=1$, contradicting $G_v\neq1$. For $n=0$ the map $F_0\to\Lambda$ is injective; for $n=1$ the torsion-free quotients of $\Z$ are $1$ and $\Z$, and only $\Lambda=1$ is non-injective.

(3) If all edges outside $T$ have trivial groups, then $G\cong G_T*F_n$, where $G_T=\pi_1(\mathcal G|_T)$ is generated by the vertex groups, so $\rho(G_T)=G_T$, and $G_T\neq1$ is virtually free, hence residually finite. Corollary~\ref{cor:PF} gives a contradiction.
\end{proof}

\begin{corollary}\label{cor:ff}
Let $G=\pi_1(\mathcal G)$ be the fundamental group of a finite graph of finite groups. Then $G$ satisfies WC in each of the following cases:
\begin{enumerate}
\item the underlying graph is a tree, that is, $G$ is generated by elements of finite order;
\item for some maximal tree, all edges outside it have trivial groups; this includes all free products of finitely many finite and cyclic groups.
\end{enumerate}
If the underlying graph has first Betti number $n=1$ and the hypothesis of~\textup{(2)} fails, then every $2$-complex $K$ with $\pi_1K\cong G$ that is a subcomplex of an aspherical $2$-complex is a subcomplex of a contractible $2$-complex.
\end{corollary}

\begin{proof}
If all vertex groups are trivial, $G$ is free and satisfies WC by Adams's theorem. Otherwise Theorem~\ref{thm:ff} applies. Under the hypothesis of~(2), Theorem~\ref{thm:ff}(3) shows that no $2$-complex $K$ with $\pi_1K\cong G$ is a subcomplex of an aspherical $2$-complex, so $G$ satisfies WC. Case~(1) is the special case of~(2) in which the maximal tree is the whole graph. The underlying graph is a tree exactly when $n=0$, that is, when $G=N$; and $G=N$ holds exactly when $G$ is generated by elements of finite order, since $G/N\cong F_n$ is torsion-free. A free product of finitely many finite and cyclic groups is the fundamental group of a graph of groups as in~(2): take a tree whose vertex groups are the finite factors, joined by edges with trivial groups, and add one loop with trivial edge group for each infinite cyclic factor. Finally, suppose that $n=1$ and that the hypothesis of~(2) fails. If $K$ is as in Theorem~\ref{thm:ff}, then $\Lambda=1$ by Theorem~\ref{thm:ff}(2), so $K$ lifts to a subcomplex of the contractible complex $\widetilde L$ (Lemma~\ref{lem:preimage}).
\end{proof}

Corollary~\ref{cor:ff}(1) for groups that are not superperfect is~\cite[Example~4.1]{BDS83}.

Two-ended groups satisfy WC with respect to finite complexes by Dyer~\cite[Theorem~3.2]{Dy87}; see Section~\ref{sec:intro}. For arbitrary complexes, a two-ended group that is an amalgamated product $G_{v_1}*_{G_e}G_{v_2}$ of finite groups is covered by Corollary~\ref{cor:ff}(1), since it is the fundamental group of a graph of finite groups whose underlying graph is a tree, a single edge. A two-ended group of the form $C\rtimes\Z$ with $C$ finite and nontrivial is the fundamental group of a graph of groups with one vertex and one loop, whose edge group $C$ is nontrivial. So $n=1$, neither case of Corollary~\ref{cor:ff} applies, and its last assertion shows only that a complex $K$ as in Theorem~\ref{thm:ff} would be a subcomplex of a contractible $2$-complex. Every perfect subgroup of $C\rtimes\Z$ has perfect image in $\Z$, so it lies in $C$, and hence in the largest perfect subgroup of $C$. So if $C$ is not perfect, an element of $C$ outside its largest perfect subgroup has finite order and lies outside $\mathfrak P(C\rtimes\Z)$, and Corollary~\ref{cor:fgperfect} shows that no $2$-complex with fundamental group $C\rtimes\Z$ is a subcomplex of an aspherical $2$-complex. If $C$ is perfect but not superperfect, then $C\rtimes\Z$ satisfies WC by~\cite[Theorem~5.1]{BDS83}: its parts~(a) and~(b) need no finiteness assumption, and here the maximal perfect subgroup is $C$, so they would force $C$ to be superperfect; compare~\cite[Corollary~5.2]{BDS83}. The groups $C\rtimes\Z$ with $C$ a nontrivial finite superperfect group, such as $\mathrm{SL}(2,5)\times\Z$, are not covered by the results of this paper.

\section{Questions}\label{sec:remain}

\begin{enumerate}[leftmargin=*]
\item \emph{Adams's subgroup.} Question~\ref{q:Q} asks whether Adams's subgroup of the kernel is always annihilable. With Conjecture~\ref{conj:howie}, Question~\ref{q:Q} is equivalent to local indicability of every such kernel, and a positive answer would settle Whitehead's question in the affirmative; see Appendix~\ref{app:KLH}. Brandenburg, Dyer and Strebel asked whether (locally) residually finite groups satisfy WC~\cite[Question~1(a)]{BDS83}, and Bogley and Howie asked the corresponding question for the kernel~\cite[\S10, Question~4]{Bo93}. The results listed in Table~\ref{tab:groups} settle the question of~\cite{BDS83} for the residually finite groups they cover. The general case would follow from a positive answer to Question~\ref{q:Q} alone. Indeed, let $K\subseteq L$ with $L$ aspherical and $\pi_1K$ locally residually finite. Adams's subgroup $N$ of the kernel is then locally residually finite, as a subgroup of $\pi_1K$, and so it satisfies KLH (Section~\ref{sec:prelim}). If it were nontrivial and annihilable, this would contradict Proposition~\ref{prop:obstruction}. So $N=1$, and $K$ is aspherical by Adams's theorem~\cite{Ad55}. Only the kernel need be locally residually finite.
\item \emph{Free-by-finite groups.} Let $G$ be a finitely generated free-by-finite group that does not satisfy WC, and write $G$ as the fundamental group of a finite graph of finite groups. By Theorem~\ref{thm:ff}, for every maximal tree of the graph some edge outside the tree has a nontrivial edge group, and the map from the free quotient $F_n$ onto the image of $G$ in the ambient fundamental group is not injective. This holds for every such decomposition of $G$. The first open case is $n=1$, and by Corollary~\ref{cor:fgperfect} one may assume that every element of finite order of $G$ lies in $\mathfrak P(G)$. In a counterexample, moreover, the normal closure of the vertex groups is the maximal perfect subgroup of $G$ and is superperfect~\cite[Theorem~5.1(a),(b)]{BDS83}. Let $\mathcal G$ be a finite graph of finite groups with $n=1$ in which every edge of the cycle has a nontrivial edge group, and suppose that every element of finite order of $G=\pi_1(\mathcal G)$ lies in $\mathfrak P(G)$. \emph{Can some $2$-complex with fundamental group $G$ be a subcomplex of a contractible $2$-complex?} Such a complex would be a homology circle in a contractible complex. The two-ended groups $C\rtimes\Z$ with $C$ a nontrivial finite superperfect group, after Corollary~\ref{cor:ff}, are the simplest instances.
\end{enumerate}

\appendix

\section{Consequences of the Kervaire--Laudenbach--Howie conjecture}\label{app:KLH}

The general case of Conjecture~\ref{conj:howie} is the subject of the preprint~\cite{OAI-H}; see Section~\ref{sec:intro}. In this appendix we record what the results of this paper give if Conjecture~\ref{conj:howie} holds, that is, if every group satisfies KLH. Nothing in the main part of the paper depends on this appendix.

Under the conjecture, the only annihilable group is the trivial group. Indeed, by Proposition~\ref{prop:obstruction}(1), over a nontrivial annihilable group some finite independent system is not solvable. So only the case of finite systems of the conjecture is needed, even for infinite complexes; by Lemma~\ref{lem:locality}, the two forms of the conjecture are equivalent in any case. All statements below follow from this observation and the results of the paper.

\begin{proposition}\label{prop:appdichotomy}
Assume Conjecture~\textup{\ref{conj:howie}}. Let $K\subseteq L$ be connected $2$-complexes with $L$ aspherical, and let $M=\ker(\pi_1K\to\pi_1L)$.
\begin{enumerate}
\item Either $M=1$, and then $K$ is aspherical, or $M$ maps onto $\Z$. In particular, if $M$ is perfect, then $M=1$ and $K$ is aspherical.
\item Every acyclic subcomplex of a contractible $2$-complex is contractible.
\end{enumerate}
\end{proposition}

\begin{proof}
(1) If $M=1$, then $\widetilde K$ is a subcomplex of $\widetilde L$ by Lemma~\ref{lem:preimage}, so $H_2(\widetilde K)=0$ and $K$ is aspherical. Suppose that $M\neq1$. If $M$ is not perfect, then $M^{\ab}$ is a nonzero free abelian group by Lemma~\ref{lem:freeab}(2), and so $M$ maps onto $\Z$. If $M$ is perfect, then $M$ is annihilable by Theorem~\ref{thm:main}, applied with $N=M$, and so $M=1$, a contradiction. This is Corollary~\ref{cor:finite}, with KLH for $M$ provided by the conjecture.

(2) Let $D$ be an acyclic subcomplex of a contractible $2$-complex. Then $\pi_1D$ is annihilable by Proposition~\ref{prop:acyclic}, and so $\pi_1D=1$. A simply connected acyclic $2$-complex is contractible.
\end{proof}

Part~(2) answers, under the conjecture, a question of Bogley and Howie~\cite[\S10, Question~4]{Bo93}. In~(1), every nontrivial kernel maps onto $\Z$. Local indicability of $M$ would require this for every nontrivial finitely generated subgroup of $M$. Such a subgroup is in general not itself the kernel of a pair of the kind considered, so~(1) does not give it; see Proposition~\ref{prop:appadams}.

\begin{corollary}\label{cor:appgroups}
Assume Conjecture~\textup{\ref{conj:howie}}.
\begin{enumerate}
\item If $G\neq1$ and $\rho(G)=G$, for instance if $G$ is a nontrivial torsion group, then no $2$-complex with fundamental group $G$ is a subcomplex of an aspherical $2$-complex. In particular every torsion group satisfies WC.
\item Every group $G$ in which every normal subgroup is abelian or of finite index satisfies WC; in particular every simple group satisfies WC.
\item No $2$-complex whose fundamental group is a virtually $PD_3$ group is a subcomplex of an aspherical $2$-complex.
\item The same conclusion holds for every group $G_1*\cdots*G_k*F$ as in Theorem~\textup{\ref{thm:freeprod}}, for every group $G_T*H$ as in Theorem~\textup{\ref{thm:treegroups}}, and for every group $B*H$ with $\rho(B)=B\neq1$ and $\gd H\le2$.
\end{enumerate}
\end{corollary}

\begin{proof}
In Corollaries~\ref{cor:justinf}, \ref{cor:torsiongen} and~\ref{cor:vPD3}, Theorems~\ref{thm:freeprod} and~\ref{thm:treegroups}, and Proposition~\ref{prop:PH}, the additional hypothesis is that a certain nontrivial group, namely $G$, some $G_i$, $G_T$ or $B$, is not superperfect or has a nontrivial quotient satisfying KLH; for Proposition~\ref{prop:PH} only the second alternative occurs. Under the conjecture this group is itself such a quotient. For the trivial group in~(1) and~(2), see the proof of Corollary~\ref{cor:torsiongroups}.
\end{proof}

Part~(1) answers~\cite[Question~1(e)]{BDS83} for all torsion groups, superperfect or not, and Corollary~\ref{cor:torsiongroups} becomes unconditional. By Remark~\ref{rem:cohen}, part~(4) also shows that no group $B*F$ with $F$ free and $B\neq1$ generated by elements of finite order is the fundamental group of a subcomplex of a contractible $2$-complex.

\begin{proposition}\label{prop:appadams}
Assume Conjecture~\textup{\ref{conj:howie}}. Let $K\subseteq L$ be connected $2$-complexes with $L$ aspherical, let $M=\ker(\pi_1K\to\pi_1L)$, and let $N$ be Adams's subgroup of $M$. The following are equivalent:
\begin{enumerate}[label=\textup{(\roman*)}]
\item $N$ is annihilable;
\item $N=1$;
\item $M$ is locally indicable.
\end{enumerate}
If they hold, then $K$ is aspherical.
\end{proposition}

\begin{proof}
Under the conjecture, an annihilable group is trivial, so (i) implies (ii), and (ii) implies (i) trivially. By Definition~\ref{def:adams}, $N$ is the smallest normal subgroup of $M$ with locally indicable quotient, so (ii) and (iii) are equivalent. If $M$ is locally indicable, then $K$ is aspherical, by the last paragraph of Section~\ref{sec:annihilable} or by Howie's theorem~\cite{How79}.
\end{proof}

So, under the conjecture, a positive answer to Question~\ref{q:Q} is equivalent to the statement that $\ker(\pi_1K\to\pi_1L)$ is locally indicable whenever $K$ is a subcomplex of an aspherical $2$-complex $L$, and it implies a positive answer to Whitehead's question. The converse implication is not clear. An aspherical acyclic $2$-complex need not be contractible, as the presentation complex of Higman's four-generator acyclic group shows~\cite{DV73,Hi51}. So the asphericity of $K$ does not by itself force the cover $K_N$, which is acyclic, to be simply connected. For local indicability of such kernels, compare the remark of Howie and Schneebeli~\cite[\S3.1]{HS83}.

\bigskip
\begin{sloppypar}
\noindent\textbf{Acknowledgment.} The preparation of this paper involved substantial help from conversations with AI models of Anthropic (Claude) and OpenAI (ChatGPT). The models were used for drafting and verifying proofs, checking references and typesetting, and they suggested many improvements and corrections to arguments and statements. The author verified all proofs in the paper, reviewed and edited the manuscript, and takes full responsibility for its content.
\end{sloppypar}

\end{document}